\documentclass[11pt]{amsart}
\usepackage{dsfont}
\usepackage[dvipsnames]{xcolor}
\usepackage{float,tabularx}
\usepackage[T1]{fontenc}
\usepackage[utf8]{inputenc}
\usepackage[english]{babel}
\usepackage{amsmath, amsthm, amssymb, amsfonts, enumerate, mathrsfs, dsfont, comment, bm, mathtools}
\usepackage{makecell}
\usepackage{algpseudocode}
\usepackage{enumitem}
\usepackage[colorlinks=true,linkcolor=blue,urlcolor=blue]{hyperref}
\usepackage{color, geometry, todonotes, indentfirst, graphicx, pdfpages}
\usepackage[title]{appendix}
\usepackage{fancyhdr}
\usepackage{polski}
\usepackage{float}
\usepackage{booktabs}
\allowdisplaybreaks

\newcommand{\nw}[1]{\textcolor{red}{#1}}                         
\newenvironment{nwblock}{\color{red}}{}                            
\newcommand{\revnote}[1]{\textcolor{red}{{\small[GIORGIO: #1]}}} 

\newtheorem{theorem}{Theorem}[section]
\newtheorem{remark}[theorem]{Remark}
\newtheorem{assumption}[theorem]{Assumption}
\newtheorem{lemma}[theorem]{Lemma}
\newtheorem{proposition}[theorem]{Proposition}
\newtheorem{corollary}[theorem]{Corollary}

\theoremstyle{plain}
\def \dd{{\rm d}}
\def \R{\mathbb{R}}

\def \P{\mathbb{P}}
\def \E{{\mathbb{E}}}
\def \F{\mathbb{F}}
\def \cP{\mathcal{P}}

\def \T{{\mathcal T}}

\def \A{\mathcal{A}}
\def \eps{\varepsilon}
\def \beps{\boldsymbol{\varepsilon}}
\def \and{\quad \text{and} \quad}

\DeclareMathOperator*{\argmax}{arg\,max}

\DeclareMathOperator*{\lip}{Lip}

\DeclareMathOperator*{\RL}{RL}

\usepackage[ruled,vlined, linesnumbered]{algorithm2e}
\usepackage{dsfont}
\usepackage{wasysym}

\usepackage{amsmath,amsfonts,amsthm}
\usepackage{color}
\usepackage{hyperref}
\theoremstyle{definition}

\usepackage{amssymb,fullpage}
\usepackage{enumerate}
\usepackage{graphicx}
\usepackage{subfig}
\usepackage[utf8]{inputenc}
\usepackage{wrapfig}
\usepackage{mathrsfs}
\usepackage{latexsym}
\usepackage{amsbsy}
\usepackage{color}
\usepackage{bbm}
\usepackage{mathrsfs}
\usepackage{todonotes}
\usepackage{url}

\usepackage{wasysym}

\providecommand{\otherindexspace}[1]{}

\definecolor{falured}{rgb}{0.5, 0.09, 0.09}
\hypersetup{colorlinks=true, linkcolor={blue}, citecolor={falured}}

\usepackage{comment}

\usepackage{dsfont}

\title[Learning MFGs of optimal stopping via Entropy Regularization]{Learning mean-field games of optimal stopping via entropy regularization}
\author[Dianetti]{Jodi Dianetti}
\author[Dumitrescu]{Roxana Dumitrescu}
\author[Ferrari]{Giorgio Ferrari}
\author[Xu]{Renyuan Xu}
\thanks{J. Dianetti: Department of Economics and Finance, University of Rome Tor Vergata. Email: \href{mailto:jodi.dianetti@uniroma2.it}{jodi.dianetti@uniroma2.it}}
\thanks{R. Dumitrescu: ENSAE-CREST, Institut Polytechnique de Paris. Email: \href{mailto:roxana.dumitrescu@ensae.fr}{roxana.dumitrescu@ensae.fr}}
\thanks{G. Ferrari: Center for Mathematical Economics, Bielefeld University. Email: \href{mailto:giorgio.ferrari@uni-bielefeld.de}{giorgio.ferrari@uni-bielefeld.de}}
\thanks{R. Xu: Department of Management Science and Engineering, Stanford University. Email: \href{mailto:renyuanxu@stanford.edu}{renyuanxu@stanford.edu}}

\date{\today}

\numberwithin{equation}{section}

\begin{document}

\begin{abstract}
Many problems in economics, finance, and operations research involve deciding when to stop a stochastic process, under limited model knowledge and competition from other agents. We study continuous-time mean-field games of optimal stopping algorithmically, using the entropy regularization of \cite{dianetti2025entropy}. First, the regularization yields Lipschitz continuity of the best-response map and its contractivity when the interaction is weak relative to the temperature. Second, we develop actor--critic and direct boundary methods for learning equilibria from observed paths and rewards. The latter, a new approach to free-boundary learning, minimizes the residual of an integral condition, with gradients computed via Malliavin calculus. Third, we establish convergence rates: in the contractive case, best-response iteration and the fictitious play  converge exponentially and polynomially, respectively; in the Lasry--Lions monotone regime, fictitious play achieves $O(n^{-1})$ exploitability and $O(n^{-1/2})$ strategy error. 
These rates quantify how best-response errors affect equilibrium learning. Numerically, direct boundary learning reduces exploitability faster than actor--critic.

\end{abstract} 

\maketitle  


{\textbf{OR/MS subject classifications}}:
Games/group decisions; Dynamic programming/optimal control.

\section{Introduction}

Mean-field games (MFGs) of optimal stopping describe strategic timing decisions in large populations. A \textit{representative agent} chooses when to stop so as to maximize an expected payoff that depends on the population, for example through the fraction of agents still active, while treating the population flow as given. At equilibrium, the stopping rule that is optimal for this flow, once adopted by all agents, reproduces the flow itself.
Such games arise whenever many agents face similar timing decisions and their aggregate behavior feeds back into individual payoffs. Examples include exit and investment in energy markets (see e.g. \cite{aid2020entry}, \cite{dumitrescu2024energy}), where producers' timing affects electricity prices, and bank-run models, where the timing of withdrawals can trigger default (see e.g. \cite{carmona.delarue.lacker.2017.timing}, \cite{dianetti2026latent}, and \cite{nutz2018stopping}). In these settings, an equilibrium is therefore a stopping rule that is both individually optimal and consistent with the population behavior it generates.
Mathematically, an equilibrium is determined as a fixed point of the best-response map, which associates to any stopping strategy adopted by the population the optimal stopping decision of the representative agent.

When the model coefficients are unknown, learning such an optimal-stopping equilibrium as a fixed point of the best-response map raises two main challenges. First, one must design a model-free procedure to learn individual best responses. The discrete nature of the stop-or-continue decision complicates the direct application of gradient-based methods~\cite[Section~2.2]{becker.cheridito.jentzen.2019deep}. Second, one must establish convergence rates for fixed-point learning schemes such as best-response iteration and fictitious play~\cite{dumitrescu.leutscher.tankov.2022linear,perrin2020fictitious} and quantify the error that arises when exact best responses are replaced by approximate ones.

To address both challenges, we work with the entropy-regularized formulation introduced in \cite{dianetti2025entropy}, which encourages randomization through an entropy term weighted by $\lambda>0$. This randomization addresses the sparse feedback from binary stopping decisions, so the expected payoff provides a learning signal that varies continuously with the stopping probability. Besides encouraging exploration~\cite{dianetti2024exploratory}, this regularization convexifies the representative player optimization problem, paving the way for gradient-based methods and providing the stability of best responses that underlies our convergence analysis:
All of our later results depend directly (often explicitly) on choosing $\lambda>0$.

\subsection{Our contributions.}
We make three main contributions, concerning stability, individual best-response learning, and convergence of equilibrium-learning algorithms.

\subsubsection*{Contraction criterion.}
We establish Lipschitz stability of the population best-response map, with Lipschitz constant bounded by $L/\lambda$, where $L$ measures the strength of the population coupling. This yields the explicit contraction criterion $L/\lambda<1$ and allows us to quantify how errors in learned individual responses propagate through population updates. The relevance of this result also lies in its conceptual simplicity. Contractive arguments have played a central role in the analysis of MFGs since their introduction (see \cite{HuangMalhameCaines06}), but have so far been largely unavailable for MFGs of optimal stopping. Our criterion makes such arguments applicable to entropy-regularized MFGs of optimal stopping, with the transparent interpretation that the regularization parameter $\lambda$ must be sufficiently large relative to the interaction strength $L$. Moreover, contractive regimes provide a standard benchmark for convergence analysis in algorithmic game theory (see e.g. \cite{guo.hu.xu.zhamg.2019learning}) and are particularly useful in the absence of additional structural assumptions, such as monotonicity or supermodular structure of the game, as they provide a direct route to uniqueness and convergence.

\subsubsection*{Algorithmic contribution.}
We develop two methods for learning individual best responses: an actor--critic method (AC) and a new direct boundary learning method (DB). To our knowledge, our AC is the first actor--critic method for continuous-time, entropy-regularized MFGs of optimal stopping. Our main algorithmic contribution is DB, a standalone method for learning free boundaries in optimal stopping and related singular control problems. Rather than estimating a value function, DB fits the stopping boundary directly by minimizing the residual of an integral condition satisfied by the optimal boundary. When model coefficients are known, we derive its gradient using Malliavin integration by parts while retaining the discontinuous stopping indicator; when they are unknown, both AC and DB can be implemented from observed state paths and rewards.
The two new methods presented in this paper provide an alternative to the algorithm proposed in \cite{dianetti2024exploratory}, which uses a second derivative of the policy value to update the stopping boundary in a single-agent problem.


\subsubsection*{Convergence guarantees for best-response iteration and fictitious play.}
Our main theoretical contribution is a finite-iteration analysis of equilibrium learning, with exact and approximate best responses, of both the best-response iteration and the fictitious play. 
Under Lasry--Lions monotonicity, we obtain, to our knowledge, the first finite-iteration bounds on both exploitability and strategy error for fictitious play in continuous-time, entropy-regularized MFGs of optimal stopping. After $n$ iterations of exact fictitious play, exploitability is of order $O(n^{-1})$, while both the averaged strategy and the best response to its induced flow converge to the unique regularized equilibrium at rate $O(n^{-1/2})$ in discounted $L^2$ distance (Theorem~\ref{theorem exact FP}). Earlier results established only qualitative convergence in regularized and unregularized stopping games \cite{dianetti2025entropy,dumitrescu.leutscher.tankov.2022linear,luo.shen.tong.zhou.2026fictitious}.
Under the contractivity condition $L/\lambda<1$, both exact schemes converge from any initial strategy to the unique regularized equilibrium: geometrically for best-response iteration and polynomially for fictitious play (Theorems~\ref{theorem Best response existence uniqueness and BR} and~\ref{theorem FP convergence contraction}). 

The newly established convergence rates, together with the known asymptotic convergence results for supermodular MFGs (see \cite{dianetti2025entropy, dianetti.ferrari.fischer.nendel.2022unifying}), are summarized below.

\begin{table}[H]
\centering
\begin{tabular}{l|c|c}
\hline
 & best-response iteration & fictitious play \\
\hline
Contractivity
& $\mathcal O ( {L}/{\lambda} )^n$ (see Theorem \ref{theorem Best response existence uniqueness and BR})
& $\mathcal O (n^{- (1- L/{\lambda})})$ (see Theorem \ref{theorem FP convergence contraction})\\
\hline
Monotonicity
& No guaranteed convergence
& $\mathcal O (n^{-1/2})$ (see Theorem \ref{theorem exact FP}) \\
\hline
Supermodularity
& Asymptotic convergence $e_n$ (see \cite{dianetti.ferrari.fischer.nendel.2022unifying})
& Asymptotic convergence $e_n$ (see \cite{dianetti2025entropy}) \\
\hline
\end{tabular}
\caption{Convergence rates, contractivity and structural assumptions.}
\label{tab:convergence_comparison}
\end{table}

We then quantify how errors in approximate best responses accumulate. 
Let $\varepsilon_k$ bound the discounted $L^2$ distance between the learned and exact best responses at iteration $k$. 
A uniform payoff loss of at most $\Delta_k$ implies $\varepsilon_k=\sqrt{2\Delta_k/\lambda}$. 
Under contractivity, a uniform tolerance $\varepsilon_k=\mathcal O(\delta)$ keeps the accumulated error of order $\delta$, independently of the number of population updates.
We also obtain error schedules under monotonicity and supermodularity. 
The following table summarizes sufficient conditions that $\varepsilon_k$ must satisfy in order to achieve a certain error, of target $\delta$, after $n$ iterations (where $e_n$ denotes the asymptotic convergence error in the supermodular regime as in the previous table).
{
\begin{table}[H]
\centering
\begin{tabular}{l|c|c}
\hline
 & best-response iteration & fictitious play \\
\hline
Contractivity
& error $\delta$ if $\varepsilon_k =\mathcal O ( \delta )$
& error $\delta$ if $\varepsilon_k =\mathcal O ( \delta )$ \\
\hline
Monotonicity
& \makecell{No guaranteed\\ convergence}
& \makecell{error $\delta$ if \\
$\begin{cases}
\varepsilon_k =\mathcal O (\delta k^{-1}), & L/\lambda = 1 \\ \varepsilon_k = \mathcal O\big( \delta ( L/\lambda)^{-(n-k)}/ k \big), &L/\lambda > 1 
\end{cases}$} \\
\hline
Supermodularity
& \makecell{error $\delta+ e_n$ if \\ 
$\varepsilon_k = \mathcal O\big( \delta ( L/\lambda)^{-(n-k)} k^{-2} \big), \ L/\lambda \geq 1$} 
& \makecell{error $\delta+ e_n$ if  \\ 
$\begin{cases} 
\varepsilon_k =\mathcal O (\delta k^{-1}), & L/\lambda = 1 \\ \varepsilon_k = \mathcal O\big( \delta ( L/\lambda)^{-(n-k)} k^{-1} \big), &L/\lambda \geq 1
\end{cases}
$}\\
\hline
\end{tabular}
\caption{Error bound analysis, contractivity and structural assumptions, summarizing Theorems 
\ref{theorem error bound contractive BR}, \ref{theorem error bound contractive FP}, \ref{theorem error bound FP monotone}, 
\ref{theorem error bound supermod BR}, and \ref{theorem error bound FP supermodular} when $\kappa=1$.}
\label{tab:convergence_comparison2}
\end{table}
}
\normalsize
Finally, our numerical experiments show that both AC and DB recover a PDE benchmark and perform similarly when the model coefficients are known. With observed data, DB reduces the measured gains from unilateral deviations faster than AC, possibly because it avoids the additional approximation error introduced by the critic's value-function estimation.

\subsection{Related literature}
MFGs with optimal stopping have been studied through probabilistic formulations \cite{carmona.delarue.lacker.2017.timing, dianetti2025entropy, dianetti.ferrari.fischer.nendel.2022unifying, nutz2018stopping}, obstacle problems \cite{Bertucci}, and occupation measures \cite{bouveret.dumitrescu.tankov.20, dumitrescu2021control}.
Further probabilistic approaches include weak equilibria and master equations \cite{possamai.talbi.2025stopping} and a characterization of randomized equilibria through forward--reflected backward stochastic systems of McKean-Vlasov type \cite{cosso.dandolfi.dumitrescu.2026stopping}.

For equilibrium computation, the analysis of fictitious play algorithms in MFGs with regular controls was initiated in \cite{CardaliaguetHadikhanloo17} using PDE methods.
Later on, there have been significant research in this direction, we mention in particular \cite{perrin2020fictitious} and the survey \cite{lauriere.Perrin.Geist.Pietquin.2022learning}.
In MFGs of optimal stopping, 
convergent fictitious-play methods use linear programming \cite{dumitrescu.leutscher.tankov.2022linear} or finite differences \cite{luo.shen.tong.zhou.2026fictitious}.
Dianetti, Dumitrescu, Ferrari and Xu \cite{dianetti2025entropy} introduce an entropy-regularized singular-control formulation and establish equilibrium existence and convergence results for fictitious play.
In contrast, we give finite-iteration bounds for fictitious play and quantify how errors in individual best responses affect equilibrium accuracy.
Convergence rates were previously obtained only for finite state MFGs with regular controls in  \cite{perrin2020fictitious}, and only in terms of the exploitability.

For single-agent optimal stopping, early learning methods include simulation-based value approximation \cite{tsitsiklis.vanroy.1999stopping} and least-squares policy iteration \cite{li.szepesvari.schuurmans.2009exercise}.
Becker, Cheridito and Jentzen \cite{becker.cheridito.jentzen.2019deep} learn neural stopping policies directly from simulated paths.
In continuous time, randomized stopping and entropy regularization lead to intensity-based learning \cite{dong2024randomized}, martingale methods \cite{dai.sun.xu.zhou.2026stopping}, and singular-control actor--critic methods \cite{dianetti2024exploratory}.
Bo, Huang and Wang \cite{bo.huang.wang.2026stopping} develop a model-free approach based on stopping intensities and the stochastic maximum principle, while Borsa and Ludkovski \cite{borsa.ludkovski.2026stopping} learn a stopping boundary using deep reinforcement learning.
Our new direct boundary method instead fits an integral condition and uses Malliavin calculus to compute gradients when the model coefficients are known.

For interacting stopping problems, Yu, Zhang, Zhang and Zhou \cite{yu.zhang.zhang.zhou.2026stopping} establish equilibria in major--minor stopping games using entropy regularization.
Chee, Frikha and Li \cite{frikha.li.chee.2025bermudan} develop reinforcement learning for Bermudan stopping problems and game options.
Guo, Talbi and Yan \cite{guo.talbi.yan.2026stopping} study finite-player stopping games using randomized stopping and approximate potential functions, and propose a reinforcement-learning algorithm for unknown model coefficients.
Magnino, Zhu and Lauri\`ere \cite{magnino.zhu.lauriere.2025stopping} develop neural methods for cooperative mean-field optimal stopping.
By comparison, we combine learned best responses with population updates to approximate Nash equilibria in noncooperative mean-field stopping games.

\subsection{General notation} 
\label{sec:notation}
Let  $(E,d)$  a non-empty Polish space. Define the set
$\mathcal P _2^{sub} (E)$ of subprobability measures $\nu$ on the Borel subsets of $E$ such that $\int_E d(z,x_0)^2 \nu(dz) < \infty$, for some (and thus all) $x_0 \in E$.
The space $\mathcal P _2 (E)$ represents the set of elements of $\mathcal P _2^{sub} (E)$ which are probability measures, and it is 
endowed with the Wasserstein distance $d_2$ defined as
\begin{align}\label{probdist}
d_2(\bar \nu, \nu) := \Big( \inf_{\pi \in \Pi(\bar \nu, \nu) } \int_{E \times E} d(\bar z,z)^2 \pi (d\bar z,d z) \Big)^{\frac12},
\end{align}
where $ \Pi(\bar \nu, \nu)$ is the set of $\pi \in  \mathcal P _2 (E \times E)$ which has $\bar \nu$ as first marginal and $\nu$ as second marginal.
Following \cite[Section B]{claisse2023mean}, to define the Wasserstein distance $d^\prime_2$ on $\mathcal{P}^{sub}_2(E)$, we introduce a cemetery point $\partial$ and obtain the enlarged space $\bar{E}:=E \cup \partial$. By defining $d(x,\partial):=d(x,x_0)+1$, we extend the definition of $d$ on $\bar{E}$, in such a way that $(\bar{E},d)$ is still Polish. We define the classical Wasserstein distance $d_2$ on $ \bar{E}$ using the same expression $\eqref{probdist}$. 
The Wasserstein type distance $d_2^\prime$ on $\mathcal{P}^{sub}_2(E)$ is given by
$
d_2^{\prime}(\mu,\nu):=d_2(\bar{\mu},\bar{\nu}),
$
where 
$\bar{\mu}(\cdot):=\mu(\cdot \cap E)+(1-\mu(E))\delta_{\partial},\,\,\ \bar{\nu}(\cdot):=\nu(\cdot \cap E)+(1-\nu(E))\delta_{\partial}. $
{Analogously, denoting by $d_1$ the $1$-Wasserstein distance on $\bar E$ (defined as in \eqref{probdist}, with $d(\bar z,z)$ in place of $d(\bar z,z)^2$ and without the square root), we set $d_1^\prime(\mu,\nu):=d_1(\bar\mu,\bar\nu)$ for $\mu,\nu\in\mathcal P_2^{sub}(E)$; note that $d_1^\prime\le d_2^\prime$. When $E=\R^d$, we take $x_0=0$ as reference point, so that $d(x,\partial)=1+|x|$.}
Fix $T>0$. We introduce the set $M_2(E)$ of measurable functions $m:[0,T]\to \mathcal P _2^{sub} (E)$ identified $dt$-a.e.\ on {$[0,T]$}, endowed with the convergence in measure which is induced by the metric
$
d_2^M(m,\nu):=\int_0^T 1 \wedge d_2^\prime(m_t,\nu_t)dt,\,\, m,\nu \in M_2(E).
$
{A sequence $(m^n)_n$ converges to $m$ ($m^n \to m$, in short) if for any $\varepsilon>0$ we have
$
\int_0^T \mathds 1 _{\{ t \, : \, d^\prime_2 (m^n_t,m_t) >\varepsilon \}} dt \to 0.
$
Recall that, for any convergent sequence $m^n \to m$, there exists a subsequence $(m^{n_k})_k$ such that
$
d^\prime_2 ({{m^{n_k}_t}},m_t) \to 0, \quad dt\text{-a.e.}
$
We refer to Appendix B in \cite{dumitrescu.leutscher.tankov.2022linear} for further details.}

\noindent {{Throughout the paper, $C>0$ will denote a generic constant that may change from line to line, which (when appropriate) will also be independent of the converging index.}}





\section{MFGs of optimal stopping and entropy regularization}
\label{sec:preliminaries} 
This section formally introduces the MFG problem with randomization and entropy regularization, leading to a singular control formulation.
Section~\ref{sec:preliminary_assumption} collects the data of the model and the standing assumptions. Section~\ref{sec:optimal_stopping} recalls the MFG of optimal stopping, and Section~\ref{secreg} introduces randomized stopping strategies and the entropy-regularized game, which takes the form of an MFG with singular controls. Section~\ref{sec:contractivity} shows how the regularization yields the Lipschitz continuity of the best-response map, and recalls the structural conditions (monotonicity and supermodularity) under which learning algorithms are known to converge. Finally, Section~\ref{sec:algorithms} introduces the two learning algorithms (best-response iteration and fictitious play with approximate best responses) whose convergence is studied in Section~\ref{sec:fictplay}, while the computation of approximate best responses is the object of Section~\ref{sec:individual-update}.

\subsection{Data of the model}
\label{sec:preliminary_assumption}
Let $T \in (0,\infty)$, $\rho\geq0$ be given and fixed throughout the rest of the paper.
For $d,d_1 \in \mathbb N \setminus \{0\}$, consider the measurable functions
$ b: [0,T] \times \mathbb{R}^{d} \rightarrow \mathbb{R}^{d}, \ \sigma:[0,T] \times \mathbb{R}^{d} \rightarrow \mathbb{R}^{d \times d_1}, \  f :[0,T] \times \mathbb R ^d \times \cP^{sub}_{2} (\mathbb R ^d) \to \mathbb R$, $g : [0,T]\times \mathbb R ^d \times \cP_{2} ([0,T]\times\mathbb R ^d) \to \mathbb R$.
We denote by $\mathcal L_t$ the (spatial) infinitesimal generator of the state process introduced below, i.e.,
\[
\mathcal L_t\varphi(x):=b(t,x)\cdot\nabla\varphi(x)+\tfrac12\operatorname{tr}\big(\sigma\sigma^\top(t,x)D^2\varphi(x)\big),\quad \ t\in[0,T], \ {x \in \R^d}, \quad \varphi\in \mathcal C^2(\R^d),
\]
and  we write $(\partial_t+\mathcal L_t)\varphi(t,x)$ for the time-space generator applied to $\varphi$.

Define
$
M_2:=M_2(\mathbb{R}^d) \text{ and }\mathcal M : = M_2 \times \mathcal P _2 ( [0,T] \times  \R^d ),
$
endowed with the product topology.
Elements of $\mathcal M$ will typically be denoted by couples $(m,\mu)$.

On a complete probability space $(\Omega, \mathcal F, \mathbb P )$, consider a $d_1$-dimensional Brownian motion $W:=(W_t)_t$ and a $\R^d$-valued random variable $x_0$ independent of $W$.
Denote by $\mathbb F ^{x_0,W}:= (\mathcal F ^{x_0,W}_t)_{t}$  the right-continuous extension of the $\P$-completed filtration generated by $W$ and $x_0$.
Let $\mathcal T$ be the set of $\mathbb F ^{x_0,W}$-stopping times $\tau$ such that $\tau\leq T$ a.s.

All the subsequent results will be discussed under the following conditions, which are meant to be standing without any further reference.
We point out that these  requirements are stronger than those needed in \cite{dianetti2025entropy}.
The choice of working under stronger conditions facilitates the exposition of the convergence results of the learning algorithms below.
Generality is beyond the scope of this paper.
\begin{assumption}
    \label{assumption}
    The data of the problem $(x_0,b,\sigma,f,g)$ verify:
    \begin{enumerate}
    \item\label{assumption: integrability x0} $\E [|x_0|^{2}] < \infty $.
    \item\label{assumption: condition b sigma} There exists a constant ${C_{b,\sigma}}>0$ such that
    $$ \begin{aligned}
         & | b(t, x)| + | \sigma (t, x)|  \leq {C_{b,\sigma}} (1+|x|),\quad \forall \ t \in [0,T], \ x \in \mathbb R ^d , \\
        &|b (t, \bar x) - b (t,x)| + |\sigma (t, \bar x) - \sigma (t,x)|  \leq {C_{b,\sigma}} |\bar x - x|, \quad  \forall \ t \in [0,T], \ x, \bar x \in \mathbb R ^d.
    \end{aligned}
    $$
    \item\label{assumption: condition f g} There exists a constant $K>0$ such that
    $$
    \begin{aligned}
    |f(t,x,m)| &\leq K \Big(1+|x|^2+ \int_{\R^d} |z|^2m(dz) \Big), \quad \forall \ t\in [0,T], \ x\in \mathbb R ^d , \ m\in \cP_2^{sub} (\R^d),\\
    |{g(t,x,\mu)}| &\leq K \Big(1+|x|^2+ \int_{[0,T] \times \R^d} |z|^2\mu(ds,dz) \Big), \quad \forall \ t\in [0,T], \ x\in \mathbb R ^d , \ \mu \in \cP_2 ([0,T] \times \R^d).
    \end{aligned}
    $$
    \item\label{assumption: f} The function $f$ is continuous, and there exists a constant $\lip(f) < \infty$ such that
$$
|f (t,x, m' ) - f (t,x, m ) | \leq \lip (f)\, {d_1'} (m', m ), \quad \forall \ t\in [0,T], \ x\in \mathbb R ^d , \ m',m \in \cP_2^{sub} (\R^d).
$$
\item\label{assumption: g} We have $g(t, x,\mu)= \tilde g (t, x , \langle \psi, \mu\rangle )$, {where $\langle \psi,\mu\rangle:=\int_{[0,T]\times\R^d}\psi(s,z)\,\mu(ds,dz)$,} for some functions {$\tilde g:[0,T]\times\R^d\times\R\to\R$ with $\tilde g(\cdot,\cdot,y)\in\mathcal C^{1,2}([0,T]\times\R^d)$ for every $y\in\R$,} and $\psi \in \mathcal C^{1,2} ([0,T] \times \R^d)$ such that, {with $\mathcal G:=\partial_t+\mathcal L_t-\rho$ (that is, $\mathcal Gg(t,x,\mu):=(\partial_t+\mathcal L_t-\rho)g(\cdot,\cdot,\mu)(t,x)$),} there  exist  constants $\lip(g), \lip ({\mathcal G} g)  < \infty$ such that
$$
\begin{aligned}
    |g(T,x, \mu ) - g (T,x,\mu' )|  & \leq \lip (g) | \langle \psi, \mu -\mu' \rangle |, \quad \forall \ x\in \mathbb R ^d , \ \mu',\mu \in \cP_2 ([0,T] \times \R^d), \\
    |{\mathcal G} g(t,x, \mu ) - {\mathcal G} g (t,x,\mu' )| & \leq \lip ({\mathcal G} g) | \langle \psi, \mu -\mu' \rangle |,
    \quad \forall \ t\in [0,T], \ x\in \mathbb R ^d , \ \mu', \mu \in \cP_2 ([0,T] \times \R^d).
\end{aligned}
$$
Moreover, ${\|(\partial_t+\mathcal L_t)\psi\|_\infty:=}\sup_{(t,x)\in[0,T] \times \mathbb R ^d} | {(\partial_t+\mathcal L _t)} \psi {(t,x)} | < \infty$.
\end{enumerate}
\end{assumption}

\subsection{The MFG of optimal stopping}\label{sec:optimal_stopping}
Consider the MFG in which, for a given population behavior $(m,\mu)\in\mathcal M$, the representative player maximizes, over $\tau\in\mathcal T$, the discounted profit functional
\begin{equation}
\label{eq}
\begin{aligned}
     J(\tau,m,\mu) &:= \mathbb{E}\left[\int_{0}^{\tau}e^{-\rho t} f\left(t, X_{t}, m_{t}\right)\,d t + e^{-\rho\tau}g\left(\tau,X_{\tau}, \mu\right)\right], \\
\text{subject to } dX_t &= b(t, X_t )dt + \sigma (t,X_t) dW_t, \ t \in [0,T], \  X_0 =x_0.
\end{aligned}
\end{equation}
Under Assumption \ref{assumption}, standard estimates on solutions to stochastic differential equations ensure that the profit functional above is well-posed. Furthermore, there exists $\tau^* \in \mathcal{T}$ maximizing $J(\cdot, m, \mu)$ for given and fixed $(m,\mu) \in \mathcal{M}$; we refer the interested reader to Appendix D in \cite{karatzas.shreve.98.finance} for further details.

An \textit{{{MFG}} equilibrium (MFGE)} with strict stopping is a triple $(\hat \tau, \hat m, \hat \mu)  \in  \mathcal{T} \times \mathcal{M}$ such that
\begin{equation}\label{eq def equilibrium OS MFG}
\begin{cases}
&  \hat \tau \in \argmax_{\tau \in \T}J(\tau , \hat m,\hat \mu),\\ 
&\hat m_{t}(A)=\mathbb{P}\left( X_{t} \in A, t< \hat \tau\right), \quad \forall A \in \mathcal{B}\left(\R^d\right), \  t \in[0, T],\\
& \hat \mu\left([0,t]\times B \right)=\mathbb{P}\left(X_{\hat \tau} \in B, \hat \tau \leq t\right), \quad \forall B \in \mathcal{B}\left(\R^d\right), \ t \in [0, T].
\end{cases}
\end{equation}
The first condition is the optimality condition, while the second and the third  condition correspond to the so-called consistency conditions.
Here, $\hat m_t$ is the (sub-probability) distribution of the players who have not stopped by time $t$, while $\hat\mu$ is the joint distribution of the stopping times and of the stopping positions.
Existence of such an equilibrium might fail in natural examples (see e.g. Proposition 1.3 in \cite{Bertucci}).
However, equilibria to the game exist in mixed/randomized strategies (see Remark \ref{remark lambda 0} below).

\subsection{Entropy-regularized MFGs of OS}
\label{secreg}
In order to study algorithms learning the MFGE, we consider the entropy regularization introduced in  \cite{dianetti2025entropy},  which consists in modifying the game in two ways.

First, we introduce mixed (i.e., randomized) stopping strategies. A randomized stopping time may use, besides the information generated by $(x_0,W)$, an independent source of randomness, and it can be described through the conditional probability $\xi_t$ that the player has stopped by time $t$. 
The resulting processes are elements of the set
\begin{align*}
    \A:= \big\{ \xi : & \, \Omega \times[0, T] \to [0,1], \text{ $\F^{x_0,W}$-adapted, nondecreasing, c\`adl\`ag, with $\xi_{0-}=0$ and $\xi_T =1$} \big\}.
\end{align*}
We will refer to elements of $\A$ as to singular controls.
Conversely, every $\xi\in\A$ is the conditional distribution function of a randomized stopping time. Indeed, up to enlarging the probability space, let $U$ be a random variable which is uniformly distributed on $[0,1]$ and independent of $(x_0,W)$, and set
$
\tau^\xi := \inf \left\{t \in [0,T] \, | \, \xi_{t}> U \right\}$, 
with the convention $ \inf\emptyset=T$.
By right-continuity of $\xi$, we have $\{\xi_t>U\}\subset\{\tau^\xi\le t\}\subset\{\xi_t\ge U\}$, so that the independence of $U$ from $\mathcal F^{x_0,W}_T$ yields
\begin{equation}\label{eq conditional law randomized stopping time}
\mathbb{P}\big(\tau^\xi\leq t\,\big|\,\mathcal F_T^{x_0,W}\big)=\xi_t, \qquad t\in[0,T];
\end{equation}
that is, $\xi_t$ is the conditional probability of stopping by time $t$ (and, since $\xi_t$ is $\mathcal F^{x_0,W}_t$-measurable, the same holds when conditioning on $\mathcal F^{x_0,W}_t$). Pure strategies $\tau\in\T$ correspond to $\xi_t=\mathds 1_{\{\tau\le t\}}$, in which case $\tau^\xi=\tau$ a.s.
In the MFG of OS with randomized strategies, players choose strategies in the set $\A$ instead of $\mathcal T$.
Since $\A$ is a convex subset of $L^2(\Omega\times[0,T])$, we endow it with the (discounted) norm
\begin{equation}\label{eq norm A}
\|\xi\|_2:=\bigg(\E \bigg[ \int_0^Te^{-\rho t}|\xi_t|^2\,dt \bigg] \bigg)^{1/2},\qquad\text{so that }\ \|\xi\|_2\le\sqrt T\ \text{ for every }\xi\in\A.
\end{equation}

Secondly, in order to encourage randomized equilibrium strategies and obtain robustness of the optimal strategy with respect to $(m, \mu)$, {we} introduce an entropy-regularized version of the discounted profit functional $J$.
To do so, {we} consider a general entropy function $\mathcal E : [0,1] \to [0,\infty)$, which is assumed to be {continuous on $[0,1]$ and differentiable on $[0,1)$}, with maximum in $(0,1)$ and $\kappa$-concave for some $\kappa >0$, meaning that
\begin{equation}
    \label{eq assumption entropy}
    {\mathcal E\big((1-\theta)y+\theta\bar y\big)\geq(1-\theta)\,\mathcal E(y)+\theta\,\mathcal E(\bar y)+\frac{\kappa}{2}\,\theta(1-\theta)|\bar y-y|^2,\qquad \forall\, y,\bar y\in[0,1],\ \theta\in[0,1].}
\end{equation} 
{Since $\mathcal E$ is continuous on $[0,1]$ and differentiable on $[0,1)$, \eqref{eq assumption entropy} is equivalent to the first-order condition}
\begin{equation*}
    \label{eq assumption entropy derivative}
    \frac{\kappa}2 |\bar y - y|^2 \leq \mathcal E(\bar y) - \mathcal E( y)
+ \mathcal E ' (\bar y) (y - \bar y), \quad \forall\, {\bar y\in[0,1),\ y \in [0,1]} .
\end{equation*}
For {the} cumulative residual entropy \cite{rao.chen.vemuri.wang.2004cumulative,dianetti2024exploratory}, take $\mathcal E(z)=-(1-z)\log(1-z)$, with $0\log0=0$. {Since $\mathcal E$ is continuous on $[0,1]$ and $\mathcal E''(z)=-1/(1-z)\le-1$ on $[0,1)$, it satisfies \eqref{eq assumption entropy} with $\kappa=1$; its maximum $e^{-1}$ is attained at $z=1-e^{-1}$.}
We also refer to \cite{han2023choquet} for examples related to Choquet integrals.

For a temperature parameter $\lambda>0$, for every $(m,\mu)\in\mathcal M$ define the entropy-regularized profit functional
\begin{equation*}
    \label{eq entropy-regularized functional}
    J^{\lambda}(\xi,m,\mu) := \mathbb{E}\bigg[\int_{0}^{T}e^{-\rho t}\left( f (t,X_{t}, m_{t} ) \left(1-\xi_{t}\right) + \lambda \mathcal E \left( \xi_{t}\right) \right)\,d t+\int_{[0,T]}e^{-\rho t}g(t,X_{t}, \mu)\,d \xi_{t}\bigg],
\end{equation*}
for $\xi \in \mathcal A$.
Here,  for a generic continuous process $Y:=(Y_t)_t$ we have set
$
\int_{[0,T]} Y_s d \xi_{s} := Y_0 \xi_0 + \int_{{(0,T]}} Y_s d\xi_s.$
For $(m,\mu)\in\mathcal M$, define the best-response map 
$$
R^\lambda(m, \mu) := \argmax_{\xi\in\A} J^\lambda (\xi,m, \mu).
$$
Since $\lambda >0$, the map $\xi \mapsto J^\lambda(\xi ,  m, \mu)$ is strictly concave (see Remark~\ref{remark role lambda}), so that $R^\lambda (m,\mu)$ is a singleton (up to indistinguishability; nonemptiness follows from classical arguments based on Koml\'os' compactness and on the upper semicontinuity of $J^\lambda(\cdot,m,\mu)$).

The functional $J^\lambda$ defines the entropy-regularized MFG with singular controls ($\lambda$-MFG, in short).
An equilibrium to the $\lambda$-MFG is a triple $(\hat \xi ^\lambda, \hat m^\lambda, \hat \mu^\lambda)\in\A\times\mathcal M$ such that
\begin{equation}\label{eq def equilibrium SC lambda MFG}
\begin{cases}
&\hat \xi ^\lambda   \in \argmax_{\xi \in \mathcal A}J^\lambda (\xi ,\hat m^\lambda, \hat \mu^\lambda),\\ 
& \hat m_{t}^\lambda(A) =\mathbb{E}[ \mathds{1}_{ \{X_{t} \in A \}}(1-\hat \xi^\lambda_t)], \quad \forall A \in \mathcal{B}\left(\R^d\right), \  t \in[0, T],\\
& 
\hat \mu^\lambda([0, t] \times B) =\mathbb{E}\big[\int_{[0,t]} \mathds{1}_{\left\{X_{s} \in B\right\}} d \hat \xi^\lambda_{s} \big], \quad \forall B \in \mathcal{B}\left(\R^d\right), \  t \in[0, T]. 
\end{cases}
\end{equation}
We will often refer to an equilibrium of the $\lambda$-MFG as a $\lambda$-MFGE.
Existence and uniqueness of a $\lambda$-MFGE are studied in \cite{dianetti2025entropy} (also in the case $\lambda =0$).
 
Given a strategy $\xi\in\A$ used by all the players, the induced population flow is described by the population map $\Gamma:\mathcal A\to\mathcal M$, $\Gamma(\xi):=(m^\xi,\mu^\xi)$, where, for $t\in[0,T]$ we set
\begin{equation}\label{eq consistency singular control}
m_t^\xi(A)=\mathbb E \left[\mathds1_{\{X_t\in A\}}(1-\xi_t)\right], \ A\in\mathcal B(\mathbb R^d), \quad 
\mu^\xi([0,t]\times B) =\mathbb E\bigg[\int_{[0,t]}\mathds1_{\{X_s\in B\}}\,d\xi_s\bigg], \ B\in\mathcal B(\mathbb R^d).
\end{equation}
By \eqref{eq conditional law randomized stopping time}, $m^\xi_t(A)=\P(X_t\in A,\ t<\tau^\xi)$ and $\mu^\xi([0,t]\times B)=\P(X_{\tau^\xi}\in B,\ \tau^\xi\le t)$. Thus, as in \eqref{eq def equilibrium OS MFG}, $m^\xi_t$ is the distribution of the players who are still in the game at time $t$ and $\mu^\xi$ is the joint distribution of stopping times and stopping positions, when all players use the randomized stopping time $\tau^\xi$. 
In this notation, a  $\lambda$-MFGE is a triple $(\hat \xi ^\lambda, \hat m^\lambda, \hat \mu^\lambda)\in\A\times\mathcal M$ such that $\hat \xi^\lambda \in R^\lambda(\hat m^\lambda,\hat \mu^\lambda) $ and $ (\hat m^\lambda,\hat\mu^\lambda)=\Gamma(\hat\xi^\lambda)$. 
When $\lambda>0$, this means that $\hat \xi ^\lambda= R ^\lambda (\Gamma (\hat \xi^\lambda))$; that is, $\hat\xi^\lambda$ is a fixed point of the map $R^\lambda \circ \Gamma:\A\to\A$.
\begin{remark}[The case $\lambda = 0$]
\label{remark lambda 0}
{By \eqref{eq conditional law randomized stopping time} and Fubini's theorem,} with slight abuse of notation {(as $\tau^\xi$ is not an $\F^{x_0,W}$-stopping time)}, we can also evaluate $J$ in \eqref{eq} at randomized stopping times, which gives
$
J(\tau^\xi,m,\mu) = J^0(\xi,m,\mu)
$.
Moreover, {as observed above, $\Gamma(\xi)$ is the population flow generated by $\tau^\xi$ in the consistency conditions in \eqref{eq def equilibrium OS MFG}.}
Thus, the equilibrium concept defined in \eqref{eq def equilibrium SC lambda MFG} for the $0$-MFG is equivalent to the notion of equilibrium in mixed strategies for the MFG.
Theorem 3.6 in \cite{dianetti2025entropy} ensures the existence of such an equilibrium.

The $0$-MFG is very closely related to those studied in \cite{bouveret.dumitrescu.tankov.20,dumitrescu2021control,dumitrescu.leutscher.tankov.2022linear}, using a linear programming approach. A rigorous relation between   {mixed stopping strategies}  and the occupation measures arising in the linear-programming approach is provided in \cite{roxanaetal}.
\end{remark}

\begin{remark}[The role of $\lambda>0$]
\label{remark role lambda}
All the terms in $J^\lambda(\cdot,m,\mu)$, except the entropy term, are affine in $\xi$. Hence, for $\lambda>0$, \eqref{eq assumption entropy} implies that $\xi\mapsto J^\lambda(\xi,m,\mu)$ is $\lambda\kappa$-strongly concave on $\A$ with respect to the discounted norm $\|\cdot\|_2$ in \eqref{eq norm A} (whose weight $e^{-\rho t}$ matches the discount factor of the entropy term in $J^\lambda$), i.e.,
\[
J^\lambda((1-\theta)\xi+\theta\zeta,m,\mu)\ge(1-\theta)J^\lambda(\xi,m,\mu)+\theta J^\lambda(\zeta,m,\mu)+\frac{\lambda\kappa}{2}\,\theta(1-\theta)\|\xi-\zeta\|_2^2,\quad \xi,\zeta\in\A,\ \theta\in[0,1].
\]
This is the key effect of the regularization, and it is used throughout the paper:
\begin{enumerate}[label=(\roman*)]
\item the best response $R^\lambda(m,\mu)$ is unique;
\item the payoff grows quadratically around the best response (Proposition~\ref{prop:payoff-response-error}), so that a small payoff gap implies closeness in $\|\cdot\|_2$; this allows one to translate the accuracy of a learned response, measured in terms of payoffs, into the error bound \eqref{eq error best response RL};
\item the map $R^\lambda\circ\Gamma$ is Lipschitz continuous (Lemma~\ref{lemma best response Lipschitz}), which is the central ingredient of the error analysis of Section~\ref{sec:fictplay}. Such a regularity is due to the entropy regularization, as is evident from the proof of Lemma~\ref{lemma best response Lipschitz}: for $\lambda=0$, the best response is in general set-valued, and no Lipschitz property can be expected;
\item for the cumulative residual entropy, the optimal boundary of Section~\ref{sec:individual-update} is strictly positive (Remark~\ref{rem:boundary properties}): best-responding players never stop with conditional probability one before time $T$, i.e., they keep exploring.
\end{enumerate}
The price to pay is a bias: $\lambda$-MFGEs differ from those of the original game. By Remark~\ref{remark lambda to 0}, they converge to randomized equilibria of the MFG as $\lambda\downarrow0$ while the Lipschitz constant $L/(\lambda\kappa)$ in Lemma~\ref{lemma best response Lipschitz} blows up. 
\end{remark}

\begin{remark}[The limit $\lambda \to 0$]{\label{remark lambda to 0}}
It is important to recall from Theorem 3.10 in \cite{dianetti2025entropy} {that} any family  $(\hat \xi ^ \lambda)_{\lambda >0}$ of $\lambda$-MFGEs converges, up to a subsequence {and in the sense of \cite[Theorem 3.10]{dianetti2025entropy}}, to a randomized {equilibrium} $\xi$ of the MFG in \eqref{eq def equilibrium OS MFG} {(i.e., to an equilibrium of the $0$-MFG)} as $\lambda \to 0$.
\end{remark}

\subsection{Contractivity and structural assumptions on the game}\label{sec:contractivity}
The convergence of the algorithms in games typically depends either on the contractivity of the best-response map, or on structural conditions on the data, which have interpretations in terms of strategic incentives.

We first discuss the contractivity property.
Our analysis hinges on the Lipschitz continuity of the (exact) best-response map $R^\lambda \circ \Gamma$, which is a consequence of our entropy regularization with strictly positive temperature parameter.
The following lemma states this result, taking care of differentiating the roles of the chosen temperature parameter $\lambda$, of the concavity $\kappa$ of the chosen entropy function $\mathcal E$, and of the regularity of the data of the original problem.
The proof is given in Appendix \ref{section auxiliary results}.
\begin{lemma}
    \label{lemma best response Lipschitz}
    Assume $\lambda >0$, then the best-response map $R^\lambda \circ \Gamma $ is Lipschitz. In particular,
    $$
    \| R^\lambda( \Gamma(\xi)) -R^\lambda( \Gamma( \xi'))\|_2 \leq \lip(R^\lambda)  \| \xi - \xi'\|_2,
    \quad \text{where} \quad
    \lip(R^\lambda) := \frac L {\lambda \kappa} ,
    $$
    and $L$ is defined as
    \begin{align}\label{constL}
    L:=
\lip(f)  \Big( \E \Big[ \sup_{t \in [0,T]} {(1+|X_t|)^2} \Big] \Big)^{\frac12}
+T{e^{\rho T/2}} \lip ({\mathcal G} g)  \| {(\partial_t+\mathcal L _t)} \psi \|_\infty . 
    \end{align}
    If $\frac L{\lambda \kappa} <1$, then the best-response map $R^\lambda \circ \Gamma $ is a contraction.
\end{lemma}

We next discuss two structural conditions which are substantially different from our Assumption \ref{assumption}, which instead only requires regularity and growth behavior on the model's data.
The first structural assumption that we discuss is a monotonicity condition in the spirit of Lasry-Lions.
This condition means that players tend to spread their strategies, and implies the uniqueness of the $\lambda$-MFGE (see Theorem 3.9 in \cite{dianetti2025entropy}).
\begin{assumption}[Monotonicity]\label{assumption monotonicity}
For all $\xi,\bar\xi\in\A$,
    $
    J^{\lambda}(\xi, m^{\xi},\mu^{\xi}) - J^{\lambda}(\bar \xi, m^{ \xi},\mu^{\xi}) - ( J^{\lambda}(\xi, m^{\bar \xi},\mu^{\bar{\xi}}) - J^{\lambda}(\bar\xi, m^{\bar \xi}, \mu^{\bar{\xi}})) \leq  0.
    $
\end{assumption}
The second structural {condition} is the supermodularity condition, which is {in a sense opposite to} the Lasry-Lions monotonicity.
In the supermodular regime, players have a strategic incentive in imitating each other's strategies.
A relevant consequence is that the set of $\lambda$-MFGEs has {an earliest and a latest equilibrium, with respect to the order $\xi\leq\bar\xi$ if and only if $\xi_t\le\bar\xi_t$ for all $t\in[0,T]$, $\P$-a.s.\ (note that $\xi\leq\bar\xi$ implies $\tau^{\bar\xi}\le\tau^\xi$, i.e., $\bar\xi$ stops earlier)}
(see Theorem 4.6 in \cite{dianetti2025entropy}).
\begin{assumption}[Supermodularity]\label{assumption supermod}
The following hold true:
\begin{enumerate}
\item\label{assumption supermod: supermod}  For each \( (t, x) \in [0, T] \times \mathbb{R}^d \), the function \( f(t, x, \cdot) \) is nondecreasing with respect to the measure argument in the following sense: for any two measures \( m, \bar{m} \in \mathcal P _2^{sub} (\R^d) \), if \( m(A) \leq \bar{m}(A) \) for all \( A \in \mathcal{B}(\mathbb{R}^d) \), then
$
f(t, x, m) \leq f(t, x, \bar{m}).
$
\item\label{assumption supermod: supermod g} We have  $(\partial _t + \mathcal L{_t})  \psi \geq 0$ and $y \mapsto {(\partial_t+\mathcal L_t-\rho)\tilde g(\cdot,\cdot,y)(t,x)}$ is nondecreasing for any $t \in [0,T], \ x \in \R^d$.
\end{enumerate}
\end{assumption}

\subsection{Best-response iteration and fictitious play with approximate best response}\label{sec:algorithms}
The objective of the paper is to learn the equilibrium strategy $\hat \xi^\lambda$ as a fixed point of $R^\lambda \circ \Gamma$ with a model free algorithm.
This poses two main challenges:
\begin{enumerate}
    \item Define a model free algorithm, returning a strategy $\RL^\lambda_{\eps}(m, \mu) $  which approximates the true $R^\lambda (m,\mu)$ with some error $\varepsilon${; this is the object of Section~\ref{sec:individual-update}, which provides model-based and model-free procedures to compute approximate best responses;}
    \item Investigate the asymptotics of fixed point algorithms, when $R^\lambda$ is replaced by $\RL^\lambda_{\eps}(m, \mu) ${; this is the object of Section~\ref{sec:fictplay}.}
\end{enumerate}

{In order to motivate the discussion of the subsequent sections, we introduce the game theoretical algorithms assuming a best-response model-free algorithm to be given.}  
In particular, we consider a sequence $\beps= (\eps_n)_n$ of errors when computing the best-response map with reinforcement learning; that is, we will consider a family of functions $\RL^\lambda_{\beps} = (\RL^\lambda_{\eps_n})_n$ such that
\begin{equation}
\label{eq error best response RL}
\sup_{ (m,\mu) \in \mathcal{M}}\| \begin{matrix} \RL^\lambda_{\eps_n}(m, \mu) \end{matrix} - R^\lambda(m, \mu)\|_2 \leq \eps_n, \quad   \forall n.
\end{equation}
{Since the algorithms below evaluate $\RL^\lambda_{\eps_n}$ only at flows of the form $\Gamma(\xi)$, it is enough to require \eqref{eq error best response RL} with $\mathcal M$ replaced by $\Gamma(\A)$. Section~\ref{sec:approx-br} discusses how \eqref{eq error best response RL} can be guaranteed through payoff gaps (Proposition~\ref{prop:payoff-response-error}).}

We introduce the following two algorithms:\\
\begin{algorithm}[H]\label{algo 1}
\SetAlgoLined
\KwData{A number of steps $n$ for the equilibrium approximation; a control ${\xi}^{0} \in \mathcal{A}$;}
\KwResult{Approximate MFG Nash equilibrium $\xi^{\beps, n}$}
{Set $\xi^{\beps,0}:=\xi^0$}\;
\For{$k=0, 1, \ldots, n-1$}{
Set $\xi^{\beps,k+1}:=\RL^\lambda_{\eps_{k+1}}( \Gamma(  \xi^{\beps,k}))$;}
\caption{Best-response iteration  with $\beps$-best response and $\lambda$-temperature ($(\beps, \lambda)$-BR)}
\end{algorithm}

\begin{algorithm}[H]\label{algo 2}
\SetAlgoLined
\KwData{A number of steps $n$ for the equilibrium approximation; a control $\bar{\xi}^{0} \in \mathcal{A}$;}
\KwResult{Approximate  MFG Nash equilibrium $\bar \xi ^{\beps, n}$}
{Set $\bar\xi^{\beps,0}:=\bar\xi^0$}\;
\For{$k=0, 1, \ldots, n-1$}{
Set $\zeta^{\beps,k+1}:= \RL^\lambda_{\eps_{k+1}} (\Gamma (\bar \xi^{\beps,k} ))$;
\\
Set $\bar{\xi}^{\beps,k+1}:=\frac{1}{k+1} \zeta^{\beps,k+1} + \frac{k}{k+1}\bar\xi^{\beps,k}=\frac{1}{k + 1}\sum_{\ell=1}^{k+1}\zeta^{\beps,\ell}$.
}
\caption{Fictitious play  with $\beps$-best response and $\lambda$-temperature ($(\beps, \lambda)$-FP)}
\end{algorithm}
{Since $\Gamma$ is affine, the averaging step in Algorithm~\ref{algo 2} is equivalent to averaging the population flows, $\Gamma(\bar\xi^{\beps,k+1})=\frac1{k+1}\sum_{\ell=1}^{k+1}\Gamma(\zeta^{\beps,\ell})$; this is how fictitious play is implemented in Section~\ref{sec:experiments}.}

\begin{remark}\label{remark exact BR and FP}
In the special case  of $\beps=\boldsymbol{0} = (0)_n$, the exact best response $R^\lambda$ can be computed, and we have a standard (or exact) best-response iteration ($\lambda$-BR) and fictitious play ($\lambda$-FP), that we denote with
$$
\xi^{*,n} : = \xi ^ {\boldsymbol{0},n}
\and
\bar \xi^{*,n} : = \bar \xi ^ {\boldsymbol{0},n}.
$$
As outlined in Table \ref{tab:convergence_comparison} in the introduction, the convergence of the algorithms $(\xi^{*,n})_n$ and $(\bar \xi^{*,n})_n$ relies either on contraction arguments or on structural assumptions on the data.
Section \ref{sec:fictplay} discusses the convergence results that appears in this paper for the first time.  
For completeness, we recall that in the supermodular case with initialization at the latest or at the earliest strategy (e.g., $\xi^0_t=\mathds 1_{\{t=T\}}$, i.e.\ stopping at $T$, or $\xi^0_t=1$ for all $t$) the (exact) $\lambda$-BR algorithm (see \cite{dianetti.ferrari.fischer.nendel.2022unifying}) and the (exact) $\lambda$-FP algorithm (see \cite{dianetti2025entropy}) are known to converge to the minimal or maximal $\lambda$-MFGE.  

\end{remark}

\section{Computing individual best responses}
\label{sec:individual-update}
Throughout this section, fix an environment $(m,\mu)\in\mathcal M$.

\medskip
\paragraph{\bf Overview.}
We seek to approximate the best response $R^\lambda(m,\mu)$ used in the algorithms of Section~\ref{sec:algorithms}. Section~\ref{sec:boundary-policies} relates the control problem to optimal stopping and represents the optimal control by a stopping boundary. We develop two methods to approximate this boundary:
\begin{itemize}
\item The \emph{actor--critic (AC) method} (Section~\ref{sec:model-based-value-update}) parameterizes the boundary $b_\theta$ (actor) and a value function with parameter $\eta$ (critic); see \eqref{eq:graph-reflection-policy} for the induced control and \eqref{eq:model-based-value-approximation} and \eqref{eq:continuous-value-fit} for the value approximations.
\item The \emph{direct boundary learning (DB) method} (Section~\ref{sec:individual-schemes}) parameterizes only the boundary $b_\theta$ and fits it directly with the loss \eqref{eq:policy-root-objective}, based on an integral condition satisfied by the optimal boundary.
\end{itemize}
Each method has two versions: one uses the known coefficients $b,\sigma,f,g$; the other uses only simulated or observed state paths and rewards. Table~\ref{tab:methods} summarizes the four variants. Section~\ref{sec:approx-br} relates payoff error to the best response error used in Section~\ref{sec:fictplay}. Assumptions for the gradient formulas are given in Appendix~\ref{sec:technical-conditions}.

\begin{table}[H]
\centering\small
\caption{The four variants for computing individual best responses.}
\label{tab:methods}
\renewcommand{\arraystretch}{1.18}
\setlength{\aboverulesep}{0pt}
\setlength{\belowrulesep}{0pt}
\begin{tabular}{p{1.5cm}p{6.4cm}p{6.4cm}}
\toprule
& Known coefficients & Observed paths and rewards\\
\midrule
AC: critic & \multicolumn{1}{p{6.4cm}|}{Fit the optimal stopping value using the loss \eqref{eq:model-based-continuous-loss}.} & Fit the current policy's value to observed payoffs using \eqref{eq:continuous-value-fit}.\\
\midrule
AC: actor & \multicolumn{2}{p{13.2cm}}{In both cases, update the boundary using the actor loss \eqref{eq:continuous-boundary-objective} and payoff \eqref{eq:rl-action-value-continuous}.}\\
\midrule
DB & \multicolumn{1}{p{6.4cm}|}{Fit the boundary by minimizing the loss \eqref{eq:policy-root-objective}, evaluated using the known coefficients.} & Fit the boundary using the observed-reward loss \eqref{eq:policy-observed-root-objective}, based on \eqref{eq:exact-observed-residual}.\\
\bottomrule
\end{tabular}
\end{table}

\subsection{Value function and optimal control}
\label{sec:boundary-policies}
For the individual-response analysis in this section, fix $\lambda>0$ and take the cumulative residual entropy $\mathcal E(z)=-(1-z)\log(1-z)$, with $0\log0=0$ (so that $\kappa=1$ in \eqref{eq assumption entropy}).

For $(t,x)\in[0,T]\times\mathbb R^d$, let $X^{t,x}$ be the state process started from $x$ at time $t$.
For $y\in[0,1]$, let $\mathcal A_{t,y}$ consist of adapted, nondecreasing, c\`adl\`ag controls $\xi:[t,T]\to[0,1]$ with $\xi_{t-}=1-y$ and $\xi_T=1$.
Set $Y_s=1-\xi_s$, so that $Y_{t-}=y$. Then $\mathcal E(1-Y_s)=-Y_s\log Y_s$.
In view of \eqref{eq conditional law randomized stopping time} (for $t=0$ and $y=1$), $Y_s$ is the conditional probability that the player has not stopped by time $s$; we refer to it as the \emph{mass} still in the game. The state of the control problem is $(s,X_s,Y_s)$.
We denote by $\mathbb E_{t,x,y}$ the expectation conditional on $X_t=x,Y_{t-}=y$, and consider maximization over $\mathcal A_{t,y}$.
Write $V=V^{\lambda,\rho}$ for its value function (we drop the superscripts in the sequel):
\begin{equation}\label{eq:conditional-control-value}
 \begin{aligned}
 V(t,x,y):=\sup_{\xi\in\mathcal A_{t,y}}
 \mathbb E_{t,x,y}\Big[&
  \int_t^T e^{-\rho(s-t)}
    \{f(s,X_s^{t,x},m_s)Y_s+\lambda\mathcal E(1-Y_s)\}\,\dd s\\
  &+\int_{[t,T]}e^{-\rho(s-t)}g(s,X_s^{t,x},\mu)\,\dd\xi_s\Big].
 \end{aligned}
\end{equation}
Denoting by $J_{t,x,y}(\xi)$ the expectation in \eqref{eq:conditional-control-value}, we have $J^\lambda(\xi,m,\mu)=\E[J_{0,x_0,1}(\xi)]$, so that  the best-response problem $R^\lambda(m,\mu)$ (defined in Section~\ref{secreg}) is the optimal control of \eqref{eq:conditional-control-value} started at $(0,x_0,1)$.

Throughout this section, in addition to Assumption~\ref{assumption} (which in particular gives $g(\cdot,\cdot,\mu)\in C^{1,2}([0,T]\times\mathbb R^d)$), we assume that, for the fixed environment $(m,\mu)$ and for every $(t,x)\in[0,T]\times\mathbb R^d$,
\begin{equation}\label{eq:conditional-payoff-integrability}
\begin{aligned}
\mathbb E_{t,x}\Big[&
 \sup_{t\leq s\leq T}|g(s,X_s^{t,x},\mu)|
 +\int_t^T|f(s,X_s^{t,x},m_s)|\,\dd s\\
 &+\int_t^T|(\partial_s+\mathcal L_s-\rho)g(s,X_s^{t,x},\mu)|\,\dd s+\int_t^T\|\sigma^\top(s,X_s^{t,x})\nabla_xg(s,X_s^{t,x},\mu)\|^2\,\dd s\Big]<\infty.
\end{aligned}
\end{equation}

The dynamic programming principle, comparing continuation with an immediate reduction of mass, formally yields
\begin{equation*}\label{eq:HJB-VI}
\max\big\{(\partial_t+\mathcal L_t-\rho)V+yf(t,x,m_t)+\lambda\mathcal E(1-y),\ g(t,x,\mu)-\partial_yV\big\}=0,
\end{equation*}
with terminal condition $V(T,x,y)=yg(T,x,\mu)$.

\medskip

We study $V$ through its connection with optimal stopping.
For $0<y\leq1$, define
\begin{equation*}\label{eq:marginal-running-reward}
 H(t,x,y)=f(t,x,m_t)+(\partial_t+\mathcal L_t-\rho)g(t,x,\mu)
                         -\lambda[1+\log y].
\end{equation*}
The function $H$ is strictly decreasing in $y$, with $H(t,x,y)\to+\infty$ as $y\downarrow0$.
Let
\begin{align}\label{optst}
 \mathcal W(t,x,y)=\sup_{\tau\in\mathcal T_{t,T}}
\mathbb E_{t,x} \bigg[ \int_t^\tau e^{-\rho(s-t)}H(s,X_s^{t,x},y)\,\dd s \bigg],
\end{align}
where $\mathcal T_{t,T}$ is the set of stopping times valued in $[t,T]$.
Thus, $\mathcal W(t,x,y)$ is the value of optimally choosing when to release the unit of mass at level $y$.
The next representation identifies $\partial_yV-g$ with the optimal stopping value $\mathcal W$. It therefore relates the gradient constraint $\partial_yV\geq g$ to the stopping region $\{\mathcal W=0\}$, from which the control boundary is characterized below.


\begin{proposition}\label{prop:marginal-decomposition}
For $(t,x,y)\in[0,T]\times\mathbb R^d\times(0,1)$,
\begin{equation}\label{eq:marginal-decomposition}
 V(t,x,y)=y g(t,x,\mu)+\int_0^y \mathcal W(t,x,z)\,\dd z.
\end{equation}
\end{proposition}

The proof follows the classical reduction from singular control to optimal stopping in \cite[Theorem~1]{BalKar}, so we give only an outline.
For $\xi\in\mathcal A_{t,y}$, define its level stopping times by $\tau_z^\xi:=\inf\{s\in[t,T]:1-\xi_s\le z\}\wedge T$, $0<z<y$. 
Its payoff equals the payoff from stopping immediately plus the additional payoff from waiting at each mass level:
\begin{equation}\label{eq:payoff-identity}
J_{t,x,y}(\xi)=y\,g(t,x,\mu)+\int_0^y\mathbb E_{t,x}\bigg[ \int_t^{\tau_z^\xi}e^{-\rho(s-t)}H(s,X_s^{t,x},z)\,\dd s\,\dd z \bigg].
\end{equation}
Bounding each stopping payoff by its optimal value $\mathcal W$ gives
\begin{equation}\label{eq:payoff-upper-bound}
J_{t,x,y}(\xi)\le y\,g(t,x,\mu)+\int_0^y\mathcal W(t,x,z)\,\dd z,\qquad \xi\in\mathcal A_{t,y}.
\end{equation}
Taking the supremum over $\xi$ gives the upper bound for $V$ in \eqref{eq:marginal-decomposition}. The reverse bound follows by ordering nearly optimal stopping times across levels to construct admissible controls.

\medskip

To differentiate this representation with respect to $y$, we first check continuity of $\mathcal W$ in the mass variable.
For $y,z\in(0,1)$, since $|H(s,x,y)-H(s,x,z)|=\lambda|\log y-\log z|$, we have
\[
 |\mathcal W(t,x,y)-\mathcal W(t,x,z)|
 \leq\lambda(T-t)|\log y-\log z|.
\]
Consequently, $y\mapsto\mathcal W(t,x,y)$ is continuous on $(0,1)$, and \eqref{eq:marginal-decomposition} gives
\begin{equation}\label{eq:marginal-value-derivative}
 \partial_yV(t,x,y)-g(t,x,\mu)=\mathcal W(t,x,y).
\end{equation}
Note that, since $H$ is nonincreasing in $y$, so is $\mathcal W$.
Furthermore, $\mathcal W\geq0$, since $\tau=t$ is admissible. For the stopping problem \eqref{optst}, immediate stopping is optimal when $\mathcal W(t,x,y)=0$ and suboptimal when $\mathcal W(t,x,y)>0$.

Define
{
\begin{equation*}\label{eq:optimal-graph-boundary}
 b^*(t,x)=\inf\big(\{y\in(0,1):\mathcal W(t,x,y)=0\}\cup\{1\}\big).
\end{equation*}
}
Continuity and monotonicity of $y\mapsto\mathcal W(t,x,y)$ imply, on $Q=[0,T)\times\mathbb R^d\times(0,1)$,
{
\[
 \{\mathcal W>0\}=\{y<b^*(t,x)\},\qquad
 \{\mathcal W=0\}=\{y\geq b^*(t,x)\}.
\]
}

\begin{remark}[Properties of $b^*$]\label{rem:boundary properties}
(a) For $t<T$, choosing $\tau=t+h$ with $0<h<T-t$ in \eqref{optst} gives $\mathcal W(t,x,y)>0$ for sufficiently small $y$, because $-\lambda\log y\to+\infty$ as $y\downarrow0$.
Hence $b^*(t,x)>0$.

(b) If $H$ is continuous, then $\{\mathcal W=0\}\subset\{H\le0\}$, since immediate stopping is suboptimal where $H>0$.
Writing $a(t,x):=f(t,x,m_t)+(\partial_t+\mathcal L_t-\rho)g(t,x,\mu)$, we obtain
\begin{equation}\label{eq:myopic-boundary}
b^*(t,x)\ge b_0(t,x):=\min\big\{1,\ e^{a(t,x)/\lambda-1}\big\}.
\end{equation}
\end{remark}

To obtain the integral representation of $\mathcal W$, we impose the following regularity assumptions.
\begin{assumption}\label{ass:boundary-representation}
The function $\mathcal W$ is continuous on $[0,T]\times\mathbb R^d\times(0,1)$, with $\mathcal W(T,\cdot,\cdot)=0$, and $b^*$ is continuous on $[0,T)\times\mathbb R^d$.

For each fixed $y\in(0,1)$, $\mathcal W$ is $C^{1,2}$ in $(t,x)$ off $\{y=b^*(t,x)\}$ and satisfies
\begin{equation}\label{eq:marginal-obstacle}
 \max\{-\mathcal W,\ \partial_t\mathcal W+\mathcal L_t\mathcal W-\rho\mathcal W+H\}=0
\end{equation}
there.
Its spatial gradient at fixed $y$ extends continuously across this graph and satisfies $\nabla_x\mathcal W=0$ on $\{y=b^*(t,x)\}$ (spatial smooth fit).
For every starting point and $s\in[t,T]$, the following It\^o identity holds:
\begin{equation}\label{eq:marginal-ito}
 e^{-\rho(s-t)}\mathcal W(s,X_s^{t,x},y)
 =\mathcal W(t,x,y)+\int_t^s e^{-\rho(r-t)}
       (\partial_r+\mathcal L_r-\rho)\mathcal W(r,X_r^{t,x},y)\,\dd r+M_s,
\end{equation}
where $M_t=0$, $M$ is a martingale and the drift is integrable.
Finally, the graph has zero expected occupation time:
{
\[
 \mathbb E_{t,x}\int_t^T
       \mathds1_{\{y=b^*(s,X_s^{t,x})\}}\,\dd s=0.
\]
}
\end{assumption}

\begin{proposition}\label{prop:boundary-equation}
Under Assumption~\ref{ass:boundary-representation},
{
\[
 \mathcal W(t,x,y)=\mathbb E_{t,x} \bigg[ \int_t^T e^{-\rho(s-t)}H(s,X_s^{t,x},y)
              \mathds1_{\{y<b^*(s,X_s^{t,x})\}}\,\dd s \bigg].
\]
}
In particular, the right-hand side vanishes at every $(t,x,y)\in Q$ with $y=b^*(t,x)$.
\end{proposition}
\begin{proof}
Fix $(t,x,y)\in[0,T)\times\R^d\times(0,1)$ and set
$X_s=X_s^{t,x}$ for $s\in[t,T]$. For this fixed $y$, define
\begin{align*}
 \mathcal C_y
   &:=\{(s,z)\in[0,T)\times\R^d:y<b^*(s,z)\},\\
 \mathcal S_y^\circ
   &:=\{(s,z)\in[0,T)\times\R^d:y>b^*(s,z)\},\\
 \mathcal B_y
   &:=\{(s,z)\in[0,T)\times\R^d:y=b^*(s,z)\}.
\end{align*}
By the continuity of $b^*$, the sets $\mathcal C_y$ and
$\mathcal S_y^\circ$ are relatively open in $[0,T)\times\R^d$.
By the characterization of the free boundary,
$\mathcal W(s,z,y)>0$ on $\mathcal C_y$, whereas
$\mathcal W(s,z,y)=0$ on $\mathcal S_y^\circ$.
\medskip
On $\mathcal C_y$, we have $\mathcal W(s,z,y)>0$.
The above Assumption asserts that away from the boundary $\mathcal W$ solves
\[
 \max\big\{-\mathcal W,
    (\partial_s+\mathcal L_s-\rho)\mathcal W+H\big\}=0.
\]
Since $-\mathcal W<0$ on $\mathcal C_y$, necessarily
\begin{equation}\label{eq:cont}
 (\partial_s+\mathcal L_s-\rho)\mathcal W(s,z,y)
   =-H(s,z,y),\qquad (s,z)\in\mathcal C_y.
\end{equation}
Now, let $(s_0,z_0)\in\mathcal S_y^\circ$.
By continuity of $b^*$, there is a relative neighborhood $U$ of
$(s_0,z_0)$ such that $y>b^*(s,z)$ for every $(s,z)\in U$.
Thus $\mathcal W(\cdot,\cdot,y)$ vanishes identically on $U$.
As this function is $C^{1,2}$ off the free boundary,
its time derivative, spatial gradient, and spatial Hessian vanish
at $(s_0,z_0)$. Consequently,
\begin{equation}\label{eq:stop}
 (\partial_s+\mathcal L_s-\rho)\mathcal W(s,z,y)=0,
 \qquad (s,z)\in\mathcal S_y^\circ.
\end{equation}
Combining \eqref{eq:cont} and \eqref{eq:stop} yields
\begin{equation}\label{eq:drift-off-boundary}
 (\partial_s+\mathcal L_s-\rho)\mathcal W(s,z,y)
 =-H(s,z,y)\mathds{1}_{\{y<b^*(s,z)\}}
 \quad\text{for }(s,z)\notin\mathcal B_y.
\end{equation}
By the zero-occupation assumption in the above Assumption,
$\E_{t,x}\left[
   \int_t^T\mathds{1}_{\{y=b^*(s,X_s)\}}\,ds
 \right]=0.$
The integrand is nonnegative, and therefore
\begin{equation*}\label{eq:zero-occupation}
 \int_t^T\mathds{1}_{\{y=b^*(s,X_s)\}}\,ds=0
 \qquad\text{$\mathbb P$-a.s.}.
\end{equation*}
Thus \eqref{eq:drift-off-boundary} holds along the path
$(s,X_s)$ for $ds\otimes d\mathbb P$-almost every
$(s,\omega)$. In particular,
\begin{align*}
 &\int_t^T e^{-\rho(s-t)}
   (\partial_s+\mathcal L_s-\rho)\mathcal W(s,X_s,y)\,ds\notag\\
 &\qquad=-\int_t^T e^{-\rho(s-t)}H(s,X_s,y)
     \mathds{1}_{\{y<b^*(s,X_s)\}}\,ds,
 \qquad\mathbb P\text{-a.s.}
 \label{eq:pathwise-drift}
\end{align*}
Taking expectations in the assumed identity \eqref{eq:marginal-ito} at $T$, using $\mathcal W(T,\cdot,\cdot)=0$ and $\mathbb E_{t,x}[M_T]=0$, gives
\[
 \begin{aligned}
 \mathcal W(t,x,y)
 &=-\E_{t,x}\left[
     \int_t^T e^{-\rho(s-t)}
     (\partial_s+\mathcal L_s-\rho)\mathcal W(s,X_s,y)\,ds
   \right]\\
 &=\E_{t,x}\left[
     \int_t^T e^{-\rho(s-t)}H(s,X_s,y)
     \mathds{1}_{\{y<b^*(s,X_s)\}}\,ds
   \right].
 \end{aligned}
\]
This proves the result for $t<T$. When $t=T$,
the integral is empty and $\mathcal W(T,x,y)=0$, so the formula holds
there as well. The boundary condition follows from $\{y=b^*(t,x)\}\subset\{\mathcal W=0\}$ in $Q$.
\end{proof}

Setting $y=b^*(t,x)$ in Proposition~\ref{prop:boundary-equation} gives the boundary equation used by DB in Section~\ref{sec:individual-schemes}:
\begin{equation}\label{eq:boundary-integral-equation}
\mathbb E_{t,x} \bigg[ \int_t^T e^{-\rho(s-t)}H\big(s,X_s^{t,x},b^*(t,x)\big)\mathds1_{\{b^*(t,x)<b^*(s,X_s^{t,x})\}}\,\dd s \bigg] =0,\quad\text{whenever } t<T \text{ and } b^*(t,x)<1. 
\end{equation}
In natural settings, such an equation admits at most one continuous solution (see \cite[Theorem 25.3]{peskir.shiryav.2006optimal} for the case of the American put option), 
thus identifying the correct free boundary. 

\begin{corollary}[Optimal control]\label{cor:optimal-graph-policy}
Under Assumption~\ref{ass:boundary-representation}, for $(t,x,y)\in[0,T)\times\mathbb R^d\times[0,1]$, the control defined by
\begin{equation}\label{eq:optimal-reflected-control}
\begin{aligned}
 \xi_s^*&=1-\min\Big\{y,\inf_{t\leq r\leq s}b^*(r,X_r^{t,x})\Big\},
 \qquad t\leq s<T,\\
 \xi_{t-}^*&=1-y,\qquad \xi_T^*=1
\end{aligned}
\end{equation}
is optimal in \eqref{eq:conditional-control-value}.
\end{corollary}
\begin{proof}
Continuity of $b^*$ and of the path of  $X^{t,x}$ implies that $\xi^*\in\mathcal A_{t,y}$. For fixed $z\in(0,1)$, stop \eqref{eq:marginal-ito} at
\[
 \tau_z^*=\inf\{s\geq t:\mathcal W(s,X_s^{t,x},z)=0\}\wedge T.
\]
Continuity and the integrable drift justify optional stopping and give
\[
 \mathcal W(t,x,z)=\mathbb E_{t,x} \bigg[ \int_t^{\tau_z^*}
 e^{-\rho(s-t)}H(s,X_s^{t,x},z)\,\dd s \bigg].
\]
For $0<z<y$, the remaining mass under \eqref{eq:optimal-reflected-control} first falls to or below $z$ at $\tau_z^*$, since $\mathcal W(s,X_s^{t,x},z)=0$ is equivalent to $b^*(s,X_s^{t,x})\leq z$.
Hence, for $0<y\le1$, the payoff identity \eqref{eq:payoff-identity} gives $J_{t,x,y}(\xi^*)=y\,g(t,x,\mu)+\int_0^y\mathcal W(t,x,z)\,\dd z$, which is an upper bound for $J_{t,x,y}(\xi)$, $\xi\in\mathcal A_{t,y}$, by \eqref{eq:payoff-upper-bound}. This proves optimality for $0<y\le1$.
At $y=0$ the control is forced to satisfy $\xi_s=1$ for $s\geq t$.
\end{proof}

\begin{remark}[Interpretation of the optimal control]\label{rem:reflection}
In the original game, $Y_s^*=1-\xi_s^*$ is the probability of still being active at time $s$, conditional on $\mathcal F_s^{x_0,W}$.
By Corollary~\ref{cor:optimal-graph-policy}, before $T$ the remaining mass is reduced just enough to stay at or below the boundary and never increases.

Equivalently, draw a single level $Z\sim U(0,1)$, independently of $(x_0,W)$, and stop at the first time $s<T$ such that $b^*(s,X_s)\le Z$, or at $T$ if this never occurs.
\end{remark}

\paragraph{\bf Boundary parameterization.} To approximate $b^*$ by the actor--critic (AC) method in Section~\ref{sec:model-based-value-update} and the direct boundary learning (DB) method in Section~\ref{sec:individual-schemes}, let $\Theta\subset\mathbb R^N$ be open and let $b_\theta:[0,T)\times\mathbb R^d\to[0,1]$ be jointly continuous in $(t,x,\theta)$.
Assume also that $b_\theta$ is continuously differentiable in $\theta$, with $\nabla_\theta b_\theta(t,x)$ jointly continuous in $(t,x,\theta)$.
For each $\theta\in\Theta$, define
\begin{equation}\label{eq:graph-reflection-policy}
 \begin{aligned}
 Y_s^\theta&=\min\Big\{y,\inf_{t\leq r\leq s}b_\theta(r,X_r^{t,x})\Big\},
 &&t\leq s<T,\qquad Y_{t-}^\theta=y,\\
 Y_T^\theta&=0,\qquad
 \xi_s^{\theta;t,x,y}=1-Y_s^\theta,
 &&t\leq s\leq T.
 \end{aligned}
\end{equation}

Continuity of $b_\theta$ and of the trajectory of $X^{t,x}$ imply that $\xi^{\theta;t,x,y}\in\mathcal A_{t,y}$. If $\xi\in\mathcal A_{t,y}$ satisfies $1-\xi_s\leq b_\theta(s,X_s^{t,x})$ for every $s<T$ almost surely, then $\xi_s\geq\xi_s^{\theta;t,x,y}$ for every $s\in[t,T]$ almost surely.
That is, $\xi^{\theta;t,x,y}$ is the minimal control keeping the state in $\{y\le b_\theta(t,x)\}$, and $\xi^{\theta;t,x,y}=\xi^*$ if $b_\theta=b^*$. 

The two methods below search for $\theta$ such that $b_\theta\approx b^*$. In Section~\ref{sec:experiments}, $b_\theta$ is a neural network with sigmoid output, so that $b_\theta\in(0,1)$.

\subsection{Actor--critic (AC) method}
\label{sec:model-based-value-update}


Let $\Xi\subset\mathbb R^P$ be open. The AC method uses a critic parameter $\eta\in\Xi$ to approximate a value function and a boundary parameter $\theta\in\Theta$ to determine $b_\theta$. When the drift $b$, diffusion coefficient $\sigma$, running reward $f$ and stopping reward $g$ are known, Section~\ref{sec:ac-known-coefficients} first approximates $\mathcal W$ and obtains an approximation of $V$ through \eqref{eq:marginal-decomposition}. When these functions are unknown, Section~\ref{sec:rl-critic} fits the value of the current control directly from observed state paths and rewards.
In both cases, the actor improves the boundary through a {\it policy-improvement step}: at $(t,x,y)$, it selects the mass level $z\le y$ maximizing a one-step action value, in which the mass $z$ is kept on a short interval $[t,u]$ and the critic is used from time $u$ on.

\subsubsection{Known model coefficients}
\label{sec:ac-known-coefficients}
Let $\{\mathcal W_\eta:\eta\in\Xi\}$ be a sufficiently smooth family of approximations of the stopping value $\mathcal W$ in \eqref{optst} (see condition~\ref{cond:AC-known} in  Appendix~\ref{sec:technical-conditions}). We define the value approximation using \eqref{eq:marginal-decomposition}:
\begin{equation}\label{eq:model-based-value-approximation}
\begin{aligned}
 \bar V^\eta(t,x,y)
 &=yg(t,x,\mu)+\int_0^y\mathcal W_\eta(t,x,z)\,\dd z,\\
 \partial_y\bar V^\eta(t,x,y)&=g(t,x,\mu)+\mathcal W_\eta(t,x,y),\qquad 0<y<1,\quad t<T.
\end{aligned}
\end{equation}
At $T$, set $\bar V^\eta(T,x,y)=yg(T,x,\mu)$.

Define the residual of the obstacle problem \eqref{eq:marginal-obstacle}
\begin{equation}\label{eq:model-based-pde-residual}
\mathcal R_\eta(t,x,y)
 =\max\Big\{-\mathcal W_\eta(t,x,y),
       (\partial_t+\mathcal L_t-\rho)\mathcal W_\eta(t,x,y)+H(t,x,y)\Big\}.
\end{equation}
Let $\nu_0$ and $\nu_T$ be fixed probability measures on $[0,T)\times\mathbb R^d\times(0,1)$ and $\mathbb R^d\times(0,1)$, respectively. These measures average the interior and terminal errors into a scalar loss for $\eta$ and are independent of $\eta$.
Such averaging of squared errors is used in PDE approximation \cite[Section~2]{sirignano.spiliopoulos.2018dgm} and continuous-time policy evaluation \cite[Section~4.1]{jia.zhou.2022policy-evaluation}.

For fixed $c_1\geq0$, set
\begin{equation}\label{eq:model-based-continuous-loss}
 \mathscr L_1(\eta)
 =\frac12\mathbb E_{\nu_0}[\mathcal R_\eta^2]
   +\frac{c_1}{2}\mathbb E_{\nu_T}[\mathcal W_\eta(T,x,y)^2].
\end{equation}
Under condition~\ref{cond:AC-known} in Appendix~\ref{sec:technical-conditions}, $\mathscr L_1$ is continuously differentiable.
Fit $\eta$ by minimizing $\mathscr L_1$, then hold $\eta$ fixed in the actor update.

Define, for $t<u\leq T$, $0<y\leq1$ and $0<z<1$,
\begin{equation}\label{eq:rl-action-value-continuous}
\begin{aligned}
 q^\eta(t,u,x,y;z)
 ={}&g(t,x,\mu)(y-z)\\
 &+\mathbb E_{t,x}\!\left[
   \int_t^u e^{-\rho(s-t)}
       \{f(s,X_s,m_s)z+\lambda\mathcal E(1-z)\}\,\dd s
       +e^{-\rho(u-t)}\bar V^\eta(u,X_u,z)\right].
\end{aligned}
\end{equation}
For $z\le y$, $q^\eta$ estimates the payoff from reducing the mass to $z$ at time $t$, keeping it at $z$ until $u$, and using $\bar V^\eta$ for the continuation value at $u$.
Under condition~\ref{cond:AC-q} in Appendix~\ref{sec:technical-conditions} (for both coefficient cases), differentiating \eqref{eq:rl-action-value-continuous} with respect to $z$ under the expectation gives, for $0<z<1$,
{
\begin{equation}\label{eq:continuous-holding-gradient}
\begin{aligned}
 \partial_zq^\eta(t,u,x,y;z)
 ={}&-g(t,x,\mu)\\
 &+\mathbb E_{t,x}\!\left[
  \int_t^u e^{-\rho(s-t)}
    \{f(s,X_s,m_s)-\lambda[1+\log z]\}\,\dd s+e^{-\rho(u-t)}\partial_y\bar V^\eta(u,X_u,z)\right].
\end{aligned}
\end{equation}
}
Using \eqref{eq:model-based-value-approximation}, It\^o's formula gives
\begin{equation}\label{eq:holding-gradient-H}
\partial_zq^\eta(t,u,x,y;z)=\mathbb E_{t,x}\Big[\int_t^ue^{-\rho(s-t)}H(s,X_s,z)\,\dd s+e^{-\rho(u-t)}\mathcal W_\eta(u,X_u,z)\Big],
\end{equation}
with the terminal term set to zero when $u=T$.
If $\mathcal W_\eta(u,x,\cdot)$ is nonincreasing, maximizing $q^\eta$ over $z\le y$ gives a threshold rule, motivating the actor's choice $\min\{y,b_\theta(t,x)\}$ for a fixed time step.

\begin{remark}[One-step bias]\label{rem:one-step-bias}
If $\mathcal W_\eta=\mathcal W$, let $z^\sharp(t,u,x)$ be the zero of \eqref{eq:holding-gradient-H} in $(0,1)$, or $1$ if no zero exists. The dynamic programming principle for \eqref{optst} gives $\partial_zq^\eta(t,u,x,y;z)\le\mathcal W(t,x,z)$, with equality if continuing on $[t,u]$ is optimal in the level-$z$ problem. Hence, if $b^*(t,x)<1$, then $\partial_zq^\eta\le0$ at $z=b^*(t,x)$, and therefore $z^\sharp(t,u,x)\le b^*(t,x)$ (which is trivial if $b^*(t,x)=1$): since it ignores the option of releasing mass during $(t,u)$, the one-step actor slightly underestimates the boundary. This bias is expected to vanish as $u\downarrow t$; in Section~\ref{sec:experiments}, $u-t$ is one time step.
\end{remark}

\begin{remark}[Boundary approximation error]\label{rem:actor-critic-consistency}
Fix $(t,x)$ with $t<T$, let $0<h<T-t$, and set $u=t+h$ and $b=b^*(t,x)$.
Assume $\mathcal W_\eta(u,x',\cdot)$ is nonincreasing for every $x'$.
Write $D_{\eta,h}(z)=\partial_zq^\eta(t,u,x,y;z)$, and let $z_{\eta,h}^\sharp$ be its zero in $(0,1)$, or $1$ if no zero exists. For the exact critic $\mathcal W_\eta=\mathcal W$, omit $\eta$.
Under Assumption~\ref{ass:boundary-representation}, Proposition~\ref{prop:boundary-equation} and \eqref{eq:holding-gradient-H} give
\[
 D_h(z)-\mathcal W(t,x,z)
 =\mathbb E_{t,x} \bigg[ \int_t^{t+h}e^{-\rho(s-t)}H(s,X_s,z)
       \mathds1_{\{z\ge b^*(s,X_s)\}}\,\dd s \bigg].
\]
The dynamic programming principle and \eqref{eq:conditional-payoff-integrability} therefore imply
\[
 D_h(z)\uparrow\mathcal W(t,x,z),\qquad
 z_h^\sharp\uparrow b,\qquad h\downarrow0.
\]
For a fitted critic, suppose
$\varepsilon_h=\|\mathcal W_\eta(u,\cdot,\cdot)-\mathcal W(u,\cdot,\cdot)\|_\infty<\infty$.
Equation~\eqref{eq:holding-gradient-H} gives
$\|D_{\eta,h}-D_h\|_\infty\le e^{-\rho h}\varepsilon_h$.
Moreover, $D_h(z_1)-D_h(z_2)\ge\lambda h e^{-\rho h}(z_2-z_1)$ for $0<z_1<z_2<1$, so
\[
\begin{aligned}
 |z_{\eta,h}^\sharp-z_h^\sharp|&\le\frac{\varepsilon_h}{\lambda h},\\
 |b_\theta(t,x)-b|
 &\le |b_\theta(t,x)-z_{\eta,h}^\sharp|
       +\frac{\varepsilon_h}{\lambda h}+(b-z_h^\sharp).
\end{aligned}
\]
The three terms in the last bound are the actor error, critic error, and one-step bias.
Allowing $\eta$ and $\theta$ to depend on $h$, it follows that $b_\theta(t,x)\to b^*(t,x)$ if
$|b_\theta(t,x)-z_{\eta,h}^\sharp|\to0$ and $\varepsilon_h=o(h)$.
\end{remark}

Let $\nu_{\rm act}$ be a fixed probability law on
$\{(t,u,x,y):0\leq t<u\leq T,\ x\in\mathbb R^d,\ 0<y\leq1\}$.
The boundary selects $z=\min\{y,b_\theta(t,x)\}$.
Maximizing the average estimated payoff at this choice is equivalent to minimizing, for $0<b_\theta<1$,
\begin{equation}\label{eq:continuous-boundary-objective}
 \mathscr L_{\rm actor}(\theta;\eta)
 =-\mathbb E_{\nu_{\rm act}}
       [q^\eta(t,u,x,y;\min\{y,b_\theta(t,x)\})].
\end{equation}
Under condition~\ref{cond:AC-actor} in Appendix~\ref{sec:technical-conditions} (which includes $\nu_{\rm act}\{y=b_\theta(t,x)\}=0$, so that the kink of the minimum is harmless), dominated convergence and the chain rule give

\begin{equation}\label{eq:continuous-boundary-step}
\begin{aligned}
 \nabla_\theta\mathscr L_{\rm actor}(\theta;\eta)
 &=-\mathbb E_{\nu_{\rm act}}\!\left[
  \left.\partial_zq^\eta(t,u,x,y;z)\right|_{z=\min\{y,b_\theta(t,x)\}}
  \mathds1_{\{y>b_\theta(t,x)\}}\nabla_\theta b_\theta(t,x)\right].
\end{aligned}
\end{equation}
Note that only the samples with $y>b_\theta(t,x)$, at which mass is released, contribute to the gradient.

Update the boundary parameter by\begin{equation}\label{eq:model-based-continuous-step}
 \theta^{\ell+1}=\theta^\ell-\alpha_\ell
       \nabla_\theta\mathscr L_{\rm actor}(\theta^\ell;\eta).
\end{equation}

\subsubsection{Unknown model coefficients and observed dynamics/rewards}
\label{sec:rl-critic}
\label{sec:model-free}
\label{sec:rl-interface}

In the reinforcement learning setting,  the coefficients $b,\sigma,f,g$ are not known as functions, but state paths can be  observed or simulated from the environment, together with the rewards collected along them:
\begin{equation}\label{eq:rl-observation-law}
 \bigl(X_s,\ f(s,X_s,m_s),\ g(s,X_s,\mu)\bigr)_{0\leq s\leq T}.
\end{equation}
Together with a chosen control $\xi$, these paths determine its payoff in \eqref{eq:conditional-control-value}.

\noindent We work in a {\it simulation setting} where, for each sampled $(t,x)$,
independent trajectories with law $\mathbb P_{t,x}$ and the observations
in \eqref{eq:rl-observation-law} can be generated.\\
\noindent Fix $\theta\in\Theta$ and let
$V_{\theta}(t,x,y)$ denote the payoff in
\eqref{eq:conditional-control-value} under
$\xi^{\theta;t,x,y}$, with the supremum omitted.
The observed return from this control is
\begin{equation}\label{eq:rl-continuous-target}
 G_{t,T}^{\theta}=\int_t^T e^{-\rho(s-t)}
   \{f(s,X_s,m_s)Y_s^{\theta}
       +\lambda\mathcal E(1-Y_s^{\theta})\}\,\dd s+\int_{[t,T]}e^{-\rho(s-t)}g(s,X_s,\mu)
                \,\dd\xi_s^{\theta;t,x,y}.
\end{equation}
Thus $\mathbb E[G_{t,T}^{\theta}\mid t,x,y]
=V_{\theta}(t,x,y)$.
For each fixed $\theta$, let $\nu_{\rm obs}^{\theta}$ be the law of the records $(t,x,y,G_{t,T}^{\theta})$.
In this case, let $\{\bar V^\eta:\eta\in\Xi\}$ directly approximate $V_\theta$, with $\bar V^\eta(T,x,y)=yg(T,x,\mu)$, and fit $\eta$ by the return loss
\begin{equation}\label{eq:continuous-value-fit}
 \mathscr L_{\rm critic}(\eta;\theta)
 =\frac12\mathbb E_{\nu_{\rm obs}^{\theta}}
       [(\bar V^\eta(t,x,y)-G_{t,T}^{\theta})^2].
\end{equation}
Under condition~\ref{cond:AC-critic} in Appendix~\ref{sec:technical-conditions},
\[
 \nabla_\eta\mathscr L_{\rm critic}(\eta;\theta)
 =\mathbb E_{\nu_{\rm obs}^{\theta}}
   [(\bar V^\eta-G_{t,T}^{\theta})\nabla_\eta\bar V^\eta].
\]
The critic estimates the current policy's value from observed returns \cite{jia.zhou.2022policy-evaluation}.\\
\noindent Using returns generated under $b_{\theta^\ell}$, set
\begin{equation}\label{eq:observed-ac-step}
 \eta^{\ell+1}=\eta^\ell-\beta_\ell
       \nabla_\eta\mathscr L_{\rm critic}(\eta^\ell;\theta^\ell),\qquad
 \theta^{\ell+1}=\theta^\ell-\alpha_\ell
       \nabla_\theta\mathscr L_{\rm actor}(\theta^\ell;\eta^{\ell+1}).
\end{equation}
The conditional trajectories and observed rewards, together with $\bar V^{\eta^{\ell+1}}$ and $\partial_y\bar V^{\eta^{\ell+1}}$, give sample estimates of \eqref{eq:rl-action-value-continuous} and \eqref{eq:continuous-holding-gradient}.

\begin{algorithm}[H]
\caption{AC update}
\label{alg:value-based-individual}
\KwData{Fixed $(m,\mu)$, initial $(\eta^0,\theta^0)$, $\bar\ell$ updates, and positive step sizes keeping the iterates in their parameter domains.}
\If{the coefficients are known}{
Fit $\eta$ by minimizing \eqref{eq:model-based-continuous-loss} for the fixed environment\;
}
\For{$\ell=0,\ldots,\bar\ell-1$}{
 \eIf{the coefficients are known}{
Update $\theta$ by \eqref{eq:model-based-continuous-step}, keeping the fitted $\eta$ fixed\;
 }{
  With $\theta=\theta^\ell$ fixed, form the return law in \eqref{eq:continuous-value-fit}\;
Update $\eta$ and then $\theta$ by \eqref{eq:observed-ac-step}, keeping $\eta^{\ell+1}$ fixed in the actor update\;
 }
}
\KwResult{The control \eqref{eq:graph-reflection-policy} determined by $b_{\theta^{\bar\ell}}$.}
\end{algorithm}

\subsection{Direct boundary learning (DB)}

\label{sec:individual-schemes}
The DB method updates $b_\theta$ directly using the boundary condition in Proposition~\ref{prop:boundary-equation}, i.e., the integral equation \eqref{eq:boundary-integral-equation}.
Section~\ref{sec:boundary-gradients} presents the Malliavin representation used when $b,\sigma,f,g$ are known.
When these functions are unknown, Section~\ref{sec:rl-root} expresses the residual using observed state paths and rewards; its gradient estimator is given in Appendix~\ref{sec:observed-gradient-construction}.

For a candidate boundary $b:[0,T)\times\R^d\to[0,1]$ and $0<y\leq1$, define
\begin{equation}\label{eq:non-parameteric-onestep}
 r_{b}(t,x,y)=\mathbb E_{t,x} \bigg[ \int_t^T e^{-\rho(s-t)}
 H(s,X_s^{t,x},y)\mathds1_{\{y\leq b(s,X_s^{t,x})\}}\,\dd s \bigg],
\end{equation}
and write $r_\theta:=r_{b_\theta}$. 
For $b=b^*$, Proposition~\ref{prop:boundary-equation} and dominated convergence as $y\uparrow1$ give\[
\begin{aligned}
 r_{b^*}(t,x,b^*(t,x))&=0,&&0<b^*(t,x)<1,\\
 r_{b^*}(t,x,1)&\geq0,&&b^*(t,x)=1.
\end{aligned}
\]

Fix a probability measure $\nu$  on $[0,T)\times\mathbb R^d$ and assume $b_\theta>0$ $\nu$-almost everywhere for all $\theta\in\Theta$. Define
\begin{equation}\label{eq:policy-root-objective}
 \mathscr L_2(\theta)
 =\frac12\int\min\{r_\theta(t,x,b_\theta(t,x)),\,1-b_\theta(t,x)\}^{2}\,\nu(\dd t,\dd x).
\end{equation}
The loss vanishes exactly when, for $\nu$-almost every $(t,x)$, the residual $r_\theta(t,x,b_\theta(t,x))$ is zero if $b_\theta(t,x)<1$ and nonnegative if $b_\theta(t,x)=1$. In particular, $b_\theta=b^*$ gives zero loss.
The differentiation formulas below additionally require $b_\theta<1$ $\nu$-almost everywhere.

\subsubsection{Malliavin representation of the boundary derivative}
\label{sec:boundary-gradients}
For known $b,\sigma,f,g$, the update of $\theta$ requires the derivative of $r_\theta(t,x,b_\theta(t,x))$.
We use the Malliavin differentiation formula in Proposition~\ref{prop:malliavin-gradient} to compute the gradient needed for this update.

Let $D$ denote the Malliavin derivative and $\delta$ its divergence adjoint
on $\mathsf H=L^2([t,T];\R^{d_1})$ \cite{nualart2006malliavin}.
Consider one parameter coordinate $\theta$ in an open interval $I$.
Assume $\theta\mapsto(F_\theta,Z_\theta)$ is $C^1$ in
$L^4(\Omega;\R\times\R^q)$, $Z_{\theta,j}\in\mathbb D^{1,2}$, and
$u_\theta\in L^2(\Omega;\mathsf H)$ satisfies
\begin{equation}\label{eq:malliavin-weight-condition}
 \langle DZ_{\theta,j},u_\theta\rangle_{\mathsf H}
       =\partial_\theta Z_{\theta,j}\quad(j=1,\ldots,q),
 \qquad F_\theta u_\theta\in\operatorname{Dom}\delta.
\end{equation}
Assume also that $\theta\mapsto\delta(F_\theta u_\theta)$ is continuous
in $L^2(\Omega)$.

\begin{proposition}\label{prop:malliavin-gradient}
For every $\psi\in C_b^1(\R^q)$,
\begin{equation}\label{eq:malliavin-gradient}
 \partial_\theta\E[F_\theta\psi(Z_\theta)]
 =\E[\psi(Z_\theta)
       \{\partial_\theta F_\theta+\delta(F_\theta u_\theta)\}].
\end{equation}
The same identity holds for $\psi=\mathds1_B$, $B\subset\R^q$ Borel,
if there are $\psi_n\in C_b^1(\R^q)$, $0\leq\psi_n\leq1$, such that
for every compact $I_0\subset I$,
\begin{equation}\label{eq:malliavin-indicator-limit}
 \sup_{\theta\in I_0}\E\left[
 (|F_\theta|+|\partial_\theta F_\theta+\delta(F_\theta u_\theta)|)
 |\psi_n(Z_\theta)-\mathds1_B(Z_\theta)|\right]\longrightarrow0.
\end{equation}
\end{proposition}
The proof is given in Appendix~\ref{sec:individual-proofs}.


For a scalar parameter coordinate and a fixed $(t,x)$ with $t<T$, set $y_\theta=b_\theta(t,x)$ and
{
\[
 F_{\theta,s}=e^{-\rho(s-t)}H(s,X_s^{t,x},y_\theta),\qquad
 Z_{\theta,s}=y_\theta-b_\theta(s,X_s^{t,x}),\qquad B=(-\infty,0],
\]
}
so that $r_\theta(t,x,b_\theta(t,x))=\int_t^T\E_{t,x}[F_{\theta,s}\mathds 1_B(Z_{\theta,s})]\,\dd s$.
Their parameter derivatives are
\begin{equation}\label{eq:implicit-malliavin-chain}
 \partial_\theta F_{\theta,s}
 =-\frac{\lambda e^{-\rho(s-t)}}{y_\theta}\partial_\theta b_\theta(t,x),
 \qquad
 \partial_\theta Z_{\theta,s}
 =\partial_\theta b_\theta(t,x)-\partial_\theta b_\theta(s,X_s^{t,x}).
\end{equation}
Under condition~\ref{cond:DB-malliavin} in Appendix~\ref{sec:technical-conditions}, applying Proposition~\ref{prop:malliavin-gradient} for each $s$ and each parameter coordinate, dominated convergence in time, and Minkowski's inequality give a $C^1$ map $\theta\mapsto r_\theta(t,x,b_\theta(t,x))$ from $\Theta$ to $L^2(\nu)$ and
\begin{equation}\label{eq:graph-malliavin-residual-gradient}
 \partial_\theta[r_\theta(t,x,b_\theta(t,x))]
 =\int_t^T\mathbb E_{t,x}\!\left[
   \mathds1_{\{Z_{\theta,s}\leq0\}}
    \{\partial_\theta F_{\theta,s}
       +\delta(F_{\theta,s}u_{\theta,s})\}\right]\,\dd s.
\end{equation}

Writing $r_\theta=r_\theta(t,x,b_\theta(t,x))$ and $b_\theta=b_\theta(t,x)$, the chain rule gives

\begin{equation}\label{eq:policy-root-gradient}
 \nabla_\theta\mathscr L_2(\theta)
 =\int \min\{r_\theta,1-b_\theta\}\Big[
   \mathds1_{\{r_\theta<1-b_\theta\}}\nabla_\theta r_\theta-\mathds1_{\{r_\theta>1-b_\theta\}}\nabla_\theta b_\theta\Big]\,\nu(\dd t,\dd x).
\end{equation}

\subsubsection{Unknown model coefficients and observed dynamics/rewards}
\label{sec:rl-root}
We retain the residual \eqref{eq:non-parameteric-onestep} because, for a given candidate boundary, it can be expressed entirely in terms of the observations in \eqref{eq:rl-observation-law}.
By It\^o's formula, one can rewrite the expected contribution of the generator term in $H$ using increments of the discounted stopping reward, which is observable.
For $0<y<1$, under \eqref{eq:conditional-payoff-integrability}, this gives
\begin{equation}\label{eq:exact-observed-residual}
\begin{aligned}
 r_\theta(t,x,y)
 ={}&\mathbb E_{t,x} \bigg[ \int_t^T e^{-\rho(s-t)}
 \mathds1_{\{y\leq b_\theta(s,X_s^{t,x})\}}
 \bigl\{f(s,X_s^{t,x},m_s)-\lambda[1+\log y]\bigr\}\,\dd s \bigg]\\
 &+\mathbb E_{t,x} \bigg[ \int_t^T
 \mathds1_{\{y\leq b_\theta(s,X_s^{t,x})\}}
 \,\dd\!\left(e^{-\rho(s-t)}g(s,X_s^{t,x},\mu)\right)\bigg].
\end{aligned}
\end{equation}
The integrands involve only $b_\theta$ and the observed state and reward paths.
To compute the gradient from recorded paths, we smooth the indicator in \eqref{eq:exact-observed-residual} before differentiating the sample residual.\footnote{On a fixed sample, each hard indicator has zero derivative away from a switch. Differentiating it term by term misses the effect of the moving boundary.}
We apply the chain rule in \eqref{eq:policy-root-gradient} to the smoothed loss.
The resulting objective, gradient estimator and assumptions are given in Appendix~\ref{sec:observed-gradient-construction}.

\begin{algorithm}[H]
\caption{DB update}
\label{alg:policy-based-individual}
\KwData{Fixed $(m,\mu)$, initial $\theta^0$, $\bar\ell$ updates, and positive step sizes keeping the iterates in $\Theta$.}
\For{$\ell=0,\ldots,\bar\ell-1$}{
 \eIf{the coefficients are known}{
  Compute $\nabla_\theta\mathscr L_2(\theta^\ell)$ using \eqref{eq:policy-root-gradient} and \eqref{eq:graph-malliavin-residual-gradient}\;
  Set $\theta^{\ell+1}=\theta^\ell-\gamma_\ell\nabla_\theta\mathscr L_2(\theta^\ell)$\;
 }{
  Using observed trajectories, estimate at $\theta^\ell$ the gradient of the loss \eqref{eq:policy-root-objective}, with the indicator in \eqref{eq:exact-observed-residual} replaced by a fixed smooth approximation\;
  Set $\theta^{\ell+1}$ by a gradient descent step of size $\gamma_\ell$ from $\theta^\ell$\;
 }
}
\KwResult{The control \eqref{eq:graph-reflection-policy} determined by $b_{\theta^{\bar\ell}}$.}
\end{algorithm}

\subsection{Approximate best responses}
\label{sec:approx-br}
For $\lambda>0$, recall that $R^\lambda(m,\mu)$ is the maximizer of $J^\lambda(\cdot,m,\mu)$ over $\mathcal A$, and recall the norm $\|\cdot\|_2$ in \eqref{eq norm A}.
Either method returns the control \eqref{eq:graph-reflection-policy}, initialized at $(0,X_0,1)$.
For a given $\varepsilon>0$, denote the returned response by $\RL_{\varepsilon}^\lambda(m,\mu)$.
The theorems in Section~\ref{sec:fictplay} assume the accuracy condition \eqref{eq error best response RL}, i.e.,
$\sup_{(m,\mu)}\|\RL_\varepsilon^\lambda(m,\mu)-R^\lambda(m,\mu)\|_2\le\varepsilon$.
The following consequence of strong concavity gives a sufficient condition for this approximation property.

\begin{proposition}\label{prop:payoff-response-error}
Under {condition} \eqref{eq assumption entropy}, for every $\xi\in\mathcal A$,
{
\begin{equation}\label{eq:payoff-response-error}
 \begin{aligned}
&J^\lambda(R^\lambda(m,\mu),m,\mu)-J^\lambda(\xi,m,\mu) \geq\frac{\lambda\kappa}{2}
       \|\xi-R^\lambda(m,\mu)\|_2^2.
 \end{aligned}
\end{equation}
}
Consequently, if either method returns responses with a payoff difference at most $\lambda\kappa\varepsilon^2/2$, uniformly over $(m,\mu)\in\mathcal M$, then {\eqref{eq error best response RL}} holds with $\varepsilon_n=\varepsilon$.
\end{proposition}
\begin{proof}
For $a\in(0,1)$, maximality of $R^\lambda(m,\mu)$ and strong concavity on the convex set $\mathcal A$ give
{
\[
 \begin{aligned}
 J^\lambda(R^\lambda(m,\mu),m,\mu)
 &\geq J^\lambda((1-a)R^\lambda(m,\mu)+a\xi,m,\mu) \geq(1-a)J^\lambda(R^\lambda(m,\mu),m,\mu)
      +aJ^\lambda(\xi,m,\mu)\\
 &\quad+\frac{\lambda\kappa}{2}a(1-a)
             \|\xi-R^\lambda(m,\mu)\|_2^2.
 \end{aligned}
\]
}
Subtract the first term on the last right-hand side, divide by $a$, and let $a\downarrow0$.
\end{proof}
Condition~\eqref{eq error best response RL} is an assumption on the output of either method; it is not inferred from their fitting objectives.

\begin{remark}[Payoff gap of a boundary policy]\label{rem:payoff-gap}
Let $\xi^\theta=\xi^{\theta;0,x_0,1}$ be the control induced by $b_\theta$ from initial mass $1$.
At each level $z\in(0,1)$, its stopping time is
\[
 \tau_z^\theta=\inf\{0\leq s<T:b_\theta(s,X_s)\leq z\}\wedge T.
\]
Under Assumption~\ref{ass:boundary-representation}, combining the payoff identity \eqref{eq:payoff-identity} with Corollary~\ref{cor:optimal-graph-policy} gives
\[
\begin{aligned}
 &J^\lambda(R^\lambda(m,\mu),m,\mu)-J^\lambda(\xi^\theta,m,\mu)\\
 &\qquad=\int_0^1\E\Big[\mathcal W(0,x_0,z)-\int_0^{\tau_z^\theta}e^{-\rho s}H(s,X_s,z)\,\dd s\Big]\dd z\geq0.
\end{aligned}
\]
For each $z$, the expectation on the right is the loss in expected payoff from using $\tau_z^\theta$ in the stopping problem \eqref{optst}.
\end{remark}

\section{Convergence of the fixed point algorithms to $\lambda$-MFGEs}
\label{sec:fictplay}
In this section 
we establish new convergence rates for the (exact) $\lambda$-BR and $\lambda$-FP algorithms and
we quantify the goodness of the $(\beps, \lambda)$-BR and $(\beps, \lambda)$-FP algorithms with approximate best response in terms of the size of the error $\beps$.

\subsection{Convergence rates and error bound analysis for the BR algorithms}
We first discuss the following result for contractive $\lambda$-MFGs. 
\begin{theorem}[Convergence rate for contractive $\lambda$-BR]
    \label{theorem Best response existence uniqueness and BR}
    Assume $\lambda >0$ and  $\frac L{\lambda \kappa} < 1$, then there exists a unique $\lambda$-MFGE $\hat \xi$ and $ \|   \xi^{*,n} -  \hat \xi \| _2 \leq  \big( \frac{L}{\lambda \kappa} \big) ^n  \|  \xi^{0} -  \hat \xi \| _2$.
\end{theorem}
\begin{proof}
    If $\frac L{\lambda \kappa} < 1$, 
    by Lemma \ref{lemma best response Lipschitz} the best-response map is a contraction from $\A$ into itself. 
    Here, $\A$ is endowed with the norm \eqref{eq norm A}, identifying processes which coincide $\P\otimes dt$-a.e.. Furthermore, it is complete, being a closed subset of $L^2(\Omega\times[0,T])$.
    Thus, the existence and uniqueness of a $\lambda$-MFGE $\hat \xi$ follows by Banach's fixed point theorem, which also gives the convergence rate $ \|   \xi^{*,n} -  \hat \xi \| _2 \leq  \big( \frac L{\lambda \kappa} \big) ^n \|   \xi^{0} -  \hat \xi \| _2 $.
\end{proof}

\begin{lemma}
    \label{lemma error bound Best response iteration}
Assume $\lambda >0$ and \eqref{eq error best response RL}. 
Then, after $n$ iterations of the $(\beps, \lambda)$-BR algorithm $(\xi^{\beps,k})_k$, the error with respect to the (exact) $\lambda$-BR algorithm $(\xi^{*,n})_n$ satisfies the bound
    $$ 
    \|  \xi ^{\beps,n} -  \xi^{*,n}\| _2 \leq \sum_{k=1}^n  \eps_k  \Big (\frac L{\lambda \kappa} \Big)^{n-k}.
    $$
\end{lemma}
\begin{proof}
We first write
     $$
     \begin{aligned}
    \|  \xi ^{\beps,n} - \xi^{*,n}\| _2 
    &  =   \big\| \begin{matrix} \RL^\lambda_{\eps_n} \end{matrix} ( \Gamma(  \xi ^{\beps,n-1} ))  - R^\lambda( \Gamma(  \xi ^{*,n-1})) \big\|_2   \\
     & \leq   \big\| \begin{matrix} \RL^\lambda_{\eps_n} \end{matrix}( \Gamma(  \xi ^{\beps,n-1} ))  - R^\lambda( \Gamma(  \xi ^{\beps,n-1})) \big\|_2  + \big\| R^\lambda( \Gamma( \xi ^{\beps,n-1} ))  - R^\lambda( \Gamma( \xi ^{*,n-1})) \big\|_2.     \end{aligned}
    $$
    Then, using our assumptions on $\RL^\lambda_{\eps_n}$ and Lemma \ref{lemma best response Lipschitz}, we find
     $$
     \begin{aligned}
    \|  \xi ^{\beps,n} -  \xi^{*,n}\| _2 
    & \leq \eps_n + \frac L{\lambda \kappa} \big\| \xi ^{\beps,n-1} - \xi^{*,n-1} \big\| _2,
     \\
     \end{aligned}
    $$
    and  a simple induction argument (with both algorithms start from the same $\xi^0$) leads to 
    $$ 
    \|  \xi ^{\beps,n} -  \xi^{*,n}\| _2 \leq \sum_{k=1}^n  \eps_k  \Big (\frac L{\lambda \kappa}\Big)^{n-k},
    $$
    proving the error bound.  
\end{proof}

\begin{theorem}[Non-asymptotic error bound for contractive $(\beps, \lambda)$-BR]
\label{theorem error bound contractive BR}
Assume $\lambda >0$, \eqref{eq error best response RL} and $\frac L{\lambda \kappa} < 1$.
Then, we have
$$
    \begin{aligned}
    \|  \xi ^{\beps,n} -  \hat \xi \| _2 \leq \sum_{k=1}^n  \eps_k  \left(\frac L{\lambda \kappa} \right)^{n-k} + 2 \sqrt T \left( \frac L{\lambda \kappa} \right) ^n, \quad \forall \ n. 
    \end{aligned}
    $$
For any error bound $\delta>0$, choosing $\eps_k \leq (1- \frac{L}{ \lambda \kappa } ) \delta$ for $k\leq n$, we have 
$$ 
\|  \xi ^{\beps,n} -  \hat \xi \| _2 \leq {\delta + (2\sqrt{T}-\delta)
\left(\frac{L}{\lambda\kappa}\right)^n}.
$$
\end{theorem}
\begin{proof}
    Recalling that $\|\xi \| _2 \leq \sqrt T$ for any $\xi \in \mathcal A$, from Theorem \ref{theorem Best response existence uniqueness and BR} we obtain $\| \xi^{*,n} -  \hat \xi \| _2 \leq 2 \sqrt T \big( \frac L{\lambda \kappa} \big) ^n$.  
    This, together with Lemma \ref{lemma error bound Best response iteration}, gives
    $$
    \begin{aligned}
    \|  \xi ^{\beps,n} -  \hat \xi \| _2 & \leq   \|  \xi ^{\beps,n} -  \xi^{*,n}\| _2 + \|  \xi^{*,n} -  \hat \xi \|_2 \leq \sum_{k=1}^n  \eps_k  \left(\frac L{\lambda \kappa} \right)^{n-k} + 2 \sqrt T \left( \frac L{\lambda \kappa} \right) ^n. 
    \end{aligned}
    $$
    Furthermore, for $\eps_k \leq (1- \frac{L}{ \lambda \kappa } )\delta$, we have 
    $$
    \begin{aligned}
    \|  \xi ^{\beps,n} -  \hat \xi \| _2 & \leq  \delta  \left( 1- \frac{L}{ \lambda \kappa } \right) \sum_{k=1}^n  \left( \frac L{\lambda \kappa} \right)^{n-k} +  2 \sqrt T \left( \frac L{\lambda \kappa} \right) ^n\\
&= \delta \left[1-\left(\frac{L}{\lambda\kappa}\right)^n\right]
+ 2\sqrt{T}\left(\frac{L}{\lambda\kappa}\right)^n
\\
&= {\delta + (2\sqrt{T}-\delta)
\left(\frac{L}{\lambda\kappa}\right)^n},
    \end{aligned}
    $$ 
which completes the proof. 
\end{proof}

In the non contractive case, an error bound of the BR can still be obtained in the supermodular case. 
\begin{theorem}[Asymptotic error bound for supermodular $(\beps, \lambda)$-BR]
\label{theorem error bound supermod BR}
Assume $\lambda >0$ and $\frac L{\lambda \kappa} \geq 1$. 
Under Assumption \ref{assumption supermod}, with $\xi^0$ initialized at the latest or at the earliest strategy (see the  Remark \ref{remark exact BR and FP}), let $\hat \xi$ be the $\lambda$-MFGE to which $\xi ^{*,n}$ converges.
For a target error $\delta>0$, and a number of iterations $n$, choose $\eps_k \leq \frac{6 }{\pi^2 } \big( \frac L{\lambda \kappa}\big)^{-(n-k)} \frac1{k^2} \delta$. 
Then
$
\|  \xi ^{\beps, n} -  \hat \xi \| _2 \leq \|  \xi^{*,n} -  \hat \xi \| _2  + \delta.
$
\end{theorem}

\begin{proof}

    First, because of the convergence of the exact BR in the supermodular case (see \cite{dianetti.ferrari.fischer.nendel.2022unifying} and the  Remark \ref{remark exact BR and FP}), we know that for the chosen initialization one has $\hat \xi = \lim_n \xi^{*,n}$. 
    The triangular inequality gives
    $$
    \|  \xi ^{\beps, n} -  \hat \xi \| _2 \leq \|  \xi ^{\beps, n} -  \xi^{*,n}\| _2 + \|  \xi^{*,n} -  \hat \xi \| _2  . $$
    Next, by using  Lemma \ref{lemma error bound Best response iteration} and the chosen $\varepsilon_k$, we find
    $$
    \begin{aligned}
      \|  \xi ^{\beps, n} -  \hat \xi \| _2 
    & \leq  \|  \xi^{*,n} -  \hat \xi \| _2  +   \delta \frac{6 }{\pi^2 }   \sum_{k=1}^n \frac1{k^2} \Big ( \frac L{\lambda \kappa} \Big)^{-(n-k)} \Big ( \frac L{\lambda \kappa} \Big)^{n-k} \\
    & \leq \|  \xi^{*,n} -  \hat \xi \| _2  + \delta \frac{6 }{\pi^2 }   \sum_{k=1}^\infty \frac1{k^2} 
    = \|  \xi^{*,n} -  \hat \xi \| _2  +\delta,
    \end{aligned}
    $$ 
    which completes the proof.
\end{proof}

\subsection{Convergence rates and error bound analysis for the FP algorithms}

\subsubsection{Convergence rates for the (exact) $\lambda$-FP algorithm}
Our first result on the convergence of the $\lambda$-FP holds in the contractive case. 
\begin{theorem}[Convergence rate for contractive $\lambda$-FP]
    \label{theorem FP convergence contraction}
    Assume $\lambda>0$ and $\frac L{\lambda\kappa}<1$.
    Then, the (exact) $\lambda$-FP algorithm $(\bar\xi^{*,n})_n$
    converges to the unique $\lambda$-MFGE $\hat\xi$ (cf. Theorem \ref{theorem error bound contractive BR}). 
    In particular,
    for every $n\geq1$, we have 
    $
    \| \bar\xi^{*,n}-\hat\xi\|_2
    \leq
    (n+1)^{-\left(1-\frac L{\lambda\kappa}\right)}
    \|\bar\xi^0-\hat\xi\|_2.
    $
\end{theorem}

\begin{proof}
    Since $\frac L{\lambda\kappa}<1$, the existence
    and uniqueness of the $\lambda$-MFGE $\hat\xi$ follow from
    Theorem \ref{theorem Best response existence uniqueness and BR}.

    By the definition of the FP algorithm, we have
    $$
    \begin{aligned}
    \| \bar\xi^{*,n}-\hat\xi\|_2
    &= \Big\|
    \frac1n R^\lambda(\Gamma(\bar\xi^{*,n-1}))
    +\frac{n-1}{n}\bar\xi^{*,n-1}
    -\hat\xi
    \Big\|_2 \nonumber\\
    &\leq
    \frac1n
    \|R^\lambda(\Gamma(\bar\xi^{*,n-1}))
    -R^\lambda(\Gamma(\hat\xi))\|_2
    +\frac{n-1}{n}
    \|\bar\xi^{*,n-1}-\hat\xi\|_2,
    \end{aligned}
    $$
    where we used
    $R^\lambda(\Gamma(\hat\xi))=\hat\xi$.

    Then, by Lemma \ref{lemma best response Lipschitz},
    $$
    \begin{aligned}
    \| \bar\xi^{*,n}-\hat\xi\|_2
    &\leq
    \Big(\frac{n-1}{n}
    +\frac{L}{n\lambda\kappa}\Big)
    \|\bar\xi^{*,n-1}-\hat\xi\|_2 
    = \Big(1-\frac{1-\frac L{\lambda\kappa}}{n}\Big)
    \|\bar\xi^{*,n-1}-\hat\xi\|_2.
    \end{aligned}
    $$

    By induction, we obtain
    $$
    \| \bar\xi^{*,n}-\hat\xi\|_2
    \leq
    \prod_{k=1}^n
    \Big(1-\frac{1-\frac L{\lambda\kappa}}{k}\Big)
    \|\bar\xi^0-\hat\xi\|_2.
    $$

    Finally, using $1-x\leq e^{-x}$ and
    $\sum_{k=1}^n\frac1k\geq\log(n+1)$, we find
    $$
    \begin{aligned}
    \prod_{k=1}^n
    \Big(1-\frac{1-\frac L{\lambda\kappa}}{k}\Big)
    &\leq
    \exp\Big(
    -\Big(1-\frac L{\lambda\kappa}\Big)
    \sum_{k=1}^n\frac1k
    \Big)
    \leq
    (n+1)^{-\left(1-\frac L{\lambda\kappa}\right)}.
    \end{aligned}
    $$
    Since $\frac L{\lambda\kappa}<1$,
    the right-hand side converges to zero as
    $n\to\infty$, which proves the result.
\end{proof}

Next, we establish the order of the exploitability error, as well as a rate of convergence for the $\lambda$-FP  $(\bar\xi^{*,n})_{n\geq 0}$ to the equilibrium, in the case of monotone data.
\begin{theorem}[Exploitability and convergence rate for monotone  $\lambda$-FP]
\label{theorem exact FP}
Assume that $\lambda>0$ and that Assumption \ref{assumption monotonicity}  holds. Let
$(\bar\xi^{*,n})_{n\geq 0}$ be the (exact) $\lambda$-FP algorithm, i.e.,
\begin{equation*}
\label{eq:exact-FP-exploitability}
    \zeta^{*,n+1}
    :=
    R^\lambda\big(\Gamma(\bar\xi^{*,n})\big),
    \qquad
    \bar\xi^{*,n+1}
    :=
    \frac{1}{n+1}\zeta^{*,n+1}
    +
    \frac{n}{n+1}\bar\xi^{*,n}.
\end{equation*}
For $n\geq 1$, define
\begin{equation}
\label{eq:def-exploitability-rn}
    r_n
    :=
    \sup_{\xi\in\mathcal A}
    \left\{
        J^\lambda\big(
            \xi,\Gamma(\bar\xi^{*,n})
        \big)
        -
        J^\lambda\big(
            \bar\xi^{*,n},\Gamma(\bar\xi^{*,n})
        \big)
    \right\}.
\end{equation}
Then
\begin{equation}
\label{eq:exploitability-rate-rn}
    r_n
    \leq
    \frac{r_1}{n}
    \exp\left(
        \frac{2L^2}{(\lambda \kappa)^2}
    \right),
    \qquad n\geq 1.
\end{equation}
In particular,
\[
    r_n=O\left(\frac1n\right).
\]
Equivalently, there exists a constant $C>0$, independent of $n$,
such that
\begin{equation}
\label{eq:exact-FP-exploitability-bound}
    J^\lambda\big(
        \bar\xi^{*,n},\Gamma(\bar\xi^{*,n})
    \big)
    -
    J^\lambda\big(
        \xi,\Gamma(\bar\xi^{*,n})
    \big)
    \geq
    -\frac{C}{n},
    \qquad
    \forall \xi\in\mathcal A.
\end{equation}
Furthermore, denoting by $\hat\xi$ the (unique) $\lambda$-MFGE (see \cite[Theorem 3.9]{dianetti2025entropy}), we get the following rate of convergence of the sequences $(\zeta^{*,n+1})_n$ and  $(\bar{\xi}^{*,n})_n$ towards the equilibrium process $\hat\xi$: 
\begin{align}\label{dist_control}
\frac{1}{2} \Bigg\{||{\zeta^{*,n+1}}-\hat\xi||_2+||{\bar{\xi}^{*,n}-\hat\xi}||_2 \Bigg\}
&\leq
\sqrt{\frac{2 r_1}{\lambda\kappa}}\,
\exp\!\left(\frac{L^2}{(\lambda\kappa)^2}\right)n^{-1/2}.
\end{align}
\end{theorem}

\begin{proof}
To simplify the presentation, we set up some notation. First, notice that for a given $(m,\mu) \in \Gamma({\mathcal{A}})$ and $\xi \in \mathcal{A}$, by using the identification between controls and associated measures given by $\eqref{eq consistency singular control}$,
we can rewrite $J^\lambda$ as follows:
\begin{align*}
J^\lambda(\xi,m,\mu)=\int_0^T \int_{\mathbb{R}^d} \left(e^{-\rho t}f(t,x,m_t)m_t^{\xi}(dx)dt+e^{-\rho t}g(t,x,\mu)\mu^{\xi}(dt,dx)\right)+\lambda \mathbb{E}\int_0^T e^{-\rho t}{\mathcal{E}}(\xi_t)dt.
\end{align*}

We now introduce the bilinear form notation 
$$\langle f(m), m' \rangle:=\int_0^T\int_{\mathbb{R}^d}e^{-\rho t}f(t, x, m_t)m_t'(dx)dt,\quad \langle g(\mu), \mu' \rangle:=\int_{[0, T]\times \mathbb{R}^d}e^{-\rho t}g(t, x, \mu)\mu'(dt, dx),
$$
where $(\mu, m), (\mu', m')\in \mathcal{P}_2([0, T]\times \mathbb{R}^d)\times M_2$.
Therefore, $J^\lambda$ writes as follows:
\begin{align*}
J^\lambda(\xi,m,\mu)=\langle f(m),m^\xi \rangle +\langle g(\mu),\mu^\xi \rangle+\lambda \mathbb{E}\int_0^T e^{-\rho t}{\mathcal{E}}(\xi_t)dt.
\end{align*}
For ease of notation, set
\[
    \bar\xi ^n:=\bar\xi^{*,n},
    \qquad
    \zeta ^{n+1}:=\zeta^{*,n+1},
    \qquad
    (m^n, \mu ^n):=\Gamma(\bar\xi^n),
\]
and
\[
    \alpha_n:=\frac{1}{n+1}.
\]
Then Algorithm~\nw{\ref{algo 2}} gives
\begin{equation}
\label{eq:FP-update-proof}
    \zeta^{n+1}=R^\lambda(m^n,\mu^n),
    \qquad
    \bar\xi^{n+1}
    =
    (1-\alpha_n)\bar\xi^n+\alpha_n\zeta^{n+1}.
\end{equation}
We divide the proof into four steps.\\
\noindent \textit{Step 1.} Since
\[
    \zeta^{n+1}
    =
    R^\lambda(m^n,\mu^n)
    \in
    \arg\max_{\xi\in\mathcal A}J^\lambda(\xi,m^n,\mu^n),
\]
the supremum in \eqref{eq:def-exploitability-rn} is attained at
$\zeta^{n+1}$. Therefore,
\begin{equation}
\label{eq:rn-best-response-gap}
    r_n
    =
    J^\lambda(\zeta^{n+1},m^n,\mu^n)
    -
    J^\lambda(\bar\xi^n,m^n,\mu^n).
\end{equation}
By Proposition~\ref{prop:payoff-response-error}, applied with $(m,\mu)=(m^n,\mu^n)$ and $\xi=\bar\xi^n$, we obtain
\begin{equation*}
    \frac{\lambda \kappa}{2}
    \|\zeta^{n+1}-\bar\xi^n\|_2^2
    \leq r_n.
\end{equation*}
Using the update rule of the $\lambda$-FP algorithm, we consequently have
\begin{align}\label{diffup}
\|\bar \xi^{n+1}-\bar\xi^n\|_2^2=\alpha_n^2 \| \zeta^{n+1}-\bar\xi^n\|_2^2 \leq \frac{2 \alpha_n^2 }{\lambda \kappa} r_n.
\end{align}

\medskip

\noindent
\textit{Step 2.} For $\xi,\bar\xi,\eta\in\mathcal A$, define
\[
    \delta(\xi,\bar\xi;\eta)
    :=
    J^\lambda(\xi,\Gamma(\eta))
    -
    J^\lambda(\bar\xi,\Gamma(\eta)).
\]
From Assumption \ref{assumption monotonicity}, we deduce that 
\begin{equation*}
\label{eq:C1-delta}
\delta(\xi,\bar\xi;\xi)
    - \delta(\xi,\bar\xi;\bar\xi)
    \leq0,
    \qquad
    \xi,\bar\xi\in\mathcal A.
\end{equation*}
Taking $\xi=\bar\xi^{n+1}$ and $\bar\xi=\bar\xi^n$,
we find
\begin{equation}
\label{eq:C1-FP}
    \delta(
        \bar\xi^{n+1},\bar\xi^n;\bar\xi^{n+1}
    )
    -
    \delta(
        \bar\xi^{n+1},\bar\xi^n;\bar\xi^n
    )
    \leq0.
\end{equation}
Recall that
\[
    \Gamma(\xi)=(m^\xi,\mu^\xi),
\]
and that
\[
    m^{(1-\alpha)\xi+\alpha\zeta}
    =
    (1-\alpha)m^\xi+\alpha m^\zeta,
    \qquad
    \mu^{(1-\alpha)\xi+\alpha\zeta}
    =
    (1-\alpha)\mu^\xi+\alpha\mu^\zeta.
\]
Moreover, we have the representation
\begin{equation}
\label{eq:J-representation-appendix}
    J^\lambda(\xi,m,\mu)
    =
    \langle f(m),m^\xi\rangle
    +
    \langle g(\mu),\mu^\xi\rangle
    +
    \lambda
    \E\left[
        \int_0^T e^{-\rho t}\mathcal{E}(\xi_t)\,dt
    \right].
\end{equation}
Using the $\lambda$-FP update
\[
    \bar\xi^{n+1}-\bar\xi^n
    =
    \alpha_n(\zeta^{n+1}-\bar\xi^n),
\]
and the linearity of $\xi\mapsto(m^\xi,\mu^\xi)$, together with the fact that, by \eqref{eq:J-representation-appendix}, the entropy terms cancel in the differences $\delta(\xi,\bar\xi;\eta)-\delta(\xi,\bar\xi;\eta')$ (so that these differences are linear in $(m^\xi-m^{\bar\xi},\mu^\xi-\mu^{\bar\xi})$), we obtain
\begin{align}
&
\delta(
    \bar\xi^{n+1},\bar\xi^n;\bar\xi^{n+1}
)
-
\delta(
    \bar\xi^{n+1},\bar\xi^n;\bar\xi^n
)=
\alpha_n
\Big[
    \delta(
        \zeta^{n+1},\bar\xi^n;\bar\xi^{n+1}
    )
    -
    \delta(
        \zeta^{n+1},\bar\xi^n;\bar\xi^n
    )
\Big].
\label{eq:linearity-key}
\end{align}
Since $\alpha_n>0$, combining
\eqref{eq:C1-FP} and \eqref{eq:linearity-key} gives
\[
    \delta(
        \zeta^{n+1},\bar\xi^n;\bar\xi^{n+1}
    )
    \leq
    \delta(
        \zeta^{n+1},\bar\xi^n;\bar\xi^n
    ).
\]
The right-hand side is $r_n$ by
\eqref{eq:rn-best-response-gap}. Hence
\begin{equation}
\label{eq:key-monotonicity-bound}
    J^\lambda(\zeta^{n+1},m^{n+1},\mu^{n+1})
    -
    J^\lambda(\bar\xi^n,m^{n+1},\mu^{n+1})
    \leq r_n.
\end{equation}

\medskip

\noindent
\textit{Step 3.} Since
\[
    \zeta^{n+2}
    =
    R^\lambda(m^{n+1},\mu^{n+1}),
\]
we have
\begin{equation*}
\label{eq:rnplus1-definition}
    r_{n+1}
    =
    J^\lambda(\zeta^{n+2},m^{n+1},\mu^{n+1})
    -
    J^\lambda(\bar\xi^{n+1},m^{n+1},\mu^{n+1}).
\end{equation*}
By concavity of
$\xi\mapsto J^\lambda(\xi,m^{n+1},\mu^{n+1})$ and
\eqref{eq:FP-update-proof},
\begin{align*}
J^\lambda(\bar\xi^{n+1},m^{n+1},\mu^{n+1})
\geq{}&
(1-\alpha_n)
J^\lambda(\bar\xi^n,m^{n+1},\mu^{n+1})+
\alpha_n
J^\lambda(\zeta^{n+1},m^{n+1},\mu^{n+1}).
\end{align*}
Thus,
\begin{align*}
r_{n+1}
\leq{}&
J^\lambda(\zeta^{n+2},m^{n+1},\mu^{n+1})
-
J^\lambda(\zeta^{n+1},m^{n+1},\mu^{n+1})
\nonumber\\
&+
(1-\alpha_n)
\left[
    J^\lambda(\zeta^{n+1},m^{n+1},\mu^{n+1})
    -
    J^\lambda(\bar\xi^n,m^{n+1},\mu^{n+1})
\right].
\end{align*}
Using \eqref{eq:key-monotonicity-bound}, we conclude that
\begin{equation}
\label{eq:rn-intermediate-recursion}
    r_{n+1}
    \leq
    (1-\alpha_n)r_n+D_n,
\end{equation}
where
\begin{equation*}
\label{eq:Dn-definition}
    D_n
    :=
    J^\lambda(\zeta^{n+2},m^{n+1},\mu^{n+1})
    -
    J^\lambda(\zeta^{n+1},m^{n+1},\mu^{n+1}).
\end{equation*}

We now estimate $D_n$.  Observe that we have
\begin{align*}
D_n=&
\left(J^\lambda(\zeta^{n+2},m^{n+1},\mu^{n+1})
-
J^\lambda(\zeta^{n+1},m^{n+1},\mu^{n+1}) \right.
\nonumber\\
& \left. -
J^\lambda(\zeta^{n+2},m^n, \mu^n)
+
J^\lambda(\zeta^{n+1},m^n,\mu^n) \right)+\left(J^\lambda(\zeta^{n+2},m^n, \mu^n)
-
J^\lambda(\zeta^{n+1},m^n,\mu^n)\right)
\end{align*}
From the above, by using the Lipschitz estimate proved in Lemma \ref{est}, the $\lambda \kappa$-strong concavity of the map $J^{\lambda}(\cdot, m^n,\mu^n)$ {(cf.~Proposition~\ref{prop:payoff-response-error})} and the fact that $\zeta^{n+1}$ maximizes $J^{\lambda}(\cdot, m^n,\mu^n)$,  we derive
\begin{align*}
D_n \leq L \|\bar{\xi}^{n+1}-\bar{\xi}^{n}\|_2 \|{\zeta}^{n+2}-{\zeta}^{n+1}\|_2-\frac{\lambda \kappa}{2} \|{\zeta}^{n+2}-{\zeta}^{n+1}\|_2^2.
\end{align*}
By using now the identity 
$$Lab-\frac{c}{2}b^2=\frac{L^2a^2}{2c}-\frac{c}{2}\left(b-\frac{L}{c}a\right)^2\leq \frac{L^2a^2}{2c},$$
we deduce that 
$$D_n \leq \frac{L^2}{2 \lambda \kappa} \|\bar\xi^{n+1}-\bar\xi^n\|_2^2.$$
Consequently, by also using \eqref{diffup},we get that
\begin{equation}
\label{eq:Dn-final}
    D_n
    \leq K \alpha_n^2 r_n,
\end{equation}
with $K:=\frac{2L^2}{(\lambda \kappa)^2}.$ Combining \eqref{eq:rn-intermediate-recursion} and
\eqref{eq:Dn-final}, and recalling that
$\alpha_n=1/(n+1)$, we obtain
\begin{align*}
r_{n+1}
&\leq
\left(
    1-\alpha_n
    +
     K \alpha_n^2
\right)r_n = \frac{n}{n+1}
\left[
    1
    +
     \frac{K}{n(n+1)}
\right]r_n.
\end{align*}
\noindent
\textit{Step 4.} 
Iterating from $1$ to $n-1$, we obtain
\begin{align*}
r_n
\leq
r_1
\prod_{k=1}^{n-1}
\frac{k}{k+1}
\left(
    1+\frac{K}{k(k+1)}
\right)
=
\frac{r_1}{n}
\prod_{k=1}^{n-1}
\left(
    1+\frac{K}{k(k+1)}
\right).
\label{eq:rn-product-final}
\end{align*}
Using $1+x\leq e^x$ for $x\geq0$,
\begin{align*}
\prod_{k=1}^{n-1}
\left(
    1+\frac{K}{k(k+1)}
\right)
&\leq
\exp\left(
    K\sum_{k=1}^{n-1}\frac{1}{k(k+1)}
\right)=
\exp\left(
    K\left(1-\frac1n\right)
\right)
\leq e^K.
\end{align*}
Consequently,
\[
    r_n
    \leq
    \frac{r_1e^K}{n}
    =
    \frac{r_1}{n}
    \exp\left(K
    \right),
\]
which proves \eqref{eq:exploitability-rate-rn}. Finally, by the definition of $r_n$, for every $\xi\in\mathcal A$,
\[
    J^\lambda\big(
        \xi,\Gamma(\bar\xi^{*,n})
    \big)
    -
    J^\lambda\big(
        \bar\xi^{*,n},\Gamma(\bar\xi^{*,n})
    \big)
    \leq r_n.
\]
Together with \eqref{eq:exploitability-rate-rn}, this yields
\eqref{eq:exact-FP-exploitability-bound}, and the proof is complete.\\

\noindent Let us now prove the second part of the Theorem, namely \eqref{dist_control}. The proof is organized in several steps.\\

\noindent \textit{Step 1.} 
Fix the measures $(m,\mu) \in \mathcal{M}$. By using the assumption on the entropy functional \eqref{eq assumption entropy}, together with the linearity of  the other
terms involved in the payoff functional $ J^\lambda(\xi,m,\mu)$ with respect to $\xi$, we get, for every $\xi,\zeta \in \mathcal{A}$,
\begin{equation*}\label{eq:strongconcavity}
\begin{split}
J^\lambda ((1-\theta)\xi+\theta \zeta,m,\mu )
\geq{}&(1-\theta)J^\lambda(\xi,m,\mu)+\theta J^\lambda(\zeta,m,\mu)+\frac{\lambda\kappa}{2}\theta(1-\theta)||\xi-\zeta||^2_2.
\end{split}
\end{equation*}
\textit{Step 2.} Assume that $\widehat\xi$ maximizes $J^\lambda(\cdot,m,\mu)$ over $\A$.
By Proposition~\ref{prop:payoff-response-error}, we have
\begin{equation}\label{eq:quadraticgap}
J^\lambda(\widehat\xi,m,\mu )-J^\lambda(\eta,m,\mu)
\geq\frac{\lambda\kappa}{2}||\widehat\xi-\eta||_2^2.
\end{equation}
\textit{Step 3.} From the Lasry-Lions monotonicity Assumption \ref{assumption monotonicity}, we get
\begin{align}\label{Lasryineq}
J^\lambda(\hat\xi, \Gamma(\bar{\xi}^{*,n}))-J^\lambda(\bar{\xi}^{*,n}, \Gamma(\bar{\xi}^{*,n})) \geq J^\lambda(\hat\xi, \Gamma(\hat\xi))-J^\lambda(\bar{\xi}^{*,n}, \Gamma(\hat\xi)).
\end{align}
Combining \eqref{eq:quadraticgap} with \eqref{Lasryineq}, we derive
\begin{align*}
J^\lambda(\hat\xi, \Gamma(\bar{\xi}^{*,n}))-J^\lambda(\bar{\xi}^{*,n}, \Gamma(\bar{\xi}^{*,n})) \geq \frac{\lambda\kappa}{2}||\hat\xi-\bar{\xi}^{*,n}||_2^2.
\end{align*}
By using \eqref{eq:quadraticgap}  again, since $\zeta^{*,n+1}$ maximizes $J^\lambda(\cdot,\Gamma(\bar\xi^{*,n}))$, we get
\begin{align*}
J^\lambda(\zeta^{*,n+1}, \Gamma(\bar{\xi}^{*,n}))-J^\lambda(\hat\xi, \Gamma(\bar{\xi}^{*,n})) \geq \frac{\lambda\kappa}{2}||\zeta^{*,n+1}-\hat\xi||_2^2.
\end{align*}
By adding the two above inequalities, and by using the definition of the exploitability error $r_n$ (see \eqref{eq:def-exploitability-rn}), we get that
\begin{align*}
\frac{\lambda\kappa}{2}\left(||\hat\xi-\bar{\xi}^{*,n}||_2^2 +||\hat\xi-\zeta^{*,n+1}||_2^2 \right)\leq r_n.
\end{align*}
The result follows, since $\frac12(a+b)\le\big(\frac{a^2+b^2}2\big)^{1/2}$ and $r_n\le\frac{r_1}n\exp\big(\frac{2L^2}{(\lambda\kappa)^2}\big)$.
\end{proof}

\subsubsection{Error bound analysis for $(\beps, \lambda)$-FP}
We first compare the exact $\lambda$-FP algorithm with the $(\beps, \lambda)$-FP.
\begin{lemma}
    \label{lemma error bound fictitious play} 
    Assume $\lambda>0$ and \eqref{eq error best response RL}. 
    Then, after $n$ iterations of the $(\beps, \lambda)$-FP algorithm $(\bar \xi^{\beps,k})_k$, the error compared to the (exact) $\lambda$-FP algorithm $(\bar \xi^{*,k})_k$, satisfies the bound
    $$ 
    \| \bar \xi ^{\beps,n} - \bar \xi^{*,n}\| _2 \leq  \sum_{k=1}^n  \frac{\eps_k}k \prod_{j=k+1}^n \Big (1
    + \frac{ \frac L{\lambda \kappa}  - 1}j \Big),
    $$
    with the convention $\prod_{n+1}^n =1$. 
\end{lemma} 
\begin{proof}
    We first write
     $$
     \begin{aligned}
    \| \bar \xi ^{\beps,n} - \bar \xi^{*,n}\| _2 
    & = \big\| \frac1n ( \zeta ^{\beps,n} - \zeta^{*,n}) +  \frac{n-1}n ( \bar \xi ^{\beps,n-1} - \bar \xi^{*,n-1} ) \big\| _2 \\
    & \leq   \frac1n \big\| \begin{matrix} \RL^\lambda_{\eps_n} \end{matrix} ( \Gamma( \bar \xi ^{\beps,n-1} ))  - R^\lambda( \Gamma( \bar \xi ^{*,n-1})) \big\|_2 + \frac{n-1}n \big\| \bar \xi ^{\beps,n-1} - \bar \xi^{*,n-1} \big\| _2  \\
     & \leq   \frac1n \big\| \begin{matrix} \RL^\lambda_{\eps_n} \end{matrix} ( \Gamma( \bar \xi ^{\beps,n-1} ))  - R^\lambda( \Gamma( \bar \xi ^{\beps,n-1})) \big\|_2 
     + \frac1n \big\| R^\lambda( \Gamma( \bar \xi ^{\beps,n-1} ))  - R^\lambda( \Gamma( \bar \xi ^{*,n-1})) \big\|_2 \\
     & \quad
      + \frac{n-1}n \big\| \bar \xi ^{\beps,n-1} - \bar \xi^{*,n-1} \big\| _2 . 
     \\
     \end{aligned}
    $$
    Then, using our assumptions on $\eps_n$-RL and Lemma \ref{lemma best response Lipschitz}, we find
     $$
     \begin{aligned}
    \| \bar \xi ^{\beps,n} - \bar \xi^{*,n}\| _2 
    & \leq   \frac{\eps_n}n 
      + \Big( \frac{n-1}n  + \frac{\lip(R^\lambda)}n \Big) \big\| \bar \xi ^{\beps,n-1} - \bar \xi^{*,n-1} \big\| _2 .
     \\
     \end{aligned}
    $$
    Finally,  an induction argument {(both algorithms start from the same $\bar\xi^0$)} leads to 
     $$
    \| \bar \xi ^{\beps,n} - \bar \xi^{*,n}\| _2 \leq  \sum_{k=1}^n \frac{\eps_k}k \prod_{j=k+1}^n \Big (1
    + \frac{\lip (R^\lambda) - 1}j \Big),
    $$
    thus showing the  error bound after recalling that $\lip (R^\lambda ) = \frac L{\lambda \kappa}$.
\end{proof}

\begin{theorem}[Non-asymptotic error bound for contractive $(\beps,\lambda)$-FP]
\label{theorem error bound contractive FP}
Assume $\lambda>0$, \eqref{eq error best response RL}
and $\frac L{\lambda\kappa}<1$, and
let $\hat \xi $ be the unique $\lambda$-MFGE (cf. Theorem \ref{theorem Best response existence uniqueness and BR}).
Then, we have
$$\begin{aligned}
\| \bar\xi^{\beps,n}-\hat\xi\|_2
&\leq
\sum_{k=1}^n \frac{\eps_k}{k}
\prod_{j=k+1}^n
\Big(1+\frac{\frac L{\lambda\kappa}-1}{j}\Big)
+
2\sqrt T (n+1)^{-\left(1-\frac L{\lambda\kappa}\right)},
\quad \forall \ n.
\end{aligned}$$
For any error bound $\delta>0$, choosing
$\eps_k\leq(1-\frac L{\lambda\kappa})\delta$ for $k \leq n$,
we have
$$
\| \bar\xi^{\beps,n}-\hat\xi\|_2
\leq
\delta+ 2\sqrt T
(n+1)^{-\left(1-\frac L{\lambda\kappa}\right)}.
$$
\end{theorem}

\begin{proof}
Recalling that $\|\xi\|_2\leq\sqrt T$
for any $\xi\in\mathcal A$,
from Theorem \ref{theorem FP convergence contraction}
we obtain
$\| \bar\xi^{*,n}-\hat\xi\|_2
\leq
2\sqrt T
(n+1)^{-\left(1-\frac L{\lambda\kappa}\right)}.$
This, together with Lemma
\ref{lemma error bound fictitious play}, gives
$$\begin{aligned}
\| \bar\xi^{\beps,n}-\hat\xi\|_2
&\leq
\| \bar\xi^{\beps,n}-\bar\xi^{*,n}\|_2
+\| \bar\xi^{*,n}-\hat\xi\|_2
\leq
\sum_{k=1}^n \frac{\eps_k}{k}
\prod_{j=k+1}^n
\Big(1+\frac{\frac L{\lambda\kappa}-1}{j}\Big)
+
2\sqrt T
(n+1)^{-\left(1-\frac L{\lambda\kappa}\right)}.
\end{aligned}$$

Furthermore, for
$\eps_k\leq(1-\frac L{\lambda\kappa})\delta$,
we have
$$
\| \bar\xi^{\beps,n}-\hat\xi\|_2
\leq
\delta\sum_{k=1}^n
\frac{1-\frac L{\lambda\kappa}}{k}
\prod_{j=k+1}^n
\Big(1+\frac{\frac L{\lambda\kappa}-1}{j}\Big)
+
2\sqrt T
(n+1)^{-\left(1-\frac L{\lambda\kappa}\right)}.
$$
Now, observing that
$$
\sum_{k=1}^n
\frac{1-\frac L{\lambda\kappa}}{k}
\prod_{j=k+1}^n
\Big(1+\frac{\frac L{\lambda\kappa}-1}{j}\Big)
=
1-
\prod_{j=1}^n
\Big(1+\frac{\frac L{\lambda\kappa}-1}{j}\Big) \leq 1,
$$
we obtain
$$
\| \bar\xi^{\beps,n}-\hat\xi\|_2
\leq
\delta+ 2\sqrt T
(n+1)^{-\left(1-\frac L{\lambda\kappa}\right)}.
$$
This completes the proof.
\end{proof}

\begin{theorem}[Non-asymptotic error bound for monotone $(\beps, \lambda)$-FP]
\label{theorem error bound FP monotone}
Assume $\lambda >0$ and \eqref{eq error best response RL}. 
Under Assumption \ref{assumption monotonicity}, let  $\hat \xi$ be the (unique) $\lambda$-MFGE to which $\bar \xi ^{*,n}$ {converges} (cf. Theorem \ref{theorem exact FP}).
Then
$$ 
    \| \bar \xi ^{\beps,n} - \hat \xi \| _2 
    \leq  
    2 \sqrt{\frac{2 r_1}{\lambda\kappa}}\,
\exp\!\left(\frac{L^2}{(\lambda\kappa)^2}\right)n^{-1/2}
     + \sum_{k=1}^n  \frac{\eps_k}k \prod_{j=k+1}^n \Big (1
    + \frac{ \frac L{\lambda \kappa}  - 1}j \Big), \quad \forall \ n.
    $$
Moreover, for a target error bound $\delta>0$:
\begin{enumerate}
    \item If $\frac L{\lambda \kappa} \leq  1$, choosing $\eps_k \leq \frac{3}{\pi^2 } \frac1k \delta$, we have 
    $$ 
    \| \bar \xi ^{\beps,n} - \hat \xi \| _2 \leq \delta,  \quad \forall \  
n \geq
\frac{32r_1}{\lambda\kappa\,\delta^2}
\exp\left(\frac{2L^2}{(\lambda\kappa)^2}\right).
    $$ 
    \item If $\frac L{\lambda \kappa} > 1$, for a number of iterations $n \geq
\frac{32r_1}{\lambda\kappa\,\delta^2}
\exp\left(\frac{2L^2}{(\lambda\kappa)^2}\right)$, choosing $\eps_k \leq  \frac{3 }{\pi^2 } (\frac L{\lambda \kappa})^{-(n-k)}\frac1k \delta$, we have 
    $$ 
    \| \bar \xi ^{\beps,n}- \hat \xi \| _2 \leq \delta.
    $$
\end{enumerate}
\end{theorem}
\begin{proof}
    Using the triangular inequality, Theorem \ref{theorem exact FP} and Lemma \ref{lemma error bound fictitious play}, we first find
    $$ 
    \begin{aligned}
    \| \bar \xi ^{\beps, n} - \hat \xi \| _2 
   & \leq \| \bar \xi ^{\beps, n} - \bar \xi ^{*,n} \| _2 + \| \bar \xi ^{*,n} - \hat \xi \| _2 \\
    &\leq  
    2 \sqrt{\frac{2 r_1}{\lambda\kappa}}\,
\exp\!\left(\frac{L^2}{(\lambda\kappa)^2}\right)n^{-1/2}
     + \sum_{k=1}^n  \frac{\eps_k}k \prod_{j=k+1}^n \Big (1
    + \frac{ \frac L{\lambda \kappa}  - 1}j \Big),
     \end{aligned}
    $$
    which is the first error bound. 
    
    If $\frac L{\lambda \kappa} \leq  1$ and $\eps_k \leq  \frac{3 }{\pi^2 } \frac1k \delta$, we have
    $$
    \begin{aligned}
    \| \bar \xi ^{\beps, n} - \hat \xi \| _2 
    &\leq  
    2 \sqrt{\frac{2 r_1}{\lambda\kappa}}\,
\exp\!\left(\frac{L^2}{(\lambda\kappa)^2}\right)n^{-1/2}
     +
        \delta \frac{3 }{\pi^2 } \sum_{k=1}^n \frac1{k^2} \Big ( \frac L{\lambda \kappa} \Big)^{-(n-k)} \Big ( \frac L{\lambda \kappa} \Big)^{n-k} \\
    & \leq 2 \sqrt{\frac{2 r_1}{\lambda\kappa}}\,
\exp\!\left(\frac{L^2}{(\lambda\kappa)^2}\right)n^{-1/2}  + \frac\delta2\frac{6 }{\pi^2 }   \sum_{k=1}^\infty \frac1{k^2} \\
    & \leq 2 \sqrt{\frac{2 r_1}{\lambda\kappa}}\,
\exp\!\left(\frac{L^2}{(\lambda\kappa)^2}\right)n^{-1/2}  + \frac\delta2 \leq \delta,
    \end{aligned}
    $$
    where the last inequality holds for large $n$ as in the statement. The proof in the case of $\frac L{\lambda \kappa} >  1$ follows by {similar estimates}.
\end{proof}

\begin{theorem}[Asymptotic error bound for supermodular $(\beps, \lambda)$-FP]
\label{theorem error bound FP supermodular}
Assume $\lambda >0$ and $\frac L{\lambda \kappa} \geq 1$. 
Under Assumption \ref{assumption supermod}, with {$\bar\xi^0$} initialized at the latest or at the earliest strategy (see the  Remark \ref{remark exact BR and FP}), let $\hat \xi$ be the $\lambda$-MFGE to which {$\bar\xi^{*,n}$} converges.
For a target error $\delta>0$, and a number of iterations $n$, we have:
\begin{enumerate}
    \item If $\frac L{\lambda \kappa} =  1$ and $\eps_k \leq \frac{6 }{\pi^2 } \frac1k \delta$, then {$\| \bar \xi^{\beps,n} - \hat \xi\| _2 \leq \| \bar \xi^{*,n} - \hat \xi\| _2 + \delta$}. 
    \item If $\frac L{\lambda \kappa} > 1$ and $\eps_k \leq  \frac{6 }{\pi^2 } (\frac L{\lambda \kappa})^{-(n-k)}\frac1k \delta$, then {$\| \bar \xi^{\beps,n} - \hat \xi\| _2 \leq \| \bar \xi^{*,n} - \hat \xi\| _2 + \delta$}.
\end{enumerate}
\end{theorem}

\begin{proof}
    Let $\hat \xi$ be the limiting MFGE. 
    If $\frac L{\lambda \kappa} {=}  1$ and $\eps_k {\leq} \frac{6 }{\pi^2 } \frac1k \delta$, then {Lemma~\ref{lemma error bound fictitious play} gives}
     $$
    \begin{aligned}
      {\| \bar \xi^{\beps,n} - \bar \xi^{*,n}\| _2} 
      &\leq \sum_{k=1}^n  \frac{\eps_k}k \prod_{j=k+1}^n \Big (1 + \frac{\frac L{\lambda \kappa}  - 1}j \Big)  \leq \delta  \frac{6 }{\pi^2 } \sum_{k=1}^n \frac1{k^2} \leq \delta  \frac{6 }{\pi^2 } \sum_{k=1}^\infty \frac1{k^2}  = \delta.
    \end{aligned}
    $$
    If $\frac L{\lambda \kappa} > 1$ and $\eps_k {\leq} \frac{6 }{\pi^2 } (\frac L{\lambda \kappa})^{-(n-k)}\frac1k \delta$, we instead find{, since $1+(\frac L{\lambda\kappa}-1)/j\le\frac L{\lambda\kappa}$ for $j\ge1$,}
    $$
    \begin{aligned}
      {\| \bar \xi^{\beps,n} - \bar \xi^{*,n}\| _2} 
      &\leq \sum_{k=1}^n  \frac{\eps_k}k \prod_{j=k+1}^n \Big (1 + \frac{\frac L{\lambda \kappa}  - 1}j \Big) \leq \sum_{k=1}^n  \frac{\eps_k}k \Big ({\frac L{\lambda \kappa}  } \Big)^{n-k} 
       \leq \delta  \frac{6 }{\pi^2 } \sum_{k=1}^n \frac1{k^2}  \leq \delta.
    \end{aligned}
    $$
    In both cases, {the triangle inequality gives
    $
    \| \bar \xi^{\beps,n} - \hat \xi\| _2 \leq \| \bar \xi^{\beps,n} - \bar \xi^{*,n}\| _2 + \| \bar \xi^{*,n} - \hat \xi\| _2 \leq \| \bar \xi^{*,n} - \hat \xi\| _2 + \delta$}, 
    thus completing the proof.
\end{proof}

\section{Numerical experiments}
\label{sec:experiments}
\raggedbottom
\noindent We consider a symmetric single-index model and an asymmetric eight-dimensional model.

\subsection{ Common setup}
\label{sec:experiment-discretization}
We set $T=1$ and $\rho=0.20$ and use the entropy term $\lambda\mathcal E(\xi)=-\lambda Y\log Y$, where $Y=1-\xi$. The value of $\lambda$, state dynamics, initial distribution and rewards are specified for each example below.

\subsection{A symmetric single-index example with a PDE benchmark}
\label{sec:experiment-pde-benchmark}
\paragraph{\bf Environment}
We set $\lambda=1$. Consider ten independent Ornstein--Uhlenbeck coordinates,
\[
 \dd X_t=-X_t\dd t+0.45\dd W_t,\qquad X_0\sim N(0,0.25^2I_{10}),
 \qquad Z_t=10^{-1/2}\sum_{i=1}^{10}X_t^i.
\]
The mean-field term is $S_t=\E[Y_t]$, and the rewards are
\[
 f(t,z,S_t)=0.25-0.10t+0.35S_t+z,\qquad g(z)=0.20z
\]
(with a slight abuse of notation, we write $f$ and $g$ as functions of $z=10^{-1/2}\sum_{i=1}^{10}x_i$ and of $S_t=m_t(\R^{10})=\mathbb{E}[Y_t]$).
The symmetry reduces the problem to the scalar state $Z$.

\paragraph{\bf Numerical procedure}
We compare AC and DB with a grid-PDE reference.
AC and DB learn $y=b_\theta(t,x)$ from all ten state coordinates without using the symmetry; only the PDE reference uses the scalar reduction.
We use 25 time nodes and ten fictitious-play updates with $\alpha_n=1/n$; each individual solve fits the AC critic before 80 boundary updates, or makes 350 DB updates.
The PDE grid has 121 state nodes on $[-2.5,2.5]$ and 35 mass nodes on $[0.01,0.99]$.
For the reference, AC and DB, each decision replaces the current mass by its minimum with the boundary; $S_t$ is computed after this decision, and all remaining mass is stopped at $T$.
Population simulations use Euler transitions.
Each boundary is refitted against its final mean-field term after the tenth update.

\begin{figure}[H]
 \centering
 \includegraphics[width=0.8\linewidth]{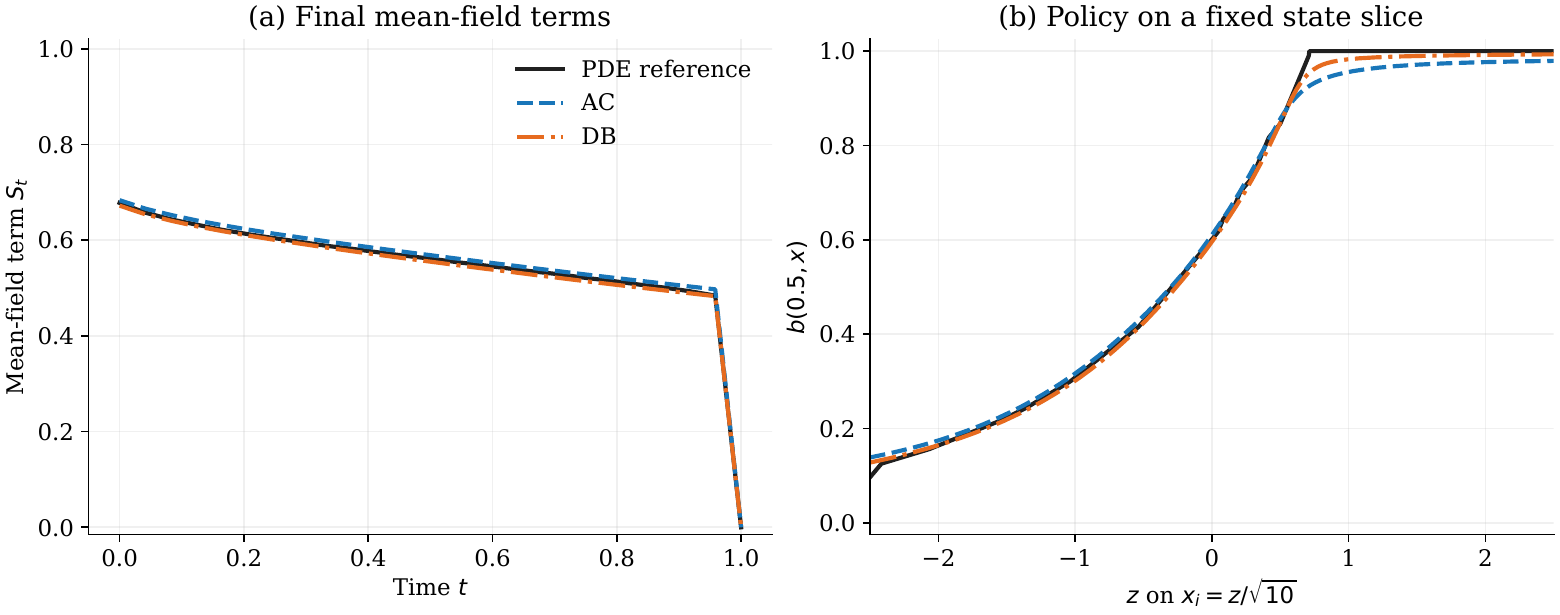}
\caption{PDE reference and full-state AC and DB at $\lambda=1$, after ten population updates and a final fit. Left: $S_t$ generated by each final policy on $16{,}384$ common independent paths. Right: $b_\theta(0.5,x)$ along the slice $x_i=z/\sqrt{10}$, $i=1,\ldots,10$, using each solver's final averaged mean-field term.}
 \label{fig:experiment-pde-benchmark}
\end{figure}

\medskip
\paragraph{\bf Results}
Figure~\ref{fig:experiment-pde-benchmark} shows that both AC and DB can accurately recover the reference solution: their final mean-field terms and displayed boundary slices closely match the grid-PDE benchmark.

\subsection{An asymmetric eight-dimensional example}
\label{sec:experiment-model}

We first introduce the specific model.
\paragraph{\bf Environment}
Set $d=d_1=8$, $T=1$, $\lambda=1$, $\rho=0.20$, and
$X_0\sim N(0,0.25^2I_8)$. The Brownian components are independent. In the
notation of Section~\ref{sec:preliminaries}, the drift and diagonal diffusion are
\begin{align}
 b_i(t,x)&=-\kappa_i(x_i-\bar x_i)+\nu_i\tanh x_i
             +\sum_j C_{ij}\tanh x_j+a_i\sin(2\pi t+\phi_i),\label{eq:experiment-drift}\\
 \sigma_{ii}(t,x)&=\sigma_i^0
       [1+0.10\tanh^2x_i+0.04\sin^2(2\pi t+\phi_i)],
       \qquad \sigma_{ij}=0\quad(i\ne j).
\end{align}
Here $\phi_i=1.7(i-1)/7$. The nonzero coupling coefficients are
$C_{i,i-1}=0.015$ for $i=2,\ldots,8$,
$C_{i,i+1}=0.020$ for $i=2,\ldots,7$, and
$C_{12}=0.025$, $C_{17}=0.010$, $C_{71}=C_{82}=0.020$.
All other entries are zero. Table~\ref{tab:model-parameters} specifies the
remaining coefficients; $w$ is the last column normalized to Euclidean norm one.

\begin{table}[ht]
\centering\small
\caption{Coefficients of the common eight-dimensional example.}
\label{tab:model-parameters}
\setlength{\tabcolsep}{5.5pt}
\begin{tabular}{c r r r r r r r r}
\toprule
$i$&$\kappa_i$&$\bar x_i$&$\sigma_i^0$&$\nu_i$&$a_i$&$c_{f,i}$&$c_{g,i}$&$w_i$ before normalization\\
\midrule
1&.55&$-.15$&.28&.10&.04&.95&.08&.30\\
2&.78&.10&.36&$-.06$&$-.02$&1.05&.12&$-.20$\\
3&1.10&$-.05$&.44&.08&.03&1.15&.10&.25\\
4&.92&.20&.31&$-.04$&.05&.90&.09&.15\\
5&1.35&.00&.52&.06&$-.03$&1.25&.14&$-.10$\\
6&.67&$-.10$&.40&$-.08$&.04&1.00&.11&.22\\
7&1.22&.15&.33&.05&$-.05$&1.10&.10&$-.18$\\
8&.88&.05&.48&$-.05$&.02&.98&.13&.12\\
\bottomrule
\end{tabular}
\end{table}

The population enters through two moments of the subprobability measure $m_t$:
\begin{equation}\label{eq:experiment-rewards}
 \begin{gathered}
 S_t=\int m_t(\dd x)=\E[Y_t],\qquad
 R_t=\int\tanh(w\cdot x)m_t(\dd x)=\E[Y_t\tanh(w\cdot X_t)],\\
 f(t,x,m_t)=0.28-0.08t+0.16S_t+0.24R_t-c_f\cdot x,
 \qquad g(t, x,\mu)=-c_g\cdot x.
 \end{gathered}
\end{equation}

\paragraph{\bf Numerical procedure}
Both methods use the boundary $y=b_\theta(t,x)$, with time and all eight state coordinates as inputs.
We simulate the state by Euler steps on $t_k=k\Delta t$, with $K=20$ and $\Delta t=0.05$, and update $Y_{k+1}=\min\{Y_k,b_\theta(t_k,X_{t_k})\}$ from $Y_0=1$.
The mean-field terms $S$ and $R$ use the mass after each decision.
The mass remaining just before $T$ earns the terminal stopping reward and is then stopped, giving $S_T=R_T=0$.
Appendix~\ref{sec:discretization} specifies the discrete payoffs and updates; Appendix~\ref{sec:numerical-details} gives the training and evaluation settings.
Transition budgets count fresh individual observations, excluding population estimation, evaluation and repeated fitting on stored data.
\medskip
\paragraph{\bf Evaluation of returned policies.}
For a returned policy $\xi$, we fix its population response $\Gamma^\Delta(\xi)$ (the discrete-time analogue of $\Gamma(\xi)$, i.e., the mean-field terms generated by $\xi$ on the discrete time grid) and search for an alternative policy $\widetilde\xi$ with higher payoff.
We report the \emph{deviation gain}, the payoff increase achieved by the alternative policy, with the discrete payoff $J_\Delta^{\lambda,\rho}$ defined in \eqref{eq:observed-reward} in Appendix~\ref{sec:discretization}:
\begin{equation}\label{eq:experiment-gain}
 J_\Delta^{\lambda,\rho}(\widetilde\xi,\Gamma^\Delta(\xi))-J_\Delta^{\lambda,\rho}(\xi,\Gamma^\Delta(\xi)).
\end{equation}
This measures how much a player can gain by changing policy while all other players keep using $\xi$. A small gain can be viewed as closer to an  Nash equilibrium.
Learning curves use a 20-step search; the final comparison uses eight starting policies and 60 steps per start.
Both methods follow the same evaluation protocol.
The reported gains concern the alternatives found by these searches and do not certify equilibrium.
The 95\% intervals describe evaluation sampling, conditional on the trained policies, estimated populations and selected deviations from a single training run.

\subsubsection{FP with known coefficients}
\label{sec:experiment-model-based} 
The coefficients $b,\sigma,f,g$ are known.
In both experiments with known coefficients, we specified $\nu_0$ so that time is sampled uniformly, $y\sim U[0.03,0.97]$, and $x$ has a standard normal distribution conditional on the sampled time. We specified $\nu_T$ as the joint law of independent $x\sim N(0,0.7^2I_d)$ and $y\sim U[0.03,0.97]$. For $\nu_{\rm act}$, sample time uniformly and states from the standard normal distribution at that time, with $y=1$.
AC first fits the marginal value function and then makes 70 boundary updates; DB makes 70 boundary updates directly. We then update $S$ and $R$ by averaging them with the resulting population response, using weight $\alpha_n=1/n$ for the response. After ten such mean-field updates, both methods repeat the same training using the last averaged $S$ and $R$, without another mean-field update.

\begin{figure}[htbp]
 \centering
 \includegraphics[width=0.8\linewidth]{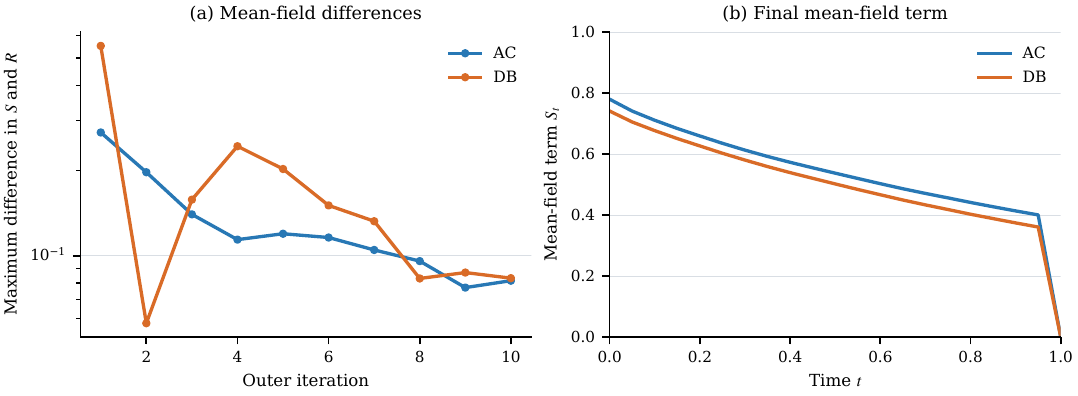}
 \caption{FP with known coefficients.
Left: maximum absolute discrepancy in $S$ and $R$ over the time grid, between the computed response and the population used for that solve, before averaging.
Right:  estimated mean-field term $S_t$ of the final policy, with $S_T=0$.}
 \label{fig:experiment-model-based}
\end{figure}

AC and DB perform similarly in this experiment, as shown in Figure~\ref{fig:experiment-model-based}; both reach small final deviation gains (Table~\ref{tab:graph-final}).

\subsubsection{FP with observed data}
\label{sec:experiment-fp}
Here $b,\sigma,f,g$ are unknown, and AC and DB use observed state paths and rewards. At each outer iteration, the inner iterations train the policy against the current mean-field. The outer update then averages the resulting population response with past responses using $\alpha_n=1/n$ in Algorithm~\ref{algo 2}. We compare 100 outer iterations with 2,400 transitions per iteration and 125 outer iterations with 1,920 transitions per iteration, giving 240,000 training transitions per method and case. After the last outer update, we perform additional inner policy updates using the resulting mean-field and 2,400 transitions, bringing the total to 242,400.

\begin{figure}[htbp]
 \centering
 \includegraphics[width=0.8\linewidth]{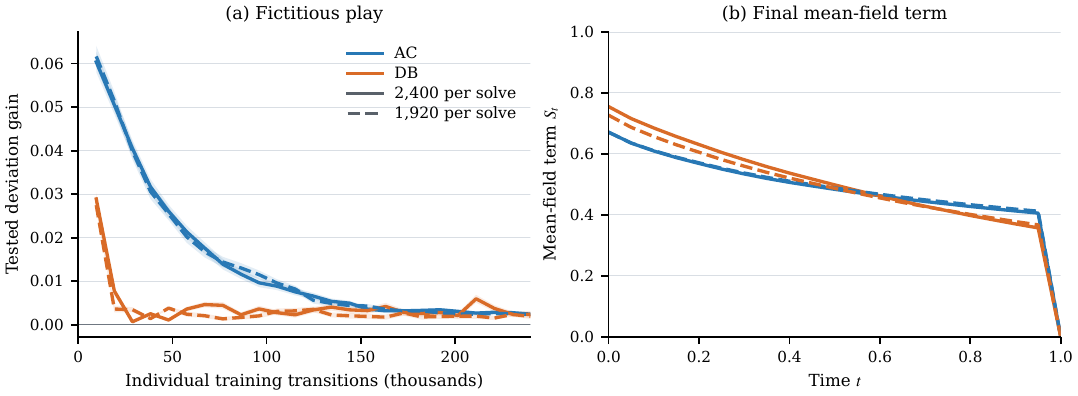}
 \caption{FP with observed data. Left: deviation gains during training, with pointwise $95\%$ paired intervals. Right: final mean-field terms $S_t$. Solid and dashed lines use $2{,}400\times100$ and $1{,}920\times125$ transitions, respectively.}
 \label{fig:experiment-fp}
\end{figure}

Figure~\ref{fig:experiment-fp} shows that DB reduces the deviation gain faster than AC in both cases: 100 outer iterations with 2,400 transitions per iteration, and 125 outer iterations with 1,920 transitions per iteration. The final gains are comparable in the 100-iteration case, while DB achieves a slightly smaller gain in the 125-iteration case (Table~\ref{tab:graph-final}).

\subsubsection{ Online learning with observed data}
\label{sec:experiment-online}
This experiment also uses unknown model coefficients and observed state paths and rewards. Here policy training and mean-field updates are interleaved: after each short training batch, we compute the mean-field generated by the current policy and use it in the next batch. Past responses are not averaged. Both methods use 96,000 individual training transitions.

\begin{figure}[H]
 \centering
 \includegraphics[width=0.8\linewidth]{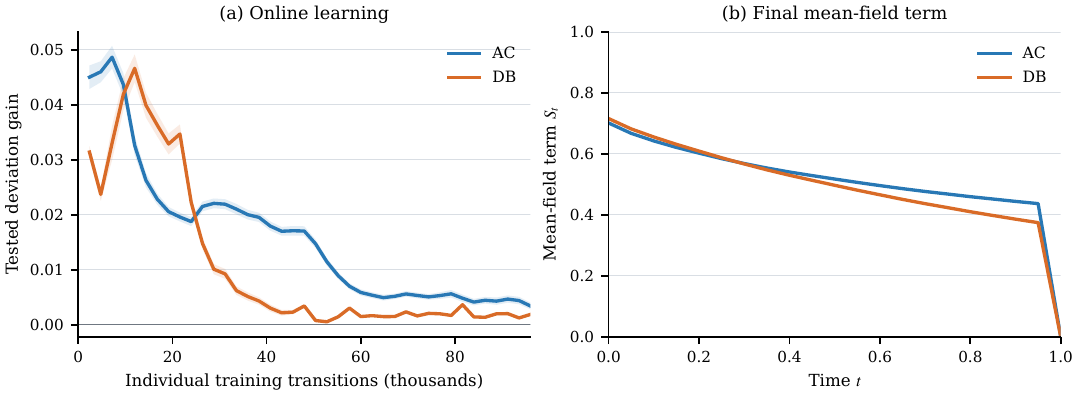}
 \caption{ Online population updates at equal training-transition counts.
Left: deviation gains under the 20-step search, with conditional pointwise 95\% paired intervals.
Right: estimated final mean-field term $S_t$.}
 \label{fig:experiment-online}
\end{figure}

In Figure~\ref{fig:experiment-online}, DB reduces the deviation gain faster than AC. Both methods reach small final gains, with DB giving the smaller value in Table~\ref{tab:graph-final}.

\subsubsection{Final comparison and boundary contours}
\label{sec:experiment-policy-geometry}
\begin{figure}[H]
 \centering
 \includegraphics[width=0.8\linewidth]{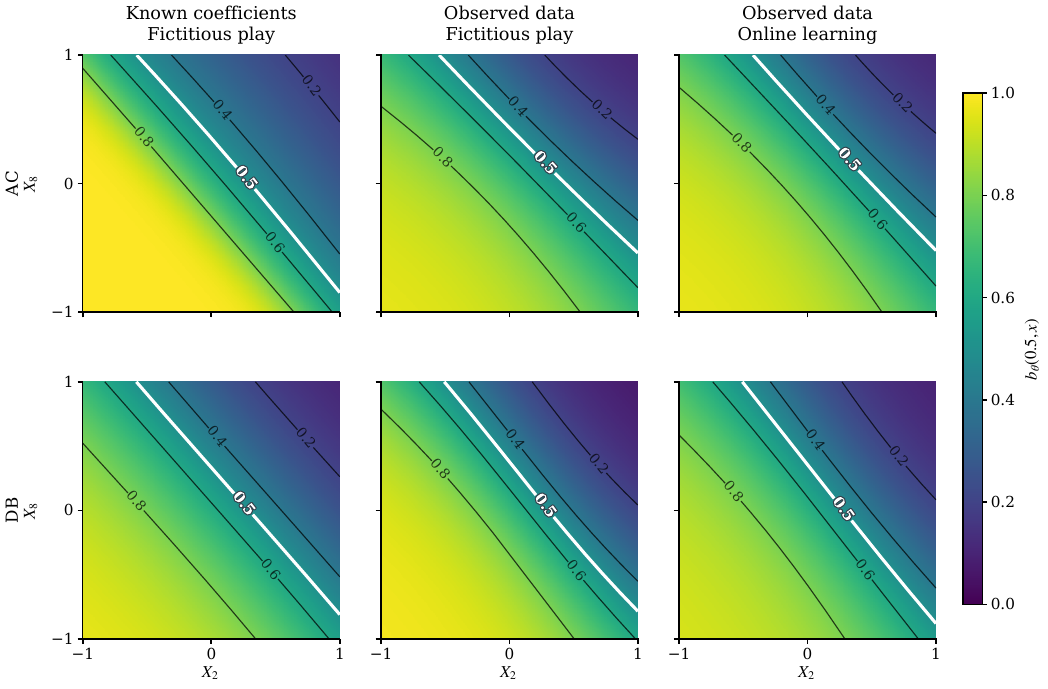}
 \caption{ Contours of $b_\theta(0.5,x)$ in $(x_2,x_8)$, with the other coordinates fixed at their estimated means $\mathbb E[X^i_{0.5}]$.
Rows compare AC and DB; FP with observed data uses the final $1{,}920\times125$ policies.
White curves mark $b_\theta=0.5$; for $y=0.5$, mass is reduced where $b_\theta<0.5$.}
 \label{fig:experiment-policy-contours}
\end{figure}

With known coefficients, both methods reach small final deviation gains, AC giving the smaller one (Table~\ref{tab:graph-final}). With unknown coefficients, DB reduces deviation gains faster (Figures~\ref{fig:experiment-fp} and~\ref{fig:experiment-online}), with comparable final gains in FP (slightly smaller for DB in the 125-iteration case) and lower final gains online. This advantage may partly reflect bias from AC's estimated value function, an additional approximation that DB avoids. Figure~\ref{fig:experiment-policy-contours} shows similar contour patterns for both methods, with the boundary decreasing as either $x_2$ or $x_8$ increases.

\begin{table}[H]
\centering\small
\caption{Final deviation gains and conditional 95\% intervals under the common eight-start, 60-step search.
FP includes the final individual solve; known-coefficient methods use 770 boundary updates, and online methods use 96,000 individual transitions.}
\label{tab:graph-final}
\setlength{\tabcolsep}{5pt}
\begin{tabular}{lcc}
\toprule
Setting&AC: gain [95\% interval]&DB: gain [95\% interval]\\
\midrule
Known coefficients, FP&$0.00291\;[0.00271,0.00310]$&$0.00483\;[0.00465,0.00501]$\\
Observed data, FP: $2{,}400\times100$ &$0.00624\;[0.00603,0.00645]$&$0.00617\;[0.00592,0.00641]$\\
Observed data, FP: $1{,}920\times125$ &$0.00604\;[0.00583,0.00625]$&$0.00552\;[0.00531,0.00574]$\\
Observed data, online: $96{,}000$ &$0.00750\;[0.00724,0.00777]$&$0.00597\;[0.00576,0.00619]$\\
\bottomrule
\end{tabular}
\end{table}

\flushbottom
\vspace{3mm}
\noindent \textbf{Acknowledgments.} 
Renyuan Xu acknowledges the support from NSF CAREER award DMS-2524465 and NSF grant DMS-2602037.
Jodi Dianetti acknowledges financial support from
University of Rome Tor Vergata via Project E83C25000470005.

\bibliographystyle{siam}
\bibliography{main.bib,references}

\begin{thebibliography}{10}

\bibitem{aid2020entry}
{\sc R.~A{\"\i}d, R.~Dumitrescu, and P.~Tankov}, {\em The entry and exit game
  in the electricity markets: A mean-field game approach}, arXiv preprint
  arXiv:2004.14057,  (2020).

\bibitem{BalKar}
{\sc F.~M. Baldursson and I.~Karatzas}, {\em Irreversible investment and
  industry equilibrium}, Finance Stoch., 1 (1996), pp.~69--89.

\bibitem{becker.cheridito.jentzen.2019deep}
{\sc S.~Becker, P.~Cheridito, and A.~Jentzen}, {\em Deep optimal stopping},
  Journal of Machine Learning Research, 20 (2019), pp.~1--25.

\bibitem{Bertucci}
{\sc C.~Bertucci}, {\em Optimal stopping in mean field games, an obstacle
  problem approach}, J. Math. Pures Appl., 120 (2018), pp.~165--194.

\bibitem{bo.huang.wang.2026stopping}
{\sc L.~Bo, Y.~Huang, and J.~Wang}, {\em Model-free reinforcement learning for
  continuous time optimal stopping: A stochastic maximum principle approach},
  arXiv preprint arXiv:2611.36085,  (2026).

\bibitem{borsa.ludkovski.2026stopping}
{\sc C.~Borsa and M.~Ludkovski}, {\em Continuous-time optimal stopping through
  deep reinforcement learning}, arXiv preprint arXiv:2606.17545,  (2026).

\bibitem{bouveret.dumitrescu.tankov.20}
{\sc G.~Bouveret, R.~Dumitrescu, and P.~Tankov}, {\em Mean-field games of
  optimal stopping: a relaxed solution approach}, SIAM J. Control Optim., 58
  (2020), pp.~1795--1821.

\bibitem{CardaliaguetHadikhanloo17}
{\sc P.~Cardaliaguet and S.~Hadikhanloo}, {\em Learning in mean field games:
  the fictitious play}, ESAIM Control Optim. Calc. Var., 23 (2017),
  pp.~569--591.

\bibitem{carmona.delarue.lacker.2017.timing}
{\sc R.~Carmona, F.~Delarue, and D.~Lacker}, {\em Mean field games of timing
  and models for bank runs}, Appl. Math. Optim., 76 (2017), pp.~217--260.

\bibitem{frikha.li.chee.2025bermudan}
{\sc D.~Chee, N.~Frikha, and L.~Li}, {\em An entropy regularized {BSDE}
  approach to {Bermudan} options and games}, arXiv preprint arXiv:2509.18747,
  (2025).

\bibitem{claisse2023mean}
{\sc J.~Claisse, Z.~Ren, and X.~Tan}, {\em Mean field games with branching},
  The Annals of Applied Probability, 33 (2023), pp.~1034--1075.

\bibitem{cosso.dandolfi.dumitrescu.2026stopping}
{\sc A.~Cosso, L.~D'Andolfi, and R.~Dumitrescu}, {\em A new probabilistic
  approach for mean field games of optimal stopping}, arXiv preprint
  arXiv:2607.21062,  (2026).

\bibitem{dai.sun.xu.zhou.2026stopping}
{\sc M.~Dai, Y.~Sun, Z.~Q. Xu, and X.~Y. Zhou}, {\em Learning to optimally stop
  diffusion processes, with financial applications}, Management Science, 72
  (2026), pp.~7399--7417.

\bibitem{dianetti2025entropy}
{\sc J.~Dianetti, R.~Dumitrescu, G.~Ferrari, and R.~Xu}, {\em Entropy
  regularization in mean-field games of optimal stopping}, arXiv preprint
  arXiv:2509.18821,  (2025).

\bibitem{dianetti.ferrari.fischer.nendel.2022unifying}
{\sc J.~Dianetti, G.~Ferrari, M.~Fischer, and M.~Nendel}, {\em A unifying
  framework for submodular mean field games}, Math. Oper. Res., 48 (2023),
  pp.~1679--1710.

\bibitem{dianetti2026latent}
{\sc J.~Dianetti, G.~Ferrari, Y.~Hu, and H.~Xing}, {\em Latent fragility and
  clustered withdrawals in dynamic banks runs}, Available at SSRN 7174039,
  (2026).

\bibitem{dianetti2024exploratory}
{\sc J.~Dianetti, G.~Ferrari, and R.~Xu}, {\em Exploratory optimal stopping: A
  singular control formulation}, arXiv preprint arXiv:2408.09335,  (2024).

\bibitem{dong2024randomized}
{\sc Y.~Dong}, {\em Randomized optimal stopping problem in continuous time and
  reinforcement learning algorithm}, SIAM Journal on Control and Optimization,
  62 (2024), pp.~1590--1614.

\bibitem{roxanaetal}
{\sc R.~Dumitrescu, J.~Gutierrez~Pineda, and P.~Tankov}, {\em Fast and slow
  mean-field games}, arXiv preprint arXiv:2608.03376,  (2026).

\bibitem{dumitrescu2021control}
{\sc R.~Dumitrescu, M.~Leutscher, and P.~Tankov}, {\em Control and optimal
  stopping mean field games: a linear programming approach}, Electronic Journal
  of Probability, 26 (2021), pp.~1--49.

\bibitem{dumitrescu.leutscher.tankov.2022linear}
\leavevmode\vrule height 2pt depth -1.6pt width 23pt, {\em Linear programming
  fictitious play algorithm for mean field games with optimal stopping and
  absorption}, ESAIM Math. Model. Numer. Anal., 57 (2023), pp.~953--990.

\bibitem{dumitrescu2024energy}
\leavevmode\vrule height 2pt depth -1.6pt width 23pt, {\em Energy transition
  under scenario uncertainty: a mean-field game of stopping with common noise},
  Mathematics and Financial Economics, 18 (2024), pp.~233--274.

\bibitem{guo.hu.xu.zhamg.2019learning}
{\sc X.~Guo, A.~Hu, R.~Xu, and J.~Zhang}, {\em Learning mean-field games},
  Advances in Neural Information Processing Systems, 32 (2019).

\bibitem{guo.talbi.yan.2026stopping}
{\sc X.~Guo, M.~Talbi, and Q.~Yan}, {\em Finite-player optimal stopping games:
  Randomization, {$\alpha$}-potentiality, and learning}, arXiv preprint
  arXiv:2608.18355,  (2026).

\bibitem{han2023choquet}
{\sc X.~Han, R.~Wang, and X.~Y. Zhou}, {\em Choquet regularization for
  continuous-time reinforcement learning}, SIAM Journal on Control and
  Optimization, 61 (2023).

\bibitem{HuangMalhameCaines06}
{\sc M.~Huang, R.~P. Malham{\'e}, and P.~E. Caines}, {\em Large population
  stochastic dynamic games: closed-loop {M}c{K}ean-{V}lasov systems and the
  {N}ash certainty equivalence principle}, Commun. Inf. Syst., 6 (2006),
  pp.~221--252.

\bibitem{jia.zhou.2022policy-evaluation}
{\sc Y.~Jia and X.~Y. Zhou}, {\em Policy evaluation and temporal-difference
  learning in continuous time and space: A martingale approach}, Journal of
  Machine Learning Research, 23 (2022), pp.~1--55.

\bibitem{karatzas.shreve.98.finance}
{\sc I.~Karatzas, S.~E. Shreve, I.~Karatzas, and S.~E. Shreve}, {\em Methods of
  mathematical finance}, vol.~39, Springer, 1998.

\bibitem{lauriere.Perrin.Geist.Pietquin.2022learning}
{\sc M.~Lauri{\`e}re, S.~Perrin, M.~Geist, and O.~Pietquin}, {\em Learning mean
  field games: A survey}, arXiv preprint arXiv:2205.12944,  (2022).

\bibitem{li.szepesvari.schuurmans.2009exercise}
{\sc Y.~Li, C.~Szepesv{\'a}ri, and D.~Schuurmans}, {\em Learning exercise
  policies for {American} options}, in Proceedings of the Twelfth International
  Conference on Artificial Intelligence and Statistics, vol.~5 of Proceedings
  of Machine Learning Research, PMLR, 2009, pp.~352--359.

\bibitem{luo.shen.tong.zhou.2026fictitious}
{\sc Y.~Luo, C.~Shen, J.~Tong, and Z.~Zhou}, {\em Fictitious play for mean
  field games with optimal stopping: Convergence and computation}, arXiv
  preprint arXiv:2310.05741,  (2026).
\newblock Revised September 2026.

\bibitem{magnino.zhu.lauriere.2025stopping}
{\sc L.~Magnino, Y.~Zhu, and M.~Lauri{\`e}re}, {\em Learning to stop: Deep
  learning for mean field optimal stopping}, in Proceedings of the 42nd
  International Conference on Machine Learning, vol.~267 of Proceedings of
  Machine Learning Research, PMLR, 2025, pp.~42453--42486.

\bibitem{nualart2006malliavin}
{\sc D.~Nualart}, {\em The {Malliavin} Calculus and Related Topics}, Springer,
  Berlin, Heidelberg, 2~ed., 2006.

\bibitem{nutz2018stopping}
{\sc M.~Nutz}, {\em A mean field game of optimal stopping}, SIAM Journal on
  Control and Optimization, 56 (2018), pp.~1206--1221.

\bibitem{perrin2020fictitious}
{\sc S.~Perrin, J.~P{\'e}rolat, M.~Lauri{\`e}re, M.~Geist, R.~Elie, and
  O.~Pietquin}, {\em Fictitious play for mean field games: {C}ontinuous time
  analysis and applications}, Advances in Neural Information Processing
  Systems, 33 (2020), pp.~13199--13213.

\bibitem{peskir.shiryav.2006optimal}
{\sc G.~Peskir and A.~Shiryaev}, {\em Optimal stopping and free-boundary
  problems}, Springer, 2006.

\bibitem{possamai.talbi.2025stopping}
{\sc D.~Possama{\"i} and M.~Talbi}, {\em Mean-field games of optimal stopping:
  Master equation and weak equilibria}, Applied Mathematics \& Optimization, 92
  (2025), p.~64.

\bibitem{rao.chen.vemuri.wang.2004cumulative}
{\sc M.~Rao, Y.~Chen, B.~C. Vemuri, and F.~Wang}, {\em Cumulative residual
  entropy: {A} new measure of information}, IEEE Trans. Inform. Theory, 50
  (2004), pp.~1220--1228.

\bibitem{sirignano.spiliopoulos.2018dgm}
{\sc J.~Sirignano and K.~Spiliopoulos}, {\em {DGM}: A deep learning algorithm
  for solving partial differential equations}, Journal of Computational
  Physics, 375 (2018), pp.~1339--1364.

\bibitem{tsitsiklis.vanroy.1999stopping}
{\sc J.~N. Tsitsiklis and B.~Van~Roy}, {\em Optimal stopping of {Markov}
  processes: {Hilbert} space theory, approximation algorithms, and an
  application to pricing high-dimensional financial derivatives}, IEEE
  Transactions on Automatic Control, 44 (1999), pp.~1840--1851.

\bibitem{yu.zhang.zhang.zhou.2026stopping}
{\sc X.~Yu, J.~Zhang, K.~Zhang, and Z.~Zhou}, {\em Major-minor mean field game
  of stopping: An entropy regularization approach}, SIAM Journal on Control and
  Optimization, 64 (2026), pp.~3185--3214.

\end{thebibliography}

\appendix
\section{Numerical implementation}
\label{sec:discretization}
The environment is fixed during each individual solve.

\subsection{Discrete payoffs and updates}
Here we give the discrete-time version that we used in the practical implementation, and describe the AC and DB updates.

On $t_k=k\Delta t$, $k=0,\ldots,K$, with $\Delta t=T/K$, write $X_k=X_{t_k}$, $F_k=f(t_k,X_k,m_{t_k})$ and $g_k=g(t_k,X_k,\mu)$.
\begin{equation}\label{eq:grid-boundary-control}
 Y_0=1,\qquad Y_{k+1}=\min\{Y_k,b_\theta(t_k,X_k)\},\quad k<K,
 \qquad \xi_{t_k}=1-Y_{k+1},\qquad \xi_T=1.
\end{equation}
With $Y_K$ denoting the mass just before $T$, the discrete reward and payoff are
\begin{equation}\label{eq:observed-reward}
\begin{aligned}
 r_k^\Delta&=\Delta t\{F_kY_{k+1}+\lambda\mathcal E(1-Y_{k+1})\}
                  +g_k(Y_k-Y_{k+1}),\\
 J_\Delta^{\lambda,\rho}(\xi,m,\mu)
 &=\mathbb E\!\left[\sum_{k=0}^{K-1}e^{-\rho t_k}r_k^\Delta
                         +e^{-\rho T}g_KY_K\right].
\end{aligned}
\end{equation}
Here \(Y_k\) and \(Y_{k+1}\) denote the remaining mass before and after the decision at time \(t_k\). The amount \(Y_k-Y_{k+1}\) is stopped at time \(t_k\) and state \(X_k\). The distribution \(m_{t_k}\) records the players who remain after this decision.

\medskip

\paragraph{\bf AC}
With known coefficients, we fit the critic loss \eqref{eq:model-based-continuous-loss}, then hold the critic fixed in the actor update.

With unknown coefficients and observed data, fit the critic to discrete returns computed from recorded paths at independently sampled initial masses $y\sim U[0.01,0.99]$.
 We estimate the actor loss \eqref{eq:continuous-boundary-objective} from simulated transitions and observed rewards.  With $\eta$ fixed, update $\theta$ by minimizing the actor loss \eqref{eq:continuous-boundary-objective}, with $y=1$ and $u=\min\{t+\Delta t,T\}$ in the $q$-function \eqref{eq:rl-action-value-continuous}.

\medskip

\paragraph{\bf DB}
For conditional paths from $(t,x)$, use the same notation on $[t,T]$.
With observed rewards, define the discrete increment
\begin{equation}\label{eq:exact-discrete-marginal-reward}
 \widehat h_j^\Delta(y)
 =\Delta t\{F_j-\lambda[1+\log y]\}
       +e^{-\rho\Delta t}g_{j+1}-g_j,\qquad 0<y<1.
\end{equation}
Use the smooth indicator
\begin{equation}\label{eq:experiment-smoothing}
 c_\theta(t,x,y)=\big(1+\exp\{7.5[y-b_\theta(t,x)]\}\big)^{-1}.
\end{equation}
The factor $7.5$ controls the steepness of the sigmoid and is fixed in the experiments; in the notation of Appendix~\ref{sec:observed-gradient-construction}, this corresponds to $\chi(u)=(1+e^{-u})^{-1}$ and $\varepsilon=1/7.5$ in \eqref{eq:graph-continuation-smoothing}. Smoothing makes the sample residual differentiable in $\theta$, allowing its gradient to be computed from recorded paths. The resulting discrete residual is
\begin{equation}\label{eq:observed-boundary-residual}
 Z_\theta^\Delta(t,x,y)
 =\sum_{j=0}^{K-1}e^{-\rho(t_j-t)}c_\theta(t_j,X_j,y)\widehat h_j^\Delta(y),
 \qquad r_\theta^\Delta=\mathbb E_{t,x}[Z_\theta^\Delta].
\end{equation}
With known coefficients, replace $c_\theta$ by $\mathds1_{\{y\le b_\theta\}}$ and $\widehat h_j^\Delta$ by $\Delta tH(t_j,X_j,y)$ in \eqref{eq:observed-boundary-residual}.
In both cases, substitute $r_\theta^\Delta$ for $r_\theta$ in the loss \eqref{eq:policy-root-objective}.

\subsection{Numerical details}
\label{sec:numerical-details}
In this section, we provide some additional details on the numerical implementations.
\paragraph{\bf Networks}
Boundary networks have two hidden layers of 64 units with tanh activations and a sigmoid output.
For known coefficients, the critic has two hidden layers of 96 tanh units and output $(T-t)\operatorname{softplus}(\cdot)$, where $\operatorname{softplus}(u)=\log(1+e^u)$.
With unknown coefficients and observed data, the critic has two hidden layers of 64 tanh units and its output is multiplied by $y$.

\medskip
\paragraph{\bf Symmetric example}
The PDE expectations are evaluated by seven-point Gauss--Hermite quadrature.
Mean-field estimates use 4,096 paths for the PDE reference and 1,024 paths for each learned policy.
The AC critic is fitted on 2,048 sampled points for at most 250 optimization iterations.
DB samples $t\sim U[0,0.999]$ and $x\sim N(0,0.55^2I_{10})$ independently.
Each DB parameter update uses 64 sampled $(t,x)$ pairs and eight conditional Euler paths per pair, with six time steps per path.

\medskip
\paragraph{\bf Known coefficients in eight dimensions}
AC fits the critic on 2,048 interior and 1,024 terminal points.
Mean-field estimates use 1,024 paths.

\medskip
\paragraph{\bf FP with observed data}
Each AC actor update uses six 20-step paths and 120 additional transitions.
Before each actor update, the critic is fitted by making sixteen passes through the recorded paths.
For DB, simulate 24 ten-step paths from each of two sampled $(t,x)$ pairs.
The paths from each pair are split into two equal groups for estimating the residual and its derivative, and the observations are reused for nine parameter updates.
DB rescales the gradient by a positive scalar and bounds the norm of the parameter increment.

\medskip
\paragraph{\bf Online learning}
AC performs 400 actor updates using 240 new transitions per update.
DB collects 480 new transitions and performs eight parameter updates using these observations, repeating this procedure 200 times.
After each collection of new observations, the mean-field is recomputed under the current policy using the same 8,192 simulated state paths.

\medskip
\paragraph{\bf Evaluation}
For the symmetric example, each learned policy is compared with a PDE solution computed at its own mean-field.
For the eight-dimensional example, independent samples are used to estimate the mean-field, select the alternative policy, and estimate the deviation gain.
The table reports numbers of simulated paths; the last column gives the number of independent groups of paths multiplied by the paths per group.
\begin{center}\small
\begin{tabular}{lrrc}
\toprule
Assessment & mean-field & Policy selection & Gain estimation\\
\midrule
Training curves & $8{,}192$ & $4{,}096$ & $8\times1{,}024$\\
Final policies & $8{,}192$ & $8{,}192$ & $16\times2{,}048$\\
\bottomrule
\end{tabular}
\end{center}
Each search step uses 512 new paths.
Within each group, both policies are evaluated on the same paths.
The $95\%$ confidence intervals are computed from the group means using Student's $t$ distribution.

\section{Auxiliary results}
\label{section auxiliary results}
\begin{proof}[Proof of Lemma \ref{lemma best response Lipschitz}]
Let $(m,\mu)=\Gamma(\xi)$, $(m',\mu')=\Gamma(\xi')$,
$\hat\xi=R^\lambda(m,\mu)$ and $\hat\xi'=R^\lambda(m',\mu')$.
Proposition~\ref{prop:payoff-response-error} gives
\begin{equation}\label{eq strict concavity of J}
 \frac{\lambda\kappa}{2}\|\hat\xi-\hat\xi'\|_2^2
 \le J^\lambda(\hat\xi,m,\mu)-J^\lambda(\hat\xi',m,\mu).
\end{equation}
Apply the same bound with the two environments and best responses exchanged, and add the inequalities.
The entropy terms cancel, giving
$$
\begin{aligned}
\lambda \kappa \| \hat\xi - \hat\xi ' \|_2^2 
\leq  \mathbb{E}\bigg[&\int_{0}^{T} e^{-\rho t}(f (t,X_{t}, m'_{t} ) - f (t,X_{t}, m_{t} ) ) (\hat\xi_{t}  - \hat\xi' _{t})  d t \\
& + \int_{[0,T]} e^{-\rho t}(g(t,X_t,\mu') - g(t,X_t, \mu) ) d (\hat \xi' - \hat \xi)_t\bigg].  
\end{aligned}
$$
In order to continue, we use the regularity of $g$ and integration by parts to obtain
\begin{equation}
\label{eq final lipschitz terms}
\begin{aligned}
\lambda \kappa \| \hat\xi - \hat\xi ' \|_2^2 
\leq  \mathbb{E}\bigg[&\int_{0}^{T} e^{-\rho t} \big( f (t,X_{t}, m'_{t} ) - f (t,X_{t}, m_{t} ) \big)  (\hat\xi _{t}  - \hat\xi' _{t})  d t \\
& + \int_{0}^{T} e^{-\rho t} \big(  \mathcal G g(t,X_t,\mu') - \mathcal G g(t,X_t, \mu) \big)  (\hat\xi_{t}  - \hat\xi' _{t})  d t   \bigg],   
\end{aligned}
\end{equation}
and we study each piece on the right hand side separately. 

For the term involving $f$, we use first H\"older inequality and then the Lipschitz continuity of $f$, to obtain
\begin{equation*}
\begin{aligned}
\mathbb{E}\bigg[&\int_{0}^{T} e^{-\rho t} \big( f (t,X_{t}, m'_{t} ) - f (t,X_{t}, m_{t} ) \big)  (\hat\xi_{t}  - \hat\xi' _{t})  d t \bigg]  \\
&\leq \| \hat\xi - \hat\xi ' \|_2 \bigg( \mathbb{E}\bigg[\int_{0}^{T} e^{-\rho t} \big| f (t,X_{t}, m'_{t} ) - f (t,X_{t}, m_{t} ) \big|^2   d t \bigg] \bigg)^{\frac12}  \\
&\leq \| \hat\xi - \hat\xi ' \|_2 \lip(f) \bigg( \int_{0}^{T} e^{-\rho t} | d_1' (m'_{t} , m_{t} ) |^2 d t \bigg)^{\frac12}.
\end{aligned}
\end{equation*}
By the Kantorovich--Rubinstein duality on the extended space $\bar E=\R^d\cup\{\partial\}$ of Section~\ref{sec:notation} (with reference point $0$, so that $d(x,\partial)=1+|x|$), normalizing the test functions by $\gamma(\partial)=0$ (which is possible since $\bar m_t,\bar m'_t$ are probability measures), we have
$$
\begin{aligned}
d_1' (m'_{t} , m_{t} ) &= \sup_{\lip (\gamma) \leq 1, \ \gamma(\partial)=0 } \int_{\bar E} \gamma (y)\, d (\bar m_t - \bar m'_t)(y) = \sup_{\lip (\gamma) \leq 1, \ \gamma(\partial)=0 } \int_{\R^d} \gamma (y)\, d (m_t - m'_t)(y)\\
&= \sup_{\lip (\gamma) \leq 1 , \ \gamma(\partial)=0} \E [ \gamma (X_t) (\xi'_t -\xi_t)]\\
&\leq \E\big[(1+|X_t|)\,|\xi'_t-\xi_t|\big] \leq  \big( \E [ (1+|X_t|)^2 ] \big)^{\frac12}  \big( \E [ |\xi'_t -\xi_t|^2 ]\big)^{\frac12},
\end{aligned}
$$
where we used that $|\gamma(x)|=|\gamma(x)-\gamma(\partial)|\le d(x,\partial)=1+|x|$ for $x\in\R^d$.
The latter can be  plugged into the previous inequality, thus  giving
\begin{equation}
\label{eq final lipschitz terms 1}
\begin{aligned}
\mathbb{E}\bigg[ & \int_{0}^{T} e^{-\rho t} \big( f (t,X_{t}, m'_{t} ) - f (t,X_{t}, m_{t} ) \big)  (\hat\xi_{t}  - \hat\xi' _{t})  d t \bigg] \\
& \leq \| \hat\xi - \hat\xi ' \|_2 \lip(f) \bigg( \int_{0}^{T}  e^{-\rho t}  \E [ (1+|X_t|)^2 ]  \E [ |\xi'_t -\xi_t|^2 ]  d t  \bigg)^{\frac12} \\
& \leq \| \hat\xi - \hat\xi ' \|_2 \lip(f) \bigg( \int_{0}^{T}  e^{-\rho t}  \E \Big[ \sup_{s \in [0,T]} (1+|X_s|)^2 \Big]  \E [ |\xi'_t -\xi_t|^2 ]  d t  \bigg)^{\frac12} \\
&= \| \hat\xi - \hat\xi ' \|_2 \lip(f)  \Big( \E \Big[ \sup_{t \in [0,T]} (1+|X_t|)^2 \Big] \Big)^{\frac12} \| \xi' -\xi\|_2 .
\end{aligned}
\end{equation}

For the term with $\mathcal G g$, we use H\"older inequality and the Lipschitz continuity of $\mathcal G g$, and the dependence via $\langle \psi, \cdot \rangle$ on $\mu$, in order to estimate
\begin{equation*}
\begin{aligned}
\mathbb{E}\bigg[ & \int_{0}^{T} e^{-\rho t} \big(  \mathcal G g(t,X_t,\mu') - \mathcal G g(t,X_t, \mu) \big)  (\hat\xi_{t}  - \hat\xi' _{t})  d t  \bigg]  \\ 
&\leq \| \hat\xi - \hat\xi ' \|_2 \bigg( \mathbb{E}\bigg[  \int_{0}^{T} e^{-\rho t} \big|  \mathcal G g(t,X_t,\mu) - \mathcal G g(t,X_t, \mu') \big|^2   d t  \bigg] \bigg)^{\frac12}\\
&\leq \| \hat\xi - \hat\xi ' \|_2 \sqrt T \lip (\mathcal G g)   \big| \langle \psi ,\mu  -  \mu' \rangle \big| \\
& = \| \hat\xi - \hat\xi ' \|_2 \sqrt T \lip (\mathcal G g)  \bigg| \mathbb{E}\bigg[ \int_{[0,T]}    \psi (t,X_t) d (\xi - \xi')_t \bigg] \bigg|. 
\end{aligned}
\end{equation*}
Then, thanks to the regularity of $\psi$, we can use integration by parts and the boundedness of $(\partial_t+\mathcal L_t)\psi$, to conclude
\begin{equation}\label{eq final lipschitz terms 2}
\begin{aligned}
\mathbb{E}\bigg[&  \int_{0}^{T} e^{-\rho t} \big(  \mathcal G g(t,X_t,\mu') - \mathcal G g(t,X_t, \mu) \big)  (\hat\xi_{t}  - \hat\xi' _{t})  d t  \bigg]\\
& \leq\| \hat\xi - \hat\xi ' \|_2 \sqrt T \lip (\mathcal G g)  \bigg|\mathbb{E}\bigg[ \int_0^T (\partial_t+\mathcal L_t)\psi (t,X_t) (\xi_t - \xi'_t) dt \bigg] \bigg| \\
& \leq\| \hat\xi - \hat\xi ' \|_2 \sqrt T \lip (\mathcal G g)  \bigg( \mathbb{E}\bigg[ \int_0^T e^{\rho t} |(\partial_t+\mathcal L_t)\psi (t,X_t) |^2 dt \bigg] \bigg)^{\frac12} \| \xi - \xi' \|_2 \\
& \leq \| \hat\xi - \hat\xi ' \|_2  Te^{\rho T/2} \lip (\mathcal G g)  \| (\partial_t+\mathcal L_t)\psi \|_\infty \| \xi - \xi' \|_2. 
\end{aligned}
\end{equation}

Substituting \eqref{eq final lipschitz terms 1}, and \eqref{eq final lipschitz terms 2}  back into  \eqref{eq final lipschitz terms}, we conclude that
$$
\lambda \kappa \| \hat\xi - \hat\xi ' \|_2^2 
\leq 
\| \hat\xi - \hat\xi ' \|_2 
\bigg(   
\lip(f)  \Big( \E \Big[ \sup_{t \in [0,T]} (1+|X_t|)^2 \Big] \Big)^{\frac12} 
+Te^{\rho T/2} \lip (\mathcal G g)  \| (\partial_t+\mathcal L_t)\psi \|_\infty 
\bigg) 
\| \xi' -\xi\|_2, 
$$
If $\|\hat\xi-\hat\xi'\|_2>0$, divide by $\lambda\kappa\|\hat\xi-\hat\xi'\|_2$ to obtain the claimed bound. The case $\|\hat\xi-\hat\xi'\|_2=0$ is immediate. 
\end{proof}

\begin{lemma}\label{est}
For all $\xi,\xi', \zeta, \zeta' \in \mathcal{A}$, we have
\begin{align}
\left|J^\lambda(\xi',\zeta')-J^\lambda(\xi,\zeta')-J^\lambda(\xi',\zeta)+J^\lambda(\xi,\zeta) \right| \leq L \|\xi-\xi'\|_2\|\zeta-\zeta'\|_2,
\end{align}
with the constant $L$ given by $\eqref{constL}$.
\begin{proof}
Denote 
$$S: =\left|J^\lambda(\xi',\zeta')-J^\lambda(\xi,\zeta')-J^\lambda(\xi',\zeta)+J^\lambda(\xi,\zeta) \right|.$$
We have
\begin{align}\label{est1}
S&=\Big|-\mathbb{E}\int_0^T e^{-\rho t}\big(f(t,X_t,m_t^{\zeta'})-f(t,X_t,m_t^{\zeta})\big)(\xi'_t-\xi_t)\,dt \nonumber \\
&\qquad+\mathbb{E}\int_{[0,T]}e^{-\rho t}\big(g(t,X_t,\mu^{\zeta'})-g(t,X_t,\mu^{\zeta})\big)\,d(\xi'-\xi)_t\Big| \nonumber \\
&=\left|-\mathbb{E} \left[ \int_0^T e^{-\rho t}(\mathcal{B}^{\zeta'}_t-\mathcal{B}^{\zeta}_t)(\xi'_t-\xi_t)dt \right] \right| \leq \|\mathcal{B}^{\zeta'}-\mathcal{B}^{\zeta}\|_2 \|\xi'-\xi\|_2,
\end{align}
with $\mathcal{B}^\zeta_t:=f(t,X_t,m^{\zeta}_t)+\mathcal Gg(t,X_t,\mu^{\zeta})$.
By using the estimates from Lemma \ref{lemma best response Lipschitz}, we derive that
\begin{align}\label{est2}
\|\mathcal{B}^{\zeta'}-\mathcal{B}^{\zeta}\|_2 \leq L \|\zeta'-\zeta\|_2.
\end{align}
From $\eqref{est1}$ and $\eqref{est2}$, the result follows.
\end{proof}
\end{lemma}

\section{Proofs and technical conditions for Section~\ref{sec:individual-update}}
\label{sec:individual-proofs}

This appendix contains the proof of Proposition~\ref{prop:malliavin-gradient}, the construction of the gradient estimator for DB with observed rewards, and the technical conditions for the gradient formulas of Section~\ref{sec:individual-update}.

\begin{proof}[Proof of Proposition~\ref{prop:malliavin-gradient}]
The parameter chain rule gives
$$\partial_\theta\E[F_\theta\psi(Z_\theta)]
=\E[\partial_\theta F_\theta\psi(Z_\theta)
 +F_\theta\nabla\psi(Z_\theta)\cdot\partial_\theta Z_\theta].$$
By \eqref{eq:malliavin-weight-condition}, the second term is
$$\E\langle D\psi(Z_\theta),F_\theta u_\theta\rangle_{\mathsf H}
=\E[\psi(Z_\theta)\delta(F_\theta u_\theta)].$$
For the indicator, \eqref{eq:malliavin-indicator-limit} gives locally uniform
convergence of the smooth expectations and their derivatives. The latter
are continuous by the stated continuity assumptions. The limit is therefore
$C^1$ and satisfies \eqref{eq:malliavin-gradient}.
\end{proof}

\subsection{Gradient estimation from observed rewards}
\label{sec:observed-gradient-construction}
For the gradient calculation in Algorithm~\ref{alg:policy-based-individual}, we replace the indicator in \eqref{eq:exact-observed-residual} by a smooth function.
The construction below uses a fixed positive smoothing parameter.

Let $(t,x)$ have law $\nu$, independently of $\theta$, and conditionally let $X^{t,x}$ have its state-process law.
Write $f_s=f(s,X_s^{t,x},m_s)$ and
{
\[
 G_s=e^{-\rho(s-t)}g(s,X_s^{t,x},\mu),\qquad
 \dd G_s=a_s\,\dd s+v_s\cdot\dd W_s.
\]
}
Assume $G$ has the displayed continuous semimartingale decomposition with predictable characteristics $a,v$.
Let $b_\theta(t,x)\in(0,1)$ be jointly continuous and continuously differentiable in $\theta\in\Theta$, with a jointly continuous parameter derivative.
Let $\chi\in C^1(\mathbb R;[0,1])$ be nondecreasing, with bounded derivative and limits $\chi(-\infty)=0$, $\chi(+\infty)=1$.
For $\varepsilon>0$, set
{
\begin{equation}\label{eq:graph-continuation-smoothing}
 c_\theta^\varepsilon(s,z,y)
 =\chi\!\left(\frac{b_\theta(s,z)-y}{\varepsilon}\right),
 \qquad F(s,z,y)=f(s,z,m_s) -\lambda[1+\log y].
\end{equation}
}
For fixed $y\in(0,1)$, define
{
\begin{equation}\label{eq:continuous-observed-boundary-residual}
\begin{aligned}
 \mathsf Z_\theta^\varepsilon(t,x,y)
 ={}&\int_t^T e^{-\rho(s-t)}c_\theta^\varepsilon(s,X_s^{t,x},y)
                 F(s,X_s^{t,x},y)\,\dd s\\
 &+\int_t^T c_\theta^\varepsilon(s,X_s^{t,x},y)\,\dd G_s,
 \qquad r_\theta^\varepsilon(t,x,y)
 =\mathbb E_{t,x}[\mathsf Z_\theta^\varepsilon(t,x,y)].
\end{aligned}
\end{equation}
}
Under the standing $C^{1,2}$ assumption on $g$, It\^o's formula and integrability give
{
\begin{equation}\label{eq:continuous-observed-residual-identity}
 r_\theta^\varepsilon(t,x,y)
 =\mathbb E_{t,x}\int_t^T e^{-\rho(s-t)}
 c_\theta^\varepsilon(s,X_s^{t,x},y)H(s,X_s^{t,x},y)\,\dd s.
\end{equation}
}

Put $y_\theta=b_\theta(t,x)$ and define
{
\[
 C_{\theta,s}^\varepsilon
 =\chi\!\left(\frac{b_\theta(s,X_s^{t,x})-y_\theta}{\varepsilon}\right),
 \qquad
 A_{\theta,s}^\varepsilon
 =\frac{\chi'((b_\theta(s,X_s^{t,x})-y_\theta)/\varepsilon)}{\varepsilon}
       [\nabla_\theta b_\theta(s,X_s^{t,x})-\nabla_\theta b_\theta(t,x)].
\]
}
Write $\mathbb Q(\dd t,\dd x,\dd\omega)=\nu(\dd t,\dd x)\mathbb P_{t,x}(\dd\omega)$.
For every compact convex $K\subset\Theta$, assume
{
\begin{equation}\label{ass:graph-observed-envelope}
\begin{aligned}
 M_K:={}&1+\sup_{t\leq s<T}(|f_s|+|a_s|+\|v_s\|)
   +\sup_{\theta\in K}|\log y_\theta|\\
 &+\sup_{\theta\in K}
       \frac{\|\nabla_\theta b_\theta(t,x)\|}{y_\theta}
   +\sup_{\theta\in K,\,t\leq s<T}
       \|\nabla_\theta b_\theta(s,X_s^{t,x})\|,
 \qquad \mathbb E_{\mathbb Q}[M_K^4]<\infty.
\end{aligned}
\end{equation}
}

\begin{proposition}\label{prop:graph-observed-gradient}
For each fixed $\varepsilon>0$, the map
$\theta\mapsto\mathsf Z_\theta^\varepsilon(t,x,y_\theta)$ is $C^1$ into $L^2(\mathbb Q)$, with derivative
{
\begin{equation}\label{eq:rl-observed-face-gradient}
\begin{aligned}
 \mathsf D_\theta^\varepsilon(t,x)
 :={}&\int_t^T e^{-\rho(s-t)}
 \left[A_{\theta,s}^\varepsilon F(s,X_s^{t,x},y_\theta)
       -\frac{\lambda C_{\theta,s}^\varepsilon}{y_\theta}
                   \nabla_\theta b_\theta(t,x)\right]\,\dd s+\int_t^T A_{\theta,s}^\varepsilon\,\dd G_s.
\end{aligned}
\end{equation}
}
Consequently, $\theta\mapsto r_\theta^\varepsilon(t,x,b_\theta(t,x))$ is $C^1$ into $L^2(\nu)$, and
{
\begin{equation}\label{eq:rl-full-face-gradient}
 \nabla_\theta[r_\theta^\varepsilon(t,x,b_\theta(t,x))]
 =\mathbb E_{\mathbb Q}[\mathsf D_\theta^\varepsilon\mid t,x].
\end{equation}
}
\end{proposition}

For fixed $\theta$, suppose $\mathbb E_{\mathbb Q}\int_t^T
   \mathds1_{\{b_\theta(s,X_s^{t,x})=y_\theta\}}\,\dd s=0.$ Then \eqref{eq:continuous-observed-residual-identity} and dominated convergence imply
{
\[
 r_\theta^\varepsilon(t,x,b_\theta(t,x))\longrightarrow
 r_\theta(t,x,b_\theta(t,x))
 \quad\text{in }L^2(\nu),\qquad\varepsilon\downarrow0.
\]
}

With observed rewards, replace $r_\theta$ by $r_\theta^\varepsilon$ in \eqref{eq:policy-root-objective}. Assume, for every $\theta$, that $\nu\{r_\theta^\varepsilon(t,x,b_\theta(t,x))=1-b_\theta(t,x)\ne0\}=0$. Suppressing the same arguments as in \eqref{eq:policy-root-gradient}, the resulting loss and gradient are
\begin{equation}\label{eq:policy-observed-root-objective}
\begin{aligned}
 \mathscr L_2^\varepsilon(\theta)
 &=\frac12\int\min\{r_\theta^\varepsilon,1-b_\theta\}^{2}\,\nu(\dd t,\dd x),\\
 \nabla_\theta\mathscr L_2^\varepsilon(\theta)
 &=\mathbb E_{\mathbb Q}\!\left[\min\{r_\theta^\varepsilon,1-b_\theta\}
   \left(\mathds1_{\{r_\theta^\varepsilon<1-b_\theta\}}\mathsf D_\theta^\varepsilon
        -\mathds1_{\{r_\theta^\varepsilon>1-b_\theta\}}\nabla_\theta b_\theta\right)\right].
\end{aligned}
\end{equation}
For each sampled $(t,x)$, two independent groups of simulated paths estimate $r_\theta^\varepsilon(t,x,b_\theta(t,x))$ and its parameter derivative.
Substituting these estimates into \eqref{eq:policy-observed-root-objective} generally gives a biased gradient estimate because the minimum is nonlinear.
For fixed $\theta$ and $\varepsilon>0$, the assumptions above imply that the bias caused by this substitution tends to zero as the number of paths in each group tends to infinity.

\begin{proof}[Proof of Proposition~\ref{prop:graph-observed-gradient}]
At fixed $(t,x)$ and state path, the chain rule gives \[
 \nabla_\theta C_{\theta,s}^\varepsilon=A_{\theta,s}^\varepsilon,
 \qquad
 \nabla_\theta F(s,X_s^{t,x},y_\theta)
 =-\frac{\lambda}{{y_\theta}}\nabla_\theta b_\theta(t,x).
\]
On $K$, the drift integrands and their parameter derivatives are bounded by $C_{\varepsilon,K}M_K^2$; the same bound holds for the martingale integrands and their derivatives after multiplication by $v_s$. The mean value theorem, dominated convergence and It\^o's isometry therefore establish differentiability in $L^2(\mathbb Q)$ and \eqref{eq:rl-observed-face-gradient}. They also establish continuity of the displayed derivative in $L^2(\mathbb Q)$. Conditional expectation is a bounded linear map from $L^2(\mathbb Q)$ to $L^2(\nu)$, so it preserves these derivatives, yielding \eqref{eq:rl-full-face-gradient}.

\end{proof}

\subsection{Conditions for the gradient formulas}
\label{sec:technical-conditions}

This subsection collects the conditions used to justify the gradient formulas in Section~\ref{sec:individual-update}.
Conditions~\ref{cond:AC-known}--\ref{cond:AC-critic} concern AC, and condition~\ref{cond:DB-malliavin} concerns DB with known coefficients.
The conditions for DB with observed rewards are stated in Appendix~\ref{sec:observed-gradient-construction}.
\begin{enumerate}[label=(T\arabic*)]
\item\label{cond:AC-known} \emph{(Critic with known coefficients, loss \eqref{eq:model-based-continuous-loss}.)}
$\mathcal W_\eta$ is continuously differentiable in $(t,y,\eta)$ and twice continuously differentiable in $x$ for $t<T$.
These derivatives and the mixed derivatives $\nabla_\eta\partial_t\mathcal W_\eta$, $\nabla_\eta\nabla_x\mathcal W_\eta$, and $\nabla_\eta D_x^2\mathcal W_\eta$ are jointly continuous in $(t,x,y,\eta)$.
Both $\mathcal W_\eta$ and $\nabla_\eta\mathcal W_\eta$ extend continuously to $t=T$, and $\mathcal W_\eta(t,x,\cdot)\in L^1(0,1)$ for $t<T$. For every compact $K\subset\Xi$,
\begin{eqnarray*}
&&\mathbb E_{\nu_0}\!\Big[\sup_{\eta\in K}\{
 |\mathcal W_\eta|^2+\|\nabla_\eta\mathcal W_\eta\|^2
+| (\partial_t+\mathcal L_t-\rho)\mathcal W_\eta+H|^2
 +\|\nabla_\eta[(\partial_t+\mathcal L_t-\rho)\mathcal W_\eta]\|^2
\}\Big]<\infty,\\
 &&\mathbb E_{\nu_T}\!\Big[\sup_{\eta\in K}
 \{|\mathcal W_\eta(T,x,y)|^2
 +\|\nabla_\eta\mathcal W_\eta(T,x,y)\|^2\}\Big]<\infty.
\end{eqnarray*}
Moreover, for every $\eta$,
$
 \nu_0\{-\mathcal W_\eta
   =(\partial_t+\mathcal L_t-\rho)\mathcal W_\eta+H\ne0\}=0.
$
\item\label{cond:AC-q} \emph{(Derivative of $q^\eta$, \eqref{eq:continuous-holding-gradient}.)} $\bar V^\eta(u,x,\cdot)\in C^1((0,1))$ for every $x\in\mathbb R^d$ and, for every compact interval $I\subset(0,1)$,
\[
\mathbb E_{t,x}\!\left[
  \sup_{z\in I}\bigl(
   |\bar V^\eta(u,X_u,z)|
   +|\partial_y\bar V^\eta(u,X_u,z)|
  \bigr)\right]<\infty.
\]
\item\label{cond:AC-actor} \emph{(Actor gradient, \eqref{eq:continuous-boundary-step}.)} For every compact $K\subset\Theta$,
$\nu_{\rm act}\{y=b_\theta(t,x)\}=0$ for every $\theta\in K$, and
\[
 \begin{aligned}
 &\sup_{\theta\in K}|q^\eta(t,u,x,y;\min\{y,b_\theta(t,x)\})|\\
 &\quad+\sup_{\theta\in K}
   |\partial_zq^\eta(t,u,x,y;\min\{y,b_\theta(t,x)\})|
       \|\nabla_\theta b_\theta(t,x)\|
 \in L^1(\nu_{\rm act}).
 \end{aligned}
\]
\item\label{cond:AC-critic} \emph{(Critic with observed rewards, loss \eqref{eq:continuous-value-fit}.)}
For each fixed $\theta$, $G_{t,T}^{\theta}\in L^2(\nu_{\rm obs}^{\theta})$.
The approximation $\bar V^\eta$ is continuously differentiable in $\eta$, with its value and parameter derivative locally dominated in $L^2(\nu_{\rm obs}^{\theta})$.
\item\label{cond:DB-malliavin} \emph{(DB gradient with known coefficients, \eqref{eq:graph-malliavin-residual-gradient}--\eqref{eq:policy-root-gradient}.)}
Let $F_{\theta,s}$, $Z_{\theta,s}$ and $B$ be as in Section~\ref{sec:boundary-gradients}.
For each parameter coordinate, assume the hypotheses of Proposition~\ref{prop:malliavin-gradient} hold for $\nu$-almost every $(t,x)$ and almost every $s>t$, with weights $u_{\theta,s}$.
The parameter derivatives of $F_{\theta,s}$ and $Z_{\theta,s}$ depend continuously on $\theta\in\Theta$ in $L^4$, and $\delta(F_{\theta,s}u_{\theta,s})$ depends continuously on $\theta$ in $L^2$.
Condition~\eqref{eq:malliavin-indicator-limit} holds uniformly on every compact subset of $\Theta$.

For every compact $K\subset\Theta$ and each parameter coordinate,
\[
\begin{aligned}
 \int\Bigg[&\left(\int_t^T\sup_{\theta\in K}
  \big[\|F_{\theta,s}\|_{L^2(\mathbb P_{t,x})}
      +\|\partial_\theta F_{\theta,s}\|_{L^2(\mathbb P_{t,x})}
      +\|\delta(F_{\theta,s}u_{\theta,s})\|_{L^2(\mathbb P_{t,x})}\big]\,\dd s\right)^2\\
 &+\sup_{\theta\in K}\|\nabla_\theta b_\theta(t,x)\|^2\Bigg]\,\nu(\dd t,\dd x)<\infty.
\end{aligned}
\]
Moreover, $\nu\{r_\theta(t,x,b_\theta(t,x))=1-b_\theta(t,x)\ne0\}=0$ for every $\theta\in\Theta$.
\end{enumerate}

\end{document}